\documentclass[reqno]{amsart}
\usepackage{amsmath, amsthm, amssymb, amstext}
\usepackage{mathrsfs}
\usepackage{hyperref}
\usepackage[dvipsnames]{xcolor}
\usepackage{orcidlink}
\hypersetup{pdfborder={0 0 0},colorlinks}
\allowdisplaybreaks
\newtheorem{theorem}{Theorem}
\newtheorem{remark}[theorem]{Remark}
\newtheorem{lemma}[theorem]{Lemma}
\newtheorem{proposition}[theorem]{Proposition}
\newtheorem{corollary}[theorem]{Corollary}

\numberwithin{theorem}{section}
\numberwithin{equation}{section}

\title[Normalized solutions for critical Kirchhoff equations]{Normalized solutions for critical Kirchhoff equations on bounded domains}

\author[K. Li]{Kechi Li}
\address[Kechi Li]{School of Mathematics and Computer Sciences, Nanchang University,  Nanchang, Jiangxi 330031, P. R. China}
\email{likechi2002@163.com}

\author[J. Sun]{Jijiang Sun\orcidlink{0000-0002-3540-7113}}
\address[Jijiang Sun]{School of Mathematics and Computer Sciences, Nanchang University,  Nanchang, Jiangxi 330031, P. R. China}
\email{jijiang@ncu.edu.cn}

\author[P. Winkert]{Patrick Winkert\orcidlink{0000-0003-0320-7026}}
\address[P. Winkert]{Technische Universit\"{a}t Berlin, Institut f\"{u}r Mathematik, Stra\ss{}e des 17.\,Juni 136, 10623 Berlin, Germany}
\email{winkert@math.tu-berlin.de}


\begin{document}

\begin{abstract}
	In this paper, we investigate the existence and asymptotic behavior of normalized solutions to the critical Kirchhoff equation
	\begin{align*}
		\begin{cases}
			-(a + b \int_{\Omega} |\nabla u|^2 \,\mathrm{d}x) \Delta u + \lambda u = |u|^{4}u & \text{in } \Omega, \\
			u = 0 & \text{on } \partial\Omega,
		\end{cases}
	\end{align*}
	under the mass constraint
	\begin{align*}
		\int_{\Omega}|u|^2\,\mathrm{d}x=c,
	\end{align*}
	where $\Omega \subset \mathbb{R}^{3}$ is a bounded domain with smooth boundary, $a,b,c> 0$, and $\lambda \in \mathbb{R}$ is an unknown Lagrange multiplier. Motivated by blow-up analysis for problems with prescribed mass, we combine a Sobolev-subcritical approximation with localization and index counting arguments based on finite Morse index to establish uniform bounds for the Lagrange multipliers. We then recover compactness at the critical exponent by means of a sharp energy threshold, thereby avoiding global profile decompositions. This yields a positive normalized mountain-pass solution and answers an open problem posed by Zhang (Z.\,Angew.\,Math.\,Phys.\,76 (2025), no.\,3, Paper No.\,120, 14 pp.) for general bounded domains without any assumption of star-shapedness. Furthermore, for any sufficiently small mass, the mountain-pass energy levels satisfy $m_b\downarrow m_0$ as $b\to0^+$. For every sequence $b_n\to 0^+$, a subsequence of the corresponding positive normalized mountain-pass solutions converges strongly in $H_0^1(\Omega)$ to a positive normalized mountain-pass solution of the limiting critical Schr\"{o}dinger equation, while the associated Lagrange multipliers converge in $\mathbb{R}$.
\end{abstract}

\maketitle

\section{Introduction and Main Results}

Let $\Omega\subset\mathbb{R}^{3}$ be a bounded domain with smooth boundary $\partial\Omega$. In this paper, we investigate the existence and asymptotic behavior of normalized solutions to the following critical Kirchhoff problem:
\begin{align}\label{1.1}
	\begin{cases}
		-\left(a + b \displaystyle\int_{\Omega} |\nabla u|^2 \,\mathrm{d}x\right) \Delta u + \lambda u = |u|^{p-2} u & \text{in } \Omega, \\
		u = 0 & \text{on } \partial\Omega,
	\end{cases}
\end{align}
under the prescribed $L^2$-mass constraint
\begin{align*}
	\int_{\Omega} |u|^2 \,\mathrm{d}x = c,
\end{align*}
where $a, b > 0$ are fixed constants, $c > 0$ denotes a prescribed mass, $\lambda \in \mathbb{R}$ is an unknown Lagrange multiplier associated with the mass constraint, and $p = 2^* = 6$ is the Sobolev-critical exponent in dimension three.

Kirchhoff problems such as \eqref{1.1} are motivated by the time-dependent wave equation
\begin{align*}
	\rho \frac{\partial^2 u}{\partial t^2} - \left( \frac{P_0}{h} + \frac{E}{2L} \int_0^L \left| \frac{\partial u}{\partial x} \right|^2\,\mathrm{d}x \right) \frac{\partial^2 u}{\partial x^2} = 0,
\end{align*}
where $u$ represents the transverse displacement of the string, $L$ is its length, $h$ denotes its cross-sectional area, $E$ is Young's modulus of the material, $\rho$ is the mass density, and $P_0$ stands for the initial axial tension. This model was originally proposed by Kirchhoff \cite{Kirchhoff-1876} as an extension of the classical d'Alembert wave equation to describe the free vibrations of elastic strings, taking into account variations in string length caused by transverse vibrations. Beyond mechanical engineering, nonlocal equations of Kirchhoff type also arise in biological and physical systems in which the underlying process depends on spatially averaged quantities, such as population dynamics. For further physical background and early mathematical developments, we refer the reader to Arosio and Panizzi \cite{Arosio-Panizzi-1996}, Chipot and Lovat \cite{Chipot-Lovat-1997}, D'Ancona and Spagnolo \cite{DAncona-Spagnolo-1992}, and Poho\v{z}aev \cite{Pohozaev-1975}, as well as the references therein.

From a mathematical viewpoint, problem \eqref{1.1} is called nonlocal because the coefficient of its principal elliptic operator depends on the global integral quantity
\begin{align*}
	\int_{\Omega}|\nabla u|^2\,\mathrm{d}x.
\end{align*}
Consequently, the differential equation at a given point depends on the behavior of the solution throughout the domain, distinguishing it from classical semilinear elliptic boundary value problems and introducing additional analytical difficulties. A foundational functional-analytic framework for the mathematical theory of Kirchhoff equations was developed by Lions \cite{Lions-1978}, who studied abstract evolution problems related to equations of the form
\begin{align*}
	\begin{cases}
		u_{tt} - \left(a + b \displaystyle\int_{\Omega} |\nabla u|^2 \,\mathrm{d}x\right) \Delta u + \lambda u = f(x, u), & x \in \Omega,\quad t > 0, \\
		u = 0, & x \in \partial\Omega,\quad t > 0.
	\end{cases}
\end{align*}
Since then, Kirchhoff-type equations have been studied extensively. In particular, Arosio and Panizzi \cite{Arosio-Panizzi-1996} established the Hadamard well-posedness, including existence, uniqueness, and continuous dependence on initial data for the Kirchhoff equation in low-order Sobolev spaces. Cavalcanti, Domingos Cavalcanti, and Soriano \cite{Cavalcanti-DomingosCavalcanti-Soriano-2001} investigated the existence of solutions and uniform energy decay rates for a class of generalized Kirchhoff-Carrier models. D'Ancona and Spagnolo \cite{DAncona-Spagnolo-1992} addressed the global solvability of degenerate Kirchhoff equations with real-analytic data.

Regarding the stationary elliptic setting, an extensive literature has emerged over the past two decades concerning the existence, multiplicity, and concentration behavior of positive and sign-changing (nodal) solutions to unconstrained Kirchhoff problems. For instance, Deng, Peng, and Shuai \cite{Deng-Peng-Shuai-2015} considered Kirchhoff equations with a potential bounded from below and a superquartic nonlinearity in $\mathbb{R}^N$, establishing the existence of nodal solutions with any prescribed number of nodal domains. Figueiredo, Ikoma, and Santos J\'unior \cite{Figueiredo-Ikoma-SantosJunior-2014} carried out a detailed asymptotic analysis of semiclassical solutions as the singular perturbation parameter tends to zero. For further results on unconstrained Kirchhoff problems, we refer to He and Zou \cite{He-Zou-2012}, Li, Luo, Peng, Wang, and Xiang \cite{Li-Luo-Peng-Wang-Xiang-2020}, Liu, Lou, and Zhang \cite{Liu-Lou-Zhang-2022}, Perera and Zhang \cite{Perera-Zhang-2006}, Zhang and Du \cite{Zhang-Du-2020} and the references therein.

In the present paper, we focus on the existence and asymptotic properties of normalized solutions to \eqref{1.1}. Solutions of \eqref{1.1} with prescribed $L^2$-mass correspond to constrained critical points of the energy functional
\begin{align*}
	J(u) = \frac{a}{2} \int_{\Omega} |\nabla u|^2\,\mathrm{d}x + \frac{b}{4} \left( \int_{\Omega} |\nabla u|^2\,\mathrm{d}x \right)^2 - \frac{1}{p} \int_{\Omega} |u|^p \,\mathrm{d}x
\end{align*}
restricted to the $L^2$-sphere
\begin{align*}
	\mathcal{S}_c := \left\{ u \in H_0^1(\Omega) \colon  \int_{\Omega} |u|^2 \,\mathrm{d}x = c \right\}.
\end{align*}
In recent years, the study of normalized solutions for nonlinear elliptic equations has attracted considerable attention. In the whole space $\mathbb{R}^3$, the variational geometry of Kirchhoff problems can be analyzed using the Gagliardo-Nirenberg inequality. More precisely, the exponent
\begin{align*}
	p = 2 + \frac{8}{N} = \frac{14}{3},\quad N=3,
\end{align*}
is the $L^2$-critical threshold for the Kirchhoff energy. When $2 < p < \frac{14}{3}$, the energy functional $J$ is bounded from below on the mass sphere, allowing ground states to be obtained by minimization under suitable assumptions. In contrast, when $\frac{14}{3} < p < 2^* = 6$, the energy functional $J$ is unbounded from below on $\mathcal{S}_c$ and exhibits  mountain-pass geometry. For pure-power nonlinearities in $\mathbb{R}^3$, Ye \cite{Ye-2015} identified $\frac{14}{3}$ as the exact threshold governing boundedness from below and established the existence of normalized minimizers and mountain-pass critical points. Subsequently, Luo and Wang \cite{Luo-Wang-2017} obtained infinitely many normalized solutions with high energy  in $\mathbb{R}^3$ for $p\in(\frac{14}{3},6)$ and investigated their asymptotic behavior with respect to the parameter $b$. He, Lv, Zhang, and Zhong \cite{He-Lv-Zhang-Zhong-2023} studied the asymptotic profiles of normalized ground state solutions as $c \to 0^+$ and $c \to +\infty$. More recently, Chen and Tang \cite{Chen-Tang-2025} investigated the Kirchhoff equation with combined nonlinearities involving Sobolev-critical growth
\begin{align*}
	\mu|u|^{q-2}u + |u|^4u
\end{align*}
and proved the existence of two solutions, a local minimizer and a mountain-pass solution, under explicit conditions on $c$ when $2<q<\frac{10}{3}$. They also established the existence of a solution of mountain-pass type for suitable values of $c$ when $\frac{10}{3}\leq q<\frac{14}{3}$. For further related results, we refer to Li, Luo, and Yang \cite{Li-Luo-Yang-2022}, Hu and Tang \cite{Hu-Tang-2021}, Ni and Sun \cite{Ni-Sun-2025}, Qi and Zou \cite{Qi-Zou-2022} and the references therein.

When $\Omega$ is a smooth bounded domain, the analysis becomes substantially more challenging. First, the dilation transformations commonly used in $\mathbb{R}^N$ do not, in general, preserve the bounded domain $\Omega$, making standard Poho\v{z}aev manifold techniques difficult to apply. Second, the Poho\v{z}aev identity for Kirchhoff equations on bounded domains contains a boundary contribution involving
\begin{align*}
	\frac{1}{2}\int_{\partial\Omega}(x\cdot \nu)\left|\frac{\partial u}{\partial \nu}\right|^2\,\mathrm{d}\sigma,
\end{align*}
multiplied by the Kirchhoff coefficient. This boundary term generally prevents the direct derivation of the required a priori estimates for Palais-Smale sequences and the associated Lagrange multipliers. As a result, results concerning normalized solutions to Kirchhoff equations on bounded domains remain relatively scarce. In the special case $a = 1$ and $b = 0$, problem \eqref{1.1} reduces to the classical semilinear Schr\"{o}dinger equation. Normalized solutions to Schr\"{o}dinger equations on bounded domains have been investigated by Noris, Tavares, and Verzini \cite{Noris-Tavares-Verzini-2014,Noris-Tavares-Verzini-2015}, Pierotti and Verzini \cite{Pierotti-Verzini-2017}, and Pierotti, Verzini, and Yu \cite{Pierotti-Verzini-Yu-2025}. In particular, Pierotti, Verzini, and Yu \cite{Pierotti-Verzini-Yu-2025} studied the Sobolev-critical Schr\"{o}dinger equation on bounded domains, obtaining normalized mountain-pass solutions for a subset of small masses in general domains and for the entire small-mass interval in star-shaped domains by adapting the Struwe monotonicity trick. More recently, Chang, Liu, and Yan \cite{Chang-Liu-Yan-2025} developed a subcritical approximation scheme combined with a blow-up analysis for solutions with fixed mass and uniformly bounded Morse index, establishing positive normalized mountain-pass solutions in general bounded smooth domains.

The theory has also been extended to systems and other boundary conditions. Chang, R\u{a}dulescu, and Zhang \cite{Chang-Radulescu-Zhang-2025} treated $L^2$-supercritical nonlinear Schr\"{o}dinger (NLS) equations with homogeneous Neumann boundary conditions, combining a constrained minimax principle incorporating Morse index information with blow-up analysis. Chang, Li, Sato, and Zhang \cite{Chang-Li-Sato-Zhang-2026} extended this framework to gradient-type Schr\"{o}dinger systems in bounded smooth domains of $\mathbb{R}^3$ under Neumann boundary conditions, developing a refined blow-up analysis based on finite Morse index bounds and associated Liouville-type classification theorems. In a different direction, Carrillo and Jeanjean \cite{Carrillo-Jeanjean-2026} obtained two positive normalized solutions for mass-supercritical Schr\"{o}dinger equations with radial potentials in $\mathbb{R}^N$, combining Morse index information, spectral arguments, and radial blow-up analysis. For the Sobolev-critical Brezis-Nirenberg problem on star-shaped bounded domains, Song and Zou \cite{Song-Zou-2026-b} constructed two positive normalized solutions, a ground state and a mountain-pass solution. Related developments concerning normalized Schr\"{o}dinger systems on bounded domains can be found in Noris, Tavares, and Verzini \cite{Noris-Tavares-Verzini-2019} and Song and Zou \cite{Song-Zou-2026-a}.

Regarding nonlocal problems, Shen and He \cite{Shen-He-2026} investigated normalized $p$-Kirch\-hoff equations with general nonlinearities on bounded domains, obtaining local minimizers, multiplicity results via genus theory, and a second solution of mountain-pass type on star-shaped domains. Related constrained minimax techniques have also been applied to Schr\"{o}dinger equations. He, Ikoma, and Ji \cite{He-Ikoma-Ji-2026} considered equations posed on $\mathbb{R}^N$ with a periodic potential and a nonlinearity supported in a bounded region, proving existence results via constrained minimax with Morse index information.

For normalized Kirchhoff problems in bounded domains, Zhu, Li, and Liang \cite{Zhu-Li-Liang-2021} studied the Kirchhoff transmission problem
\begin{align*}
	\begin{cases}
		-k_1 \left( \displaystyle\int_{\Omega_1} |\nabla u|^2 \,\mathrm{d}x \right) \Delta u = \lambda u + |u|^{p-2} u & \text{in } \Omega_1, \\
		-k_2 \left( \displaystyle\int_{\Omega_2} |\nabla v|^2 \,\mathrm{d}x \right) \Delta v = \lambda v + |v|^{p-2} v & \text{in } \Omega_2, \\
		\displaystyle\int_{\Omega_1} u^2 \,\mathrm{d}x + \int_{\Omega_2} v^2 \,\mathrm{d}x = \mu^2, \\
		v = 0 & \text{on } \Gamma, \\
		u = v & \text{on } \Sigma, \\
		k_1 \left( \displaystyle\int_{\Omega_1} |\nabla u|^2 \,\mathrm{d}x \right) \frac{\partial u}{\partial n} = k_2 \left( \displaystyle\int_{\Omega_2} |\nabla v|^2 \,\mathrm{d}x \right) \frac{\partial v}{\partial n} & \text{on } \Sigma,
	\end{cases}
\end{align*}
where $\Omega_1, \Omega_2$ are two disjoint subregions of a bounded domain $\Omega \subset \mathbb{R}^3$ separated by an interface $\Sigma$, and $k_i(s) = 1 + b_i s^{m+1}$ with $m \in [1, 3)$. They also investigated a related single domain Kirchhoff problem of the form
\begin{align}\label{1.2}
	\begin{cases}
		-\left(1 + b \displaystyle\int_{\Omega} |\nabla u|^2 \,\mathrm{d}x\right) \Delta u = \lambda u + |u|^{p-2} u & \text{in } \Omega, \\
		u = 0 & \text{on } \partial\Omega, \\
		\displaystyle\int_{\Omega} u^2 \,\mathrm{d}x = \mu^2.
	\end{cases}
\end{align}
Their results show that if $p \in (2, \frac{14}{3})$, problem \eqref{1.2} admits at least one normalized solution for all $\mu > 0$. If $p \in [\frac{14}{3}, 6]$, there exists $\mu^* > 0$ such that, for all $\mu \in (0, \mu^*)$, \eqref{1.2} possesses a normalized solution that is a local minimizer.

In the mass-supercritical and Sobolev-subcritical regime $2 + \frac{8}{N} < p < 2^*$, Wang and Chang \cite{Wang-Chang-2024} studied the existence of normalized mountain-pass solutions, proving that problem \eqref{1.1} admits such a solution for sufficiently small masses. However, for the critical Sobolev exponent $p=2^*=6$, results concerning normalized mountain-pass solutions on general bounded domains remain scarce. In particular, Zhang \cite{Zhang-2025} established the following existence result for a local minimizer:

\begin{theorem}
	There exists $c_{\rm loc}^* > 0$ such that, for every $0 < c < c_{\rm loc}^*$, problem \eqref{1.1} admits a positive normalized solution that is a local minimizer of $J$ on $\mathcal{S}_c$.
\end{theorem}

Zhang \cite[Remark 1.8]{Zhang-2025} raised the open question of whether problem \eqref{1.1} admits a second positive normalized solution at the mountain-pass energy level for all sufficiently small masses in general bounded domains. The main objective of the present paper is to answer this question affirmatively. Our first main result reads as follows.

\begin{theorem}\label{theorem1.2}
	There exists $c_* > 0$ such that, for every $0 < c < c_*$, problem \eqref{1.1} admits a second positive normalized solution of mountain-pass type.
\end{theorem}

We also investigate the asymptotic behavior of the mountain-pass solutions as the nonlocal parameter $b$ tends to zero. For each $b \ge 0$, let $J_b \colon  \mathcal{S}_c \to \mathbb{R}$ denote the energy functional
\begin{align*}
	J_b(u) := \frac{a}{2}\int_\Omega|\nabla u|^2\,\mathrm{d}x + \frac{b}{4}\left(\int_\Omega|\nabla u|^2\,\mathrm{d}x\right)^2 - \frac{1}{6}\int_\Omega|u|^6\,\mathrm{d}x.
\end{align*}
Our asymptotic result is stated in the following theorem.

\begin{theorem}\label{theorem1.3}
	There exists a mass threshold $c^{**} > 0$ such that, for every fixed $c \in (0, c^{**})$, the following statements hold:
	\begin{enumerate}
		\item[\textnormal{(i)}]
			There exist $b_c > 0$ and two functions $w_1, w_2 \in \mathcal{S}_c$, independent of $b \in [0, b_c]$, such that
			\begin{align}\label{1.3}
				\Gamma_c := \left\{\gamma \in C([0, 1], \mathcal{S}_c) \colon  \gamma(0) = w_1, \gamma(1) = w_2\right\}
			\end{align}
			is an admissible mountain-pass class for $J_b$ for all $b \in [0, b_c]$. Moreover, the corresponding mountain-pass energy levels
			\begin{align}\label{1.4}
				m_b := \inf_{\gamma\in\Gamma_c}\max_{t\in[0,1]}J_b(\gamma(t))
			\end{align}
			satisfy
			\begin{align*}
				\lim_{b\to 0^+} m_b = m_0.
			\end{align*}
		\item[\textnormal{(ii)}]
			Let $(u_b, \lambda_b) \in \mathcal{S}_c \times \mathbb{R}$ be the family of positive normalized mountain-pass solutions at level $m_b$, whose existence is proved in Proposition \ref{proposition5.4}, for $b\in(0,b_c]$. Then
			\begin{align*}
				\sup_{0 < b \le b_c}\left(\|u_b\|_{H_0^1(\Omega)} + |\lambda_b|\right) < +\infty.
			\end{align*}
		\item[\textnormal{(iii)}]
			For every sequence $b_n \to 0^+$, there exists, after passing to a subsequence, $\lambda_0 \in \mathbb{R}$ and a positive normalized solution $u_0 \in \mathcal{S}_c$ of the limiting equation \eqref{1.1} with $b = 0$ such that
			\begin{align*}
				u_{b_n} \to u_0\quad\text{in }H_0^1(\Omega),\quad \lambda_{b_n} \to \lambda_0,
			\end{align*}
				and $J_0(u_0) = m_0$. In particular, every $H_0^1$-cluster point of $\{u_b\}_{b\in(0,b_c]}$ as $b\to 0^+$ is a positive normalized mountain-pass solution of the limiting critical Schr\"{o}dinger equation.
	\end{enumerate}
\end{theorem}

The loss of compactness at the critical Sobolev exponent is classically characterized by the concentration-compactness principle of Lions \cite{Lions-1985-a,Lions-1985-b} and the subsequent global compactness result of Struwe \cite{Struwe-1984}. Critical compactness phenomena for Kirchhoff problems have also been explored by Naimen \cite{Naimen-2014-a,Naimen-2014-b}. Furthermore, subcritical approximation schemes combined with concentration analysis have proved effective in Brezis-Nirenberg type problems, as shown by Guo, Liu, and Wang \cite{Guo-Liu-Wang-2017}. Together with the recent blow-up analyses for normalized solutions by Chang, Liu, and Yan \cite{Chang-Liu-Yan-2025} as well as Wang and Chang \cite{Wang-Chang-2024}, these contributions provide the conceptual framework for our approach. Rather than performing an explicit bubble decomposition of Palais-Smale sequences, we derive quantitative estimates for the energy loss and use Morse index information to complete the variational argument.

Our approach begins with a uniform variational construction as the subcritical exponent $p$ approaches the critical value $6$. This step is delicate because restoring compactness later requires a sharp upper bound for the energy below the bubbling threshold. We fix the low-energy endpoint $w_1 = \sqrt{c}\,\varphi_1$ in a region of small gradient energy, where $\varphi_1$ is the first positive Dirichlet eigenfunction, normalized by $\|\varphi_1\|_2=1$. To construct the high-energy endpoint and obtain a strict  upper bound for the mountain-pass level, we introduce functions $A(q)$ and $B(q)$ (see Lemma \ref{lemma2.3}), which describe the asymptotic energy contribution of a concentrated Sobolev bubble added to a background profile with gradient energy $q$. We then define the auxiliary functional
\begin{align*}
	G(u) := J(u) + B\!\left(\int_\Omega |\nabla u|^2\,\mathrm{d}x\right),\quad u \in \mathcal{S}_c.
\end{align*}
Let
\begin{align*}
	R := \frac{1}{2}\sqrt{3aS^3}\quad\text{and}\quad d_c := \inf\left\{G(u) \colon  u \in \mathcal{S}_c, \int_\Omega|\nabla u|^2\,\mathrm{d}x \le R\right\},
\end{align*}
where $S$ is the sharp Sobolev constant in $\mathbb{R}^3$. The idea of using an auxiliary minimization functional is inspired by Chen and Tang \cite{Chen-Tang-2025}, who studied normalized critical Kirchhoff problems in $\mathbb{R}^3$. In our bounded domain setting, $G$ is adapted to the precise bubble energy $B(q)$. To satisfy both the Dirichlet boundary condition and the mass constraint, we project the standard Talenti bubble onto $H_0^1(\Omega)$ and renormalize the resulting family onto $\mathcal{S}_c$.

The infimum $d_c$ is attained at an interior minimizer $u_c$, with $\|\nabla u_c\|_2^2 \to 0$ as $c \to 0^+$. We first connect $w_1$ to $u_c$ by a line segment normalized onto $\mathcal{S}_c$, along which the energy remains strictly below $d_c$. We then construct a second path starting from $u_c$ by adding a projected Talenti bubble and renormalizing onto $\mathcal{S}_c$. The choice of $u_c$ as the starting point allows us to use its Euler-Lagrange equation to control the first-order variations arising from mass normalization, ensuring that the energy along the entire second path also remains strictly below $d_c$. Extending this path yields an endpoint $w_2$ satisfying
\begin{align*}
	J(w_2) < 0\quad \text{and}\quad \int_\Omega|\nabla w_2|^2\,\mathrm{d}x > 2R.
\end{align*}
Since
\begin{align*}
	\int_\Omega|\nabla w_1|^2\,\mathrm{d}x < R/4,
\end{align*}
any path connecting $w_1$ and $w_2$ must cross the gradient barrier $\mathcal{U}_R$, which verifies the mountain-pass geometry. Concatenating these two paths yields the crucial upper bound
\begin{align*}
	c_6 < d_c \le \beta + O(c),
\end{align*}
where $\beta$ denotes the critical energy threshold. Since $w_1$ and $w_2$ are chosen independently of $p$, this path structure persists for all subcritical exponents $p < 6$ sufficiently close to $6$, and the corresponding subcritical minimax levels $c_p$ converge to $c_6$ as $p \to 6^-$.

For each such $p$, the parameterized minimax principle of Wang and Chang \cite{Wang-Chang-2024} provides a positive normalized solution $u_p$ with a uniformly bounded Morse index. Choosing a sequence $p_n\to 6^-$, we then obtain a corresponding sequence of solutions $u_{p_n}$, having prescribed mass and uniformly bounded Morse indices. For related approaches, we refer to Borthwick, Chang, Jeanjean, and Soave \cite{Borthwick-Chang-Jeanjean-Soave-2024} and Chang, Jeanjean, and Soave \cite{Chang-Jeanjean-Soave-2024}. To recover compactness as $p_n \to 6^-$, we proceed in two steps:
\begin{enumerate}
	\item[\textnormal{(i)}]
		{\bf Uniform Boundedness of Lagrange Multipliers}: Because the boundary integral in the Poho\v{z}aev identity prevents the direct derivation of standard a priori estimates, we exploit the uniform Morse index bound. The nonlocal term in the second variation is a positive semidefinite perturbation of rank one. Consequently, the Morse index of $u_{p_n}$ controls that of the associated local semilinear operator, with a possible loss of at most one dimension. If the Lagrange multipliers were unbounded, with  $\lambda_n \to +\infty$, a mass-preserving rescaling would yield a sequence satisfying
		\begin{align*}
			\begin{cases}
				-\Delta \zeta_n + \zeta_n = \sigma_n \zeta_n^{p_n-1} & \text{in } \tilde{\Omega}_n := \sqrt{\tau_n}\,\Omega, \\
				\zeta_n = 0 & \text{on } \partial\tilde{\Omega}_n,
			\end{cases}
		\end{align*}
		where $\sigma_n \to +\infty$, together with unit $L^2$-mass, bounded $H^1$-norm, and uniformly bounded Morse index. Inspired by Figalli and Zhang \cite{Figalli-Zhang-2024}, we construct families of pairwise disjoint localized cutoff functions by partitioning the expanding domains into cubes of side length $L_n$ and classifying them according to their coordinate congruence classes modulo $4$. The Morse index bound limits the number of unstable cubes, while the local nonlinear energy vanishes on the remaining stable cubes. Combined with a local $L^2$-vanishing property, this forces the total $L^2$-mass to vanish in the limit, contradicting the unit mass normalization. This contradiction establishes the uniform boundedness of $\{\lambda_n\}_{n\in\mathbb{N}}$.
	\item[\textnormal{(ii)}]
		{\bf Exclusion of Critical Energy Loss}: Once the Lagrange multipliers are bounded, we define
		\begin{align*}
			q := \int_\Omega |\nabla \hat{u}|^2\,\mathrm{d}x, \quad Q := \lim_{n\to\infty}\int_\Omega |\nabla(u_{p_n} - \hat{u})|^2\,\mathrm{d}x \ge 0,
		\end{align*}
		where $\hat{u}$ is the weak limit of $u_{p_n}$ in $H_0^1(\Omega)$. Testing the equation with $u_{p_n} - \hat{u}$ shows that, if bubbling occurs, that is $Q > 0$, then
		\begin{align*}
			Q^2 \ge S^3[a + b(q + Q)]\quad\text{and}\quad c_6 \ge G(\hat{u}).
		\end{align*}
		If $q \le R$, this implies $c_6 \ge d_c$, contradicting the strict upper bound $c_6 < d_c$. If $q>R$, we use a uniform energy and multiplier estimate for a corresponding family of critical Dirichlet problems with fixed Kirchhoff coefficient. This estimate is obtained by combining the finite Morse index localization argument from Section \ref{sec3} with the energy divergence theorem of Castorina and Mancini \cite{Castorina-Mancini-2003}, yielding $\lambda_m c_m\to 0$. Together with the fixed energy gap implied by $E_m>R+A(R)$, this gives
		\begin{align*}
			c_6(c_m)\ge \beta+\delta_0+o(1)
		\end{align*}
		for some $\delta_0>0$ independent of the mass $c_m$. This contradicts $c_6(c_m)\le \beta+O(c_m)$. Hence $Q = 0$, which implies that $u_{p_n} \to \hat{u}$ in $H_0^1(\Omega)$ and yields the desired second normalized solution.
\end{enumerate}

Finally, we investigate the asymptotic limit $b \to 0^+$. The common endpoint construction allows us to compare the energy levels $m_b$ directly. The monotonicity
\begin{align*}
	J_{b_1} \le J_{b_2}\quad \text{for }b_1 \le b_2
\end{align*}
together with the common admissible path class yields $m_b \downarrow m_0$ as $b\to 0^+$. Uniform bounds for $u_b$ in $H_0^1(\Omega)$ and for $\lambda_b$ in $\mathbb{R}$ follow once again from the finite Morse index method. Moreover, since
\begin{align*}
	b\int_\Omega |\nabla u_b|^2\,\mathrm{d}x\to 0 \quad\text{as }b \to 0^+,
\end{align*}
the weak limit solves the limiting critical semilinear Schr\"{o}dinger equation. The bubbling threshold argument excludes any loss of energy, establishing strong convergence in $H_0^1$ to a normalized mountain-pass solution at level $m_0$.

The rest of the paper is organized as follows. In Section \ref{sec2}, we construct the common mountain-pass geometry, establish the auxiliary minimization problem, and derive the strict energy threshold. Section \ref{sec3} is devoted to establishing uniform bounds for the Lagrange multipliers using the finite Morse index localization method. In Section \ref{sec4}, we carry out the compactness analysis at the critical exponent and complete the proof of Theorem \ref{theorem1.2}. Finally, in Section \ref{sec5}, we analyze the asymptotic limit as $b \to 0^+$ and prove Theorem \ref{theorem1.3}.

\section{Preliminaries}\label{sec2}

In this section, we recall several fundamental analytical tools and develop the uniform mountain-pass geometry needed for our variational approach.

Throughout this paper, we use the following notation. The symbols $C$ and $C_i$ denote generic positive constants that may vary from line to line but remain independent of the approximating parameters, unless otherwise stated. For any $r > 0$ and $z \in \mathbb{R}^3$, let $B_r(z)$ be the open Euclidean ball of radius $r$ centered at $z$, and write $B_r := B_r(0)$. For $1 \leq p \leq \infty$, the usual norm in $L^p(\Omega)$ is denoted by $\|u\|_p$. We equip $H_0^1(\Omega)$ with the norm
\begin{align*}
	\|u\| = \|\nabla u\|_2 = \left(\int_\Omega |\nabla u|^2\,\mathrm{d}x\right)^{1/2}.
\end{align*}
For two positive sequences $\{a_n\}_{n\in\mathbb{N}}$ and $\{b_n\}_{n\in\mathbb{N}}$, we write $a_n\sim b_n$ if $a_n/b_n\to1$ as $n\to\infty$. As $\varepsilon\to0^+$, the notation $O(\varepsilon)$ represents a quantity bounded in absolute value by $C\varepsilon$, where $C>0$ is independent of $\varepsilon$, whereas $o(\varepsilon)$ denotes a quantity whose ratio to $\varepsilon$ tends to zero. The constant $C$ may depend on fixed parameters.

We first recall the Gagliardo-Nirenberg inequality on bounded domains; see Nirenberg \cite{Nirenberg-1966}. For every dimension $N \geq 3$ and every exponent $r \in (2,2^*)$, there exists a constant $C_{N,r,\Omega}>0$, depending only on $N$, $r$, and $\Omega$, such that
\begin{align*}
	\|u\|_r \leq C_{N,r,\Omega} \|u\|_2^{1-\gamma_r} \|\nabla u\|_2^{\gamma_r} \quad \text{for all }u \in H_0^1(\Omega),
\end{align*}
where $\gamma_r := \frac{N(r-2)}{2r}$. Moreover, as shown by Noris, Tavares, and Verzini \cite{Noris-Tavares-Verzini-2019}, the inequality remains valid on any bounded domain $\Omega$ with the optimal constant $C_{N,r}$ from the corresponding inequality in $\mathbb{R}^N$.

Before stating the existence results in the Sobolev-subcritical regime, we introduce the Morse index notation. Let $V$ be a real Hilbert space and let $Q$ be a quadratic form associated with a symmetric bilinear form on $V$. The Morse index of $Q$ is defined by
\begin{align*}
	m(Q) := \sup\big\{\dim W \colon &W \subset V\text{ is a subspace and }Q(\phi) < 0\text{ for all }\phi \in W \setminus \{0\}\big\}.
\end{align*}
For $b\ge0$, $p\in(2,6]$, $\lambda\in\mathbb{R}$, and $u\in H_0^1(\Omega)$, the Kirchhoff quadratic form associated with the equation
\begin{align*}
	-\left(a+b\int_\Omega|\nabla u|^2\,\mathrm{d}x\right)\Delta u+\lambda u=|u|^{p-2}u
\end{align*}
is given by
\begin{equation}\label{2.1}
	\begin{aligned}
		\mathscr Q_{b,p,\lambda,u}(\phi) :={}
		& \left(a+b\int_\Omega|\nabla u|^2\,\mathrm{d}x\right)\int_\Omega|\nabla\phi|^2\,\mathrm{d}x +\lambda\int_\Omega\phi^2\,\mathrm{d}x \\
		& \quad -(p-1)\int_\Omega|u|^{p-2}\phi^2\,\mathrm{d}x +2b\left(\int_\Omega\nabla u\cdot\nabla\phi\,\mathrm{d}x\right)^2,
	\end{aligned}
\end{equation}
for $\phi \in H^1_0(\Omega)$. Similarly, if $D\subset\mathbb{R}^3$ is a bounded domain and $v\in H_0^1(D)$ solves
\begin{align*}
	-\Delta v+\mu v=|v|^{p-2}v\quad\text{in }D,
\end{align*}
we denote its associated semilinear quadratic form by
\begin{align*}
	\mathscr S_{D,\mu,p,v}(\phi) :=\int_D\bigl(|\nabla\phi|^2+\mu\phi^2-(p-1)|v|^{p-2}\phi^2\bigr)\,\mathrm{d}x.
\end{align*}
Throughout the paper, $m(\cdot)$ denotes the Morse index of the corresponding quadratic form.

We now recall an existence result for the Sobolev-subcritical Kirchhoff problem.

\begin{proposition}\label{proposition2.1}
	Assume that $p \in (\frac{14}{3}, 6)$ and that $\Omega \subset \mathbb{R}^3$ is a bounded domain with smooth boundary. Then there exists $c_p^* > 0$ such that, for every $c \in (0, c_p^*)$, the problem
	\begin{align}\label{2.2}
		\begin{cases}
			-\left(a + b \displaystyle\int_{\Omega} |\nabla u|^2\,\mathrm{d}x\right) \Delta u + \lambda u = u^{p-1} & \text{in } \Omega, \\
			u = 0 & \text{on } \partial\Omega, \\
			\displaystyle\int_{\Omega} |u|^2 \,\mathrm{d}x = c
		\end{cases}
	\end{align}
	admits a positive normalized solution $u \in H_0^1(\Omega)$ of mountain-pass type, for some $\lambda \in \mathbb{R}$. Furthermore, the corresponding Kirchhoff quadratic form satisfies
	\begin{align*}
		m\bigl(\mathscr Q_{b,p,\lambda,u}\bigr)\le2.
	\end{align*}
\end{proposition}

Proposition \ref{proposition2.1} follows from the work of Wang and Chang \cite{Wang-Chang-2024}, where the threshold $c_p^*$ may depend on the subcritical exponent $p$. In what follows, Lemma \ref{lemma2.2} and Lemma \ref{lemma2.3} provide a uniform variational framework for all $p$ sufficiently close to $6$, with a common mass threshold $c_0>0$ independent of $p$. This will be essential when passing to the critical limit. The argument of Wang and Chang \cite{Wang-Chang-2024} combines a parameterized minimax principle incorporating Morse index information with blow-up analysis. For standard minimax theory, we refer to Willem \cite{Willem-1996}.

For $p\in(\frac{14}{3}, 6)$, let
\begin{align*}
	J_p(u)=\frac{a}{2}\int_\Omega|\nabla u|^2\,\mathrm{d}x +\frac{b}{4}\left(\int_\Omega|\nabla u|^2\,\mathrm{d}x\right)^2 -\frac1p\int_\Omega|u|^p\,\mathrm{d}x,\quad u\in\mathcal{S}_c
\end{align*}
be the energy functional associated with \eqref{2.2}. We next verify the mountain-pass geometry of $J_p$ uniformly as $p\to 6^-$, with the convention $J_6=J$.

\begin{lemma}\label{lemma2.2}
	There exist constants $c_0>0$ and $p_0\in(5,6)$ such that, for every $c\in(0,c_0)$, one can choose $w_1\in\mathcal{S}_c$, independent of $p$, for which $J_p$ and $J$ possess a common mountain-pass barrier at the gradient energy level
	\begin{align}\label{2.3}
		R:=\frac{1}{2}\sqrt{3aS^3},
	\end{align}
	where
	\begin{align*}
		S:=\inf_{u\in D^{1,2}(\mathbb{R}^3)\setminus\{0\}} \frac{\displaystyle\int_{\mathbb{R}^3}|\nabla u|^2\,\mathrm{d}x} {\left(\displaystyle\int_{\mathbb{R}^3}|u|^6\,\mathrm{d}x\right)^{\frac13}}
	\end{align*}
	is the optimal Sobolev constant. More precisely, setting
	\begin{align*}
		\mathcal{B}_R:=\left\{u\in\mathcal{S}_c\colon \int_\Omega|\nabla u|^2\,\mathrm{d}x<R\right\},\quad \mathcal{U}_R:=\left\{u\in\mathcal{S}_c\colon \int_\Omega|\nabla u|^2\,\mathrm{d}x=R\right\},
	\end{align*}
	we have
	\begin{align}\label{2.4}
		\inf_{u\in\mathcal{U}_R}J_p(u)>J_p(w_1),\quad p\in[p_0,6].
	\end{align}
\end{lemma}

\begin{proof}
	By the Gagliardo-Nirenberg inequality, for every $u\in\mathcal{S}_c$,
	\begin{equation}\label{2.5}
		\begin{aligned}
			J_p(u)
			&\geq \frac{a}{2}\int_\Omega|\nabla u|^2\,\mathrm{d}x
			+\frac{b}{4}\left(\int_\Omega|\nabla u|^2\,\mathrm{d}x\right)^2\\
			&\quad -\frac{1}{p}C_p c^{\frac{6-p}{4}}
			\left(\int_\Omega|\nabla u|^2\,\mathrm{d}x\right)^{\frac{3(p-2)}{4}}.
		\end{aligned}
	\end{equation}
	Here $C_p$ can be chosen continuously as $p\to 6^-$, with $C_6=S^{-3}$. Indeed, interpolation between $L^2(\Omega)$ and $L^6(\Omega)$, followed by the Sobolev inequality, permits the choice $C_p=S^{-3(p-2)/4}$. Consequently, for $p=6$, \eqref{2.3} gives
	\begin{align*}
		\inf_{u\in\mathcal{U}_R}J(u)\geq \frac{a}{2}R+\frac{b}{4}R^2-\frac{R^3}{6S^3}=\frac{3a}{8}R+\frac{b}{4}R^2=:2h_0>0.
	\end{align*}
	We now choose the constants $c_0$ and $p_0$ uniformly. First, let $0<c_0\leq1$. Then, $c^{\frac{6-p}{4}}\leq1$ for every $c\in(0,c_0)$ and $p\in(5,6]$. Thus, for $u \in \mathcal{U}_R$, inequality \eqref{2.5} implies
	\begin{align*}
		J_p(u)\geq \frac{a}{2}R+\frac{b}{4}R^2
		-\frac{1}{p}C_pR^{\frac{3(p-2)}{4}}.
	\end{align*}
	The right-hand side is independent of $c$ and converges to $2h_0$ as $p\to6^-$. We may therefore choose $p_0\in(5,6)$, independently of $c\in(0,c_0)$, such that
	\begin{align}\label{2.5-1}
		\inf_{u\in\mathcal{U}_R}J_p(u)\geq h_0,\quad p\in[p_0,6].
	\end{align}
	Let $\varphi_1>0$ be the first Dirichlet eigenfunction, normalized by $\|\varphi_1\|_2=1$, and set
	\begin{align*}
		w_1:=\sqrt{c}\,\varphi_1\in \mathcal{S}_c.
	\end{align*}
	Reducing $c_0$ if necessary, we can arrange that
	\begin{align*}
		c_0\lambda_1(\Omega)<\frac{R}{4}\quad\text{and}\quad  \frac{a}{2}c_0\lambda_1(\Omega)+\frac{b}{4}c_0^2\lambda_1(\Omega)^2<h_0.
	\end{align*}
	For every $c\in(0,c_0)$, it follows that
	\begin{align*}
		\int_\Omega|\nabla w_1|^2\,\mathrm{d}x=c\lambda_1(\Omega)<\frac{R}{4}.
	\end{align*}
	Moreover, uniformly for $p\in[p_0,6]$,
	\begin{align*}
		J_p(w_1)\leq \frac{a}{2}c\lambda_1(\Omega)+\frac{b}{4}c^2\lambda_1(\Omega)^2<h_0.
	\end{align*}
	Combining this estimate with \eqref{2.5-1} proves \eqref{2.4}.
\end{proof}

We next refine the construction of the second endpoint of the mountain-pass path. This will also provide the energy threshold required in Section \ref{sec4}.

\begin{lemma}\label{lemma2.3}
	After possibly reducing the constant $c_0$ from Lemma \ref{lemma2.2}, the following holds: For every $c\in(0,c_0)$, there exist $w_2\in\mathcal{S}_c$, independent of $p$, and an exponent $p_c\in[p_0,6)$ such that the mountain-pass energy levels
	\begin{align}\label{2.6}
		c_p:=\inf_{\gamma\in\Gamma}\max_{t\in[0,1]}J_p(\gamma(t))>\max\{J_p(w_1),J_p(w_2)\},
	\end{align}
	for every $p \in [p_c, 6)$, where
	\begin{align}\label{2.7}
		\Gamma:=\left\{\gamma\in C([0,1],\mathcal{S}_c)\colon \gamma(0)=w_1,\gamma(1)=w_2\right\}.
	\end{align}
	Moreover, the critical mountain-pass energy level $c_6$ satisfies the strict threshold inequality
	\begin{align}\label{2.8}
		c_6<d_c\leq \beta+O(c)\quad \text{as }c\to0^+,
	\end{align}
	where $d_c$ and $\beta$ are defined below.
\end{lemma}

\begin{proof}
	We divide the proof into six steps.

	{\bf Step 1: The auxiliary functional $G$ and the minimization problem $d_c$.}\\
	For $q\geq0$, let $A(q)>0$ denote the positive solution of
	\begin{align}\label{2.9}
		A(q)^2=S^3\bigl[a+b(q+A(q))\bigr],
	\end{align}
	namely,
	\begin{align*}
		A(q)=\frac{bS^3+\sqrt{b^2S^6+4S^3(a+bq)}}{2}.
	\end{align*}
	Define
	\begin{align}\label{2.10}
		B(q):=\frac{a}{3}A(q)+\frac{b}{3}qA(q)+\frac{b}{12}A(q)^2,\quad \beta:=B(0).
	\end{align}
	Differentiating \eqref{2.9} with respect to $q$, we find
	\begin{align*}
		\bigl(2A(q)-bS^3\bigr)A'(q)=bS^3.
	\end{align*}
	Using this identity together with \eqref{2.10}, a direct computation shows that
	\begin{align}\label{2.11}
		B'(q)=\frac{b}{2}A(q)>0.
	\end{align}
	Furthermore, $A(0)^2=S^3(a+bA(0))>aS^3$, and hence, by \eqref{2.3},
	\begin{align}\label{2.12}
		R<A(0).
	\end{align}

	We introduce the auxiliary functional
	\begin{align}\label{2.13}
		G(u):=J(u)+B\left(\int_\Omega|\nabla u|^2\,\mathrm{d}x\right), \quad u\in \mathcal{S}_c,
	\end{align}
	and consider the constrained minimization problem
	\begin{align}\label{2.14}
		d_c:=\inf\left\{G(u)\colon u\in\mathcal{S}_c, \int_\Omega|\nabla u|^2\,\mathrm{d}x\leq R\right\}.
	\end{align}
	We first prove that $d_c$ is attained at an interior point of the admissible set. Suppose that
	\begin{align*}
		q:=\int_\Omega|\nabla u|^2\,\mathrm{d}x\leq R.
	\end{align*}
	The Sobolev inequality implies
	\begin{align*}
		\int_\Omega|u|^6\,\mathrm{d}x\leq \frac{q^3}{S^3}.
	\end{align*}
	Recalling that $R^2=\frac34aS^3$, we obtain
	\begin{align}\label{2.15}
		J(u)
		\geq \frac{a}{2}q+\frac{b}{4}q^2-\frac{q^3}{6S^3}\geq \frac{3a}{8}q+\frac{b}{4}q^2\geq0.
	\end{align}
	Taking $u=\sqrt{c}\,\varphi_1$ in \eqref{2.14}, we have
	\begin{align}\label{2.16}
		d_c\leq G(\sqrt{c}\,\varphi_1) =J(\sqrt{c}\,\varphi_1)+B(c\lambda_1(\Omega))=\beta+O(c).
	\end{align}
	On the other hand, for every $u\in \mathcal{U}_R$, inequalities \eqref{2.15} and \eqref{2.11} imply
	\begin{align*}
		G(u)=J(u)+B(R)\geq \frac{3a}{8}R+\frac{b}{4}R^2+B(R)>\beta.
	\end{align*}
	After decreasing $c_0$, if necessary,  a minimizing sequence for $d_c$ cannot converge to $\mathcal{U}_R$ for any $c\in(0,c_0)$.

	Let $\{v_n\}_{n\in\mathbb{N}}\subset\mathcal{S}_c$ be a minimizing sequence for $d_c$. Since
	\begin{align*}
		\int_\Omega|\nabla v_n|^2\,\mathrm{d}x\leq R,
	\end{align*}
	the sequence $\{v_n\}_{n\in\mathbb{N}}$ is bounded in $H_0^1(\Omega)$. Passing to a subsequence, we may assume that
	\begin{align*}
		v_n\rightharpoonup v\quad\text{in }H_0^1(\Omega).
	\end{align*}
	From the compact embedding $H_0^1(\Omega)\hookrightarrow L^2(\Omega)$, after extracting a further subsequence, it follows that
	\begin{align*}
		v_n\to v\quad\text{in }L^2(\Omega), \quad v_n(x)\to v(x)\quad\text{for a.e.\,}x\in\Omega.
	\end{align*}
	In particular,
	\begin{align*}
		\int_\Omega|v|^2\,\mathrm{d}x
		=\lim_{n\to\infty}\int_\Omega|v_n|^2\,\mathrm{d}x=c,
	\end{align*}
	so $v\in\mathcal{S}_c$. Set
	\begin{align*}
		q:=\int_\Omega|\nabla v|^2\,\mathrm{d}x, \quad w_n:=v_n-v.
	\end{align*}
	Passing to a subsequence, we have
	\begin{align}\label{2.17}
		\int_\Omega |\nabla v_n|^2\,\mathrm{d}x = q + \int_\Omega |\nabla w_n|^2\,\mathrm{d}x + o_n(1) = q + \delta + o_n(1)
	\end{align}
	for some $\delta \ge 0$. Since $\int_\Omega|\nabla v_n|^2\,\mathrm{d}x\leq R$, we obtain $q+\delta\leq R,$ and in particular $0\leq\delta\leq R.$

	The Brezis-Lieb lemma gives
	\begin{align}\label{2.19}
		\int_\Omega|v_n|^6\,\mathrm{d}x =\int_\Omega|v|^6\,\mathrm{d}x +\int_\Omega|w_n|^6\,\mathrm{d}x+o_n(1).
	\end{align}
	Moreover, the Sobolev inequality implies
	\begin{align}\label{2.20}
		\limsup_{n\to\infty}\int_\Omega|w_n|^6\,\mathrm{d}x \leq\frac{\delta^3}{S^3}.
	\end{align}
	Combining \eqref{2.17} and \eqref{2.19}, we obtain
	\begin{align*}
		J(v_n)-J(v) =\frac{a}{2}\delta +\frac{b}{2}q\delta +\frac{b}{4}\delta^2 -\frac16\int_\Omega|w_n|^6\,\mathrm{d}x+o_n(1).
	\end{align*}
	Consequently, by \eqref{2.20},
	\begin{align*}
		\liminf_{n\to\infty}\bigl(J(v_n)-J(v)\bigr) \geq\frac{a}{2}\delta +\frac{b}{2}q\delta +\frac{b}{4}\delta^2 -\frac{\delta^3}{6S^3}.
	\end{align*}
	Suppose that $\delta>0$. Since $0\leq\delta\leq R$ and $R^2=\frac34aS^3$, we have
	\begin{align*}
		\frac{\delta^2}{6S^3}\leq\frac{R^2}{6S^3}=\frac{a}{8}.
	\end{align*}
	It follows that
	\begin{align*}
		\liminf_{n\to\infty}\bigl(J(v_n)-J(v)\bigr)
		& \geq\delta\left(\frac{a}{2}-\frac{\delta^2}{6S^3}\right) +\frac{b}{2}q\delta+\frac{b}{4}\delta^2 \\
		& \geq\frac{3a}{8}\delta+\frac{b}{2}q\delta+\frac{b}{4}\delta^2>0.
	\end{align*}
	Meanwhile, \eqref{2.17} and the strict monotonicity of $B$ imply
	\begin{align*}
		B\left(\int_\Omega|\nabla v_n|^2\,\mathrm{d}x\right) \to B(q+\delta)>B(q).
	\end{align*}
	Thus, by \eqref{2.13},
	\begin{align*}
		d_c=\lim_{n\to\infty}G(v_n)>G(v)\geq d_c,
	\end{align*}
	a contradiction. We conclude that $\delta=0$, so that $v_n\to v$ in $H_0^1(\Omega)$. Hence the infimum $d_c$ is attained. Replacing the minimizer by its absolute value if necessary, we may choose a nonnegative minimizer $u_c$ satisfying $G(u_c)=d_c$.
	Set
	\begin{align*}
		q_c:=\int_\Omega|\nabla u_c|^2\,\mathrm{d}x.
	\end{align*}
	By \eqref{2.15}, \eqref{2.16}, and the strict monotonicity of $B$, we have $q_c\to0$ as $c\to0^+$. Reducing $c_0$ once more if necessary, we can therefore assume that
	\begin{align}\label{2.21}
		q_c<\frac{R}{4}.
	\end{align}
	The strict separation from $\mathcal{U}_R$ shows that $u_c$ is an interior constrained minimizer of $G$ on $\mathcal{S}_c$. Accordingly, there exists $\lambda_c\in\mathbb{R}$ such that
	\begin{align}\label{2.22}
		-\bigl[a+b(q_c+A(q_c))\bigr]\Delta u_c+\lambda_cu_c=u_c^5\quad\text{in }\Omega.
	\end{align}
	The strong maximum principle implies that $u_c>0$ in $\Omega$.

	{\bf Step 2: A first path connecting $w_1$ and $u_c$.}\\
	Define
	\begin{align}\label{2.23}
		\eta(s):=\frac{\sqrt{c}}{\|(1-s)w_1+su_c\|_2}\bigl[(1-s)w_1+su_c\bigr],\quad s\in[0,1].
	\end{align}
	Since $w_1,u_c\geq0$,
	\begin{align*}
		\|(1-s)w_1+su_c\|_2^2\geq c\bigl((1-s)^2+s^2\bigr)\geq\frac{c}{2}.
	\end{align*}
	Using \eqref{2.21} and $\|\nabla w_1\|_2^2<R/4$, we find
	\begin{align*}
		\int_\Omega|\nabla\eta(s)|^2\,\mathrm{d}x\leq\frac{R}{2}.
	\end{align*}
	Consequently,
	\begin{align}\label{2.24}
		J(\eta(s))\leq\frac{aR}{4}+\frac{bR^2}{16}<\beta, \quad s\in[0,1],
	\end{align}
	where the strict inequality follows from \eqref{2.12} and the definition of $\beta$. Moreover, Poincar\'{e}'s inequality shows that every $u\in\mathcal{S}_c$ satisfies
	\begin{align*}
		\int_\Omega|\nabla u|^2\,\mathrm{d}x\geq c\lambda_1(\Omega)>0.
	\end{align*}
	In view of \eqref{2.15} and the strict monotonicity of $B$ in \eqref{2.11},
	\begin{align*}
		d_c\geq B(c\lambda_1(\Omega))>\beta.
	\end{align*}
	Combining this estimate with \eqref{2.24}, we conclude
	\begin{align}\label{2.25}
		\max_{s\in[0,1]}J(\eta(s))<d_c.
	\end{align}

	{\bf Step 3: Projected Talenti bubbles and interaction estimates.}\\
	Fix $x_0\in\Omega$ and consider the standard Talenti function
	\begin{align*}
		U_\varepsilon(x):=3^{\frac14}\left(\frac{\varepsilon}{\varepsilon^2+|x-x_0|^2}\right)^{\frac12}.
	\end{align*}
	It satisfies
	\begin{align*}
		-\Delta U_\varepsilon=U_\varepsilon^5\quad\text{in }\mathbb{R}^3,
	\end{align*}
	as well as
	\begin{align}\label{2.26}
		\int_{\mathbb{R}^3}|\nabla U_\varepsilon|^2\,\mathrm{d}x =\int_{\mathbb{R}^3}U_\varepsilon^6\,\mathrm{d}x=S^{\frac32}.
	\end{align}
	Let $z_\varepsilon=P_\Omega U_\varepsilon$ denote its Dirichlet projection, defined by
	\begin{align}\label{2.27}
		-\Delta z_\varepsilon=U_\varepsilon^5 \quad \text{in }\Omega,\quad  z_\varepsilon=0\quad\text{on }\partial\Omega.
	\end{align}
	We first derive the necessary projection estimates. Since $x_0\in\Omega$ is fixed,
	\begin{align*}
		d_0:=\operatorname{dist}(x_0,\partial\Omega)>0.
	\end{align*}
	Thus, for every $x\in\partial\Omega$,
	\begin{align*}
		U_\varepsilon(x) \leq 3^{\frac14}\left(\frac{\varepsilon}{\varepsilon^2+d_0^2}\right)^{\frac12} \leq C\sqrt{\varepsilon},
	\end{align*}
	where $C>0$ is independent of $\varepsilon$. The maximum principle applied to \eqref{2.27} gives $z_\varepsilon\geq 0$ in $\Omega$. Set $h_\varepsilon:=U_\varepsilon-z_\varepsilon$. Because $U_\varepsilon$ and $z_\varepsilon$ satisfy the same Poisson equation in $\Omega$,
	\begin{align*}
		-\Delta h_\varepsilon=0\quad\text{in }\Omega, \quad h_\varepsilon=U_\varepsilon\quad\text{on }\partial\Omega.
	\end{align*}
	The maximum principle for harmonic functions therefore implies
	\begin{align}\label{2.28}
		0\leq h_\varepsilon=U_\varepsilon-z_\varepsilon \leq\max_{\partial\Omega}U_\varepsilon\leq C\sqrt{\varepsilon}, \quad 0\leq z_\varepsilon\leq U_\varepsilon \quad\text{in }\Omega.
	\end{align}
	For every $r>0$, a change of variables gives
	\begin{align*}
		\int_\Omega U_\varepsilon^r\,\mathrm{d}x
		\leq C\varepsilon^{3-\frac r2}
		\int_0^{C/\varepsilon}\frac{s^2}{(1+s^2)^{r/2}}\,\mathrm{d}s.
	\end{align*}
	In particular, it follows that
	\begin{equation}\label{2.29}
		\begin{aligned}
			\int_\Omega U_\varepsilon\,\mathrm{d}x&=O(\sqrt{\varepsilon}),& \quad \int_\Omega U_\varepsilon^2\,\mathrm{d}x&=O(\varepsilon), \\
			\int_\Omega U_\varepsilon^3\,\mathrm{d}x&=O(\varepsilon^{3/2}|\log\varepsilon|),& \quad \int_\Omega U_\varepsilon^4\,\mathrm{d}x&=O(\varepsilon),\\
			\int_\Omega U_\varepsilon^5\,\mathrm{d}x&=O(\sqrt{\varepsilon}).
		\end{aligned}
	\end{equation}
	We next derive the corresponding estimates for $z_\varepsilon$. Testing \eqref{2.27} with $z_\varepsilon$ and using $z_\varepsilon=U_\varepsilon-h_\varepsilon$, we obtain
	\begin{align*}
		\int_\Omega|\nabla z_\varepsilon|^2\,\mathrm{d}x=\int_\Omega U_\varepsilon^5z_\varepsilon\,\mathrm{d}x=\int_\Omega U_\varepsilon^6\,\mathrm{d}x -\int_\Omega U_\varepsilon^5h_\varepsilon\,\mathrm{d}x.
	\end{align*}
	By \eqref{2.28} and \eqref{2.29},
	\begin{align*}
		0\leq\int_\Omega U_\varepsilon^5h_\varepsilon\,\mathrm{d}x \leq C\sqrt{\varepsilon}\int_\Omega U_\varepsilon^5\,\mathrm{d}x =O(\varepsilon).
	\end{align*}
	Furthermore, $B_{d_0}(x_0)\subset\Omega$, so
	\begin{align*}
		0\leq\int_{\mathbb{R}^3}U_\varepsilon^6\,\mathrm{d}x -\int_\Omega U_\varepsilon^6\,\mathrm{d}x\leq C\varepsilon^3\int_{|x-x_0|\geq d_0}|x-x_0|^{-6}\,\mathrm{d}x =O(\varepsilon^3).
	\end{align*}
	Together with \eqref{2.26}, these estimates show that
	\begin{align}\label{2.30}
		\int_\Omega|\nabla z_\varepsilon|^2\,\mathrm{d}x =S^{\frac32}+O(\varepsilon).
	\end{align}
	Similarly, because $0\leq z_\varepsilon\leq U_\varepsilon$,
	\begin{align*}
		0\leq U_\varepsilon^6-z_\varepsilon^6 \leq 6U_\varepsilon^5(U_\varepsilon-z_\varepsilon).
	\end{align*}
	Consequently,
	\begin{align*}
		0\leq\int_\Omega(U_\varepsilon^6-z_\varepsilon^6)\,\mathrm{d}x \leq C\sqrt{\varepsilon}\int_\Omega U_\varepsilon^5\,\mathrm{d}x =O(\varepsilon).
	\end{align*}
	Recalling that $\int_\Omega U_\varepsilon^6\,\mathrm{d}x=S^{\frac32}+O(\varepsilon^3)$, we deduce
	\begin{align}\label{2.31}
		\int_\Omega z_\varepsilon^6\,\mathrm{d}x =S^{\frac32}+O(\varepsilon).
	\end{align}
	Finally, \eqref{2.28} and \eqref{2.29} imply
	\begin{align}\label{2.32}
		\int_\Omega z_\varepsilon^2\,\mathrm{d}x \leq\int_\Omega U_\varepsilon^2\,\mathrm{d}x =O(\varepsilon).
	\end{align}
	Combining \eqref{2.30}, \eqref{2.31}, and \eqref{2.32}, we arrive at
	\begin{align}\label{2.33}
		\int_\Omega|\nabla z_\varepsilon|^2\,\mathrm{d}x=S^{\frac32}+O(\varepsilon), \quad \int_\Omega z_\varepsilon^6\,\mathrm{d}x=S^{\frac32}+O(\varepsilon), \quad \int_\Omega z_\varepsilon^2\,\mathrm{d}x=O(\varepsilon).
	\end{align}
	By elliptic regularity, $u_c\in C^2(\overline\Omega)$. Using \eqref{2.29} and $0\leq z_\varepsilon\leq U_\varepsilon$, we obtain
	\begin{equation}\label{2.34}
		\begin{aligned}
			\int_\Omega u_cz_\varepsilon\,\mathrm{d}x&=O(\sqrt{\varepsilon}), \quad& \int_\Omega u_c^5z_\varepsilon\,\mathrm{d}x&=O(\sqrt{\varepsilon}), \\
			\int_\Omega\nabla u_c\cdot\nabla z_\varepsilon\,\mathrm{d}x &=\int_\Omega u_cU_\varepsilon^5\,\mathrm{d}x=O(\sqrt{\varepsilon}),\quad&\int_\Omega u_c^4z_\varepsilon^2\,\mathrm{d}x&=O(\varepsilon), \\
			\int_\Omega u_c^3z_\varepsilon^3\,\mathrm{d}x&=O(\varepsilon^{3/2}|\log\varepsilon|),\quad& \int_\Omega u_c^2z_\varepsilon^4\,\mathrm{d}x&=O(\varepsilon).
		\end{aligned}
	\end{equation}
	For the remaining interaction term, we need its precise leading order. With the change of variables $x=x_0+\varepsilon y$,
	\begin{align*}
		\int_\Omega u_cU_\varepsilon^5\,\mathrm{d}x =3^{\frac54}\sqrt{\varepsilon} \int_{(\Omega-x_0)/\varepsilon}u_c(x_0+\varepsilon y)(1+|y|^2)^{-\frac52}\,\mathrm{d}y.
	\end{align*}
	The dominated convergence theorem gives
	\begin{align*}
		\int_\Omega u_cU_\varepsilon^5\,\mathrm{d}x =C_0u_c(x_0)\sqrt{\varepsilon}+o(\sqrt{\varepsilon}),
	\end{align*}
	where
	\begin{align*}
		C_0:=3^{\frac54}\int_{\mathbb{R}^3}(1+|y|^2)^{-\frac52}\,\mathrm{d}y>0.
	\end{align*}
	Moreover,
	\begin{align*}
		|U_\varepsilon^5-z_\varepsilon^5| \leq CU_\varepsilon^4|U_\varepsilon-z_\varepsilon|.
	\end{align*}
	Hence, by \eqref{2.28} and \eqref{2.29},
	\begin{align}\label{2.35}
		\int_\Omega u_cz_\varepsilon^5\,\mathrm{d}x
		=C_0u_c(x_0)\sqrt{\varepsilon}+o(\sqrt{\varepsilon}).
	\end{align}

	{\bf Step 4: Energy expansion along the normalized bubble path.}\\
	In order to construct a path connecting $u_c$ to a point of negative energy, we introduce
	\begin{align}\label{2.36}
		\gamma_\varepsilon(t):=\frac{\sqrt{c}}{\|u_c+tz_\varepsilon\|_2}(u_c+tz_\varepsilon), \quad t\geq0.
	\end{align}
	For $t$ in a fixed bounded interval, the leading contribution of the bubble to the energy is described by
	\begin{align*}
		\Phi(t):=\frac{a+bq_c}{2}S^{\frac32}t^2+\frac{b}{4}S^3t^4-\frac{1}{6}S^{\frac32}t^6.
	\end{align*}
	Indeed, \eqref{2.33} and \eqref{2.34} imply
	\begin{align*}
		\int_\Omega|\nabla(u_c+tz_\varepsilon)|^2\,\mathrm{d}x =q_c+t^2S^{\frac32}+O(\sqrt{\varepsilon}),
	\end{align*}
	whereas
	\begin{align*}
		\int_\Omega(u_c+tz_\varepsilon)^6\,\mathrm{d}x =\int_\Omega u_c^6\,\mathrm{d}x+t^6S^{\frac32}+O(\sqrt{\varepsilon}),
	\end{align*}
	Moreover, we have $\|u_c+tz_\varepsilon\|_2^2=c+O(\sqrt{\varepsilon})$. It follows that
	\begin{align*}
		J(\gamma_\varepsilon(t))=J(u_c)+\Phi(t)+O(\sqrt{\varepsilon})
	\end{align*}
	uniformly for $t$ in bounded intervals.

	The function $\Phi$ has a unique positive maximizer $t_0$, characterized by
	\begin{align}\label{2.37}
		S^{\frac32}t_0^2=A(q_c).
	\end{align}
	Indeed,
	\begin{align*}
		\Phi'(t)=S^{\frac32}t\bigl[a+bq_c+bS^{\frac32}t^2-t^4\bigr],
	\end{align*}
	and \eqref{2.9} shows that \eqref{2.37} determines the unique positive solution of $\Phi'(t)=0$. At $t=t_0$, we obtain
	\begin{equation}\label{2.38}
		\begin{aligned}
			\Phi(t_0)
			& =\frac{a+bq_c}{2}A(q_c)+\frac{b}{4}A(q_c)^2-\frac{A(q_c)^3}{6S^3} \\
			& =\frac{a}{3}A(q_c)+\frac{b}{3}q_cA(q_c)+\frac{b}{12}A(q_c)^2 \\
			& =B(q_c),
		\end{aligned}
	\end{equation}
	where we used
	\begin{align*}
		\frac{A(q_c)^3}{S^3}=A(q_c)\bigl[a+b(q_c+A(q_c))\bigr].
	\end{align*}

	We now refine the expansion at $t=t_0$, retaining all terms of order $\sqrt\varepsilon$. For convenience, write $A=A(q_c)$ and set
	\begin{align*}
		s_\varepsilon:=\frac{\sqrt{c}}{\|u_c+t_0z_\varepsilon\|_2}.
	\end{align*}
	By \eqref{2.33} and \eqref{2.34},
	\begin{align}\label{2.39}
		s_\varepsilon^2=1-\frac{2t_0}{c}\int_\Omega u_cz_\varepsilon\,\mathrm{d}x+O(\varepsilon),\quad s_\varepsilon^4=1-\frac{4t_0}{c}\int_\Omega u_cz_\varepsilon\,\mathrm{d}x+O(\varepsilon).
	\end{align}
	Similarly,
	\begin{align}\label{2.39-1}
		s_\varepsilon^6=1-\frac{6t_0}{c}\int_\Omega u_cz_\varepsilon\,\mathrm{d}x+O(\varepsilon).
	\end{align}
	Furthermore,
	\begin{align*}
		\int_\Omega|\nabla(u_c+t_0z_\varepsilon)|^2\,\mathrm{d}x
		=q_c+A+2t_0\int_\Omega\nabla u_c\cdot\nabla z_\varepsilon\,\mathrm{d}x+O(\varepsilon),
	\end{align*}
	and consequently,
	\begin{align*}
		\left(\int_\Omega|\nabla(u_c+t_0z_\varepsilon)|^2\,\mathrm{d}x\right)^2 =(q_c+A)^2+4t_0(q_c+A)\int_\Omega\nabla u_c\cdot\nabla z_\varepsilon\,\mathrm{d}x+O(\varepsilon).
	\end{align*}
	Expanding the sixth power and applying \eqref{2.34}, we find
	\begin{equation}\label{2.40}
		\begin{aligned}
			\int_\Omega(u_c+t_0z_\varepsilon)^6\,\mathrm{d}x
			&=\int_\Omega u_c^6\,\mathrm{d}x+\frac{A^3}{S^3}+6t_0\int_\Omega u_c^5z_\varepsilon\,\mathrm{d}x\\
			&\quad +6t_0^5\int_\Omega u_cz_\varepsilon^5\,\mathrm{d}x +o(\sqrt{\varepsilon}).
		\end{aligned}
	\end{equation}
	Substituting \eqref{2.39}, \eqref{2.39-1}, and \eqref{2.40} into the energy functional $J$ and using \eqref{2.38} for the terms of order one, we arrive at
	\begin{equation}\label{2.41}
		\begin{aligned}
			J(\gamma_\varepsilon(t_0))
			&= G(u_c) \\
			&\quad +t_0\bigl[a+b(q_c+A)\bigr]\int_\Omega\nabla u_c\cdot\nabla z_\varepsilon\,\mathrm{d}x -t_0\int_\Omega u_c^5z_\varepsilon\,\mathrm{d}x \\
			&\quad -t_0^5\int_\Omega u_cz_\varepsilon^5\,\mathrm{d}x \\
			&\quad +\frac{t_0}{c}\left[-a(q_c+A)-b(q_c+A)^2+\int_\Omega u_c^6\,\mathrm{d}x+\frac{A^3}{S^3}\right] \int_\Omega u_cz_\varepsilon\,\mathrm{d}x \\
			&\quad +o(\sqrt{\varepsilon}).
		\end{aligned}
	\end{equation}
	To simplify this expression, we use the Euler-Lagrange equation \eqref{2.22}. Testing it with $z_\varepsilon$ gives
	\begin{align}\label{2.42}
		\bigl[a+b(q_c+A)\bigr]\int_\Omega\nabla u_c\cdot\nabla z_\varepsilon\,\mathrm{d}x +\lambda_c\int_\Omega u_cz_\varepsilon\,\mathrm{d}x =\int_\Omega u_c^5z_\varepsilon\,\mathrm{d}x.
	\end{align}
	Thus, the two interaction terms on the second and third lines of \eqref{2.41}, both linear in $t_0$, combine to
	\begin{align*}
		-t_0\lambda_c\int_\Omega u_cz_\varepsilon\,\mathrm{d}x.
	\end{align*}
	Testing \eqref{2.22} with $u_c$, we obtain
	\begin{align}\label{2.43}
		\bigl[a+b(q_c+A)\bigr]q_c+\lambda_cc=\int_\Omega u_c^6\,\mathrm{d}x.
	\end{align}
	Using \eqref{2.43} and \eqref{2.9}, the expression in square brackets in \eqref{2.41} becomes
	\begin{align*}
		-a(q_c+A)-b(q_c+A)^2+\int_\Omega u_c^6\,\mathrm{d}x+\frac{A^3}{S^3}
		& =-A\bigl[a+b(q_c+A)\bigr]+\frac{A^3}{S^3}+\lambda_cc \\
		&=\lambda_cc.
	\end{align*}
	Hence, the contribution arising from the mass normalization is
	\begin{align*}
		t_0\lambda_c\int_\Omega u_cz_\varepsilon\,\mathrm{d}x,
	\end{align*}
	which cancels exactly with the term obtained from \eqref{2.42}. We therefore conclude that
	\begin{align}\label{2.44}
		J(\gamma_\varepsilon(t_0)) =d_c-t_0^5\int_\Omega u_cz_\varepsilon^5\,\mathrm{d}x+o(\sqrt{\varepsilon}).
	\end{align}
	Finally, \eqref{2.35} implies
	\begin{align}\label{2.45}
		J(\gamma_\varepsilon(t_0)) =d_c-C_0t_0^5u_c(x_0)\sqrt{\varepsilon}+o(\sqrt{\varepsilon})<d_c
	\end{align}
	for all sufficiently small $\varepsilon$.

	{\bf Step 5: Uniform estimates on $[0,T]$ and the choice of $w_2$.}\\
	Let $T>t_0$ be fixed. The preceding expansions hold uniformly for $t\in[0,T]$, and we may write
	\begin{align*}
		J(\gamma_\varepsilon(t))=J(u_c)+\Phi(t)+R_\varepsilon(t),
	\end{align*}
	where
	\begin{align}\label{2.46}
		\sup_{t\in[0,T]}\bigl(|R_\varepsilon(t)|+|R_\varepsilon'(t)|\bigr)\leq C_T\sqrt{\varepsilon}.
	\end{align}
	Indeed, the first-order interaction terms appearing in the expansion are combinations of the integrals in \eqref{2.34}, with coefficients depending smoothly on $t$. Moreover,
	\begin{align*}
		\frac{\mathrm{d}}{\mathrm{d}t}\frac{\sqrt{c}}{\|u_c+tz_\varepsilon\|_2} =-\sqrt{c}\,\frac{\int_\Omega u_cz_\varepsilon\,\mathrm{d}x+t\int_\Omega z_\varepsilon^2\,\mathrm{d}x}{\|u_c+tz_\varepsilon\|_2^3} =O(\sqrt{\varepsilon})
	\end{align*}
	uniformly on $[0,T]$. By \eqref{2.45}, there exists $C_1>0$ such that
	\begin{align}\label{2.47}
		R_\varepsilon(t_0)\leq-\frac{C_1}{2}\sqrt{\varepsilon}
	\end{align}
	for all sufficiently small $\varepsilon$.

	Next, $t_0$ is a nondegenerate strict maximum of $\Phi$. Indeed, $2A(q_c)>bS^3$, and
	\begin{align*}
		\Phi''(t_0)=2S^{\frac32}t_0^2\bigl(bS^{\frac32}-2t_0^2\bigr)<0.
	\end{align*}
	Consequently, there exist $\delta,\kappa>0$ such that
	\begin{align*}
		\Phi(t)\leq\Phi(t_0)-\kappa(t-t_0)^2, \quad |t-t_0|\leq\delta.
	\end{align*}
	Using \eqref{2.46}, \eqref{2.47}, and Young's inequality, we obtain, for $|t-t_0|\leq\delta$,
	\begin{align*}
		J(\gamma_\varepsilon(t))
		& \leq d_c-\kappa(t-t_0)^2-\frac{C_1}{2}\sqrt{\varepsilon} +C\sqrt{\varepsilon}|t-t_0| \\
		& \leq d_c-\frac{\kappa}{2}(t-t_0)^2-\frac{C_1}{2}\sqrt{\varepsilon}+C\varepsilon \\
		&<d_c
	\end{align*}
	for sufficiently small $\varepsilon$. On the compact set $\{t\in[0,T]\colon |t-t_0|\geq\delta\}$, the uniqueness of the maximum of $\Phi$ ensures that there exists $\eta>0$ such that $\Phi(t)\leq\Phi(t_0)-2\eta$. Together with \eqref{2.46}, this implies
	\begin{align*}
		J(\gamma_\varepsilon(t))\leq d_c-\eta<d_c
	\end{align*}
	for all sufficiently small $\varepsilon$. We have therefore shown that
	\begin{align}\label{2.48}
		\max_{t\in[0,T]}J(\gamma_\varepsilon(t))<d_c.
	\end{align}

	Since $\Phi(t)\to-\infty$ as $t\to+\infty$, we may first choose $T>t_0$ sufficiently large and then $\varepsilon>0$ sufficiently small so that
	\begin{align}\label{2.49}
		J(\gamma_\varepsilon(T))<0\quad\text{and}\quad  \int_\Omega|\nabla\gamma_\varepsilon(T)|^2\,\mathrm{d}x>2R.
	\end{align}
	Fixing such an $\varepsilon$, we define the second endpoint by $w_2:=\gamma_\varepsilon(T)\in\mathcal{S}_c$. This endpoint is independent of $p$. Furthermore, $J_p(w_2)\to J(w_2)$ as $p\to6^-$. Hence there exists $p_c\in[p_0,6)$ such that
	\begin{align*}
		J_p(w_2)<0, \quad p\in[p_c,6).
	\end{align*}
	The gradient condition in \eqref{2.49}, combined with \eqref{2.4}, shows that every path in the fixed class $\Gamma$ defined in \eqref{2.7} intersects $\mathcal{U}_R$. Consequently,
	\begin{align*}
		c_p>\max\{J_p(w_1),J_p(w_2)\}, \quad p\in[p_c,6).
	\end{align*}
	Thus, the same path class $\Gamma$ is admissible for all $p$ sufficiently close to $6$.

	{\bf Step 6: Concatenation of the two paths.}\\
	We conclude by concatenating the path $\eta$ from \eqref{2.23} with the path $\gamma_\varepsilon$ from \eqref{2.36}, reparameterized on $[0,1]$. The resulting path belongs to $\Gamma$. In view of \eqref{2.25} and \eqref{2.48},
	\begin{align*}
		c_6\leq\max\left\{\max_{s\in[0,1]}J(\eta(s)),\max_{t\in[0,T]}J(\gamma_\varepsilon(t))\right\}<d_c.
	\end{align*}
	Combining this with \eqref{2.16}, we arrive at
	\begin{align*}
		c_6<d_c\leq\beta+O(c) \quad\text{as }c\to0^+,
	\end{align*}
	which proves \eqref{2.8} and completes the proof of Lemma \ref{lemma2.3}.
\end{proof}

From now on, we fix a mass
\begin{align*}
	0<c<c_0,
\end{align*}
and let $p_c=p_c(c)$, $w_1$, $w_2$, and the common path class $\Gamma$ be as in Lemma \ref{lemma2.3}. We next explain how the parameterized minimax construction of Wang and Chang \cite{Wang-Chang-2024}, which underlies Proposition \ref{proposition2.1}, can be applied to this fixed class $\Gamma$. In particular, we seek a critical point at the mountain-pass level $c_p$ defined in \eqref{2.6}.

For a fixed $p\in[p_c,6)$, consider the family of functionals
\begin{align*}
	J_{p,\rho}(u) :=\frac{a}{2}\int_\Omega|\nabla u|^2\,\mathrm{d}x +\frac{b}{4}\left(\int_\Omega|\nabla u|^2\,\mathrm{d}x\right)^2 -\frac{\rho}{p}\int_\Omega|u|^p\,\mathrm{d}x, \quad \rho\in\left[\frac12,1\right].
\end{align*}
If $u\in \mathcal{S}_c$ is a constrained critical point of $J_{p,\rho}$ with Lagrange multiplier $\lambda$, the associated quadratic form is
\begin{align*}
	\mathscr Q^{(\rho)}_{b,p,\lambda,u}(\phi)
	&:=\left(a+b\int_\Omega|\nabla u|^2\,\mathrm{d}x\right)\int_\Omega|\nabla\phi|^2\,\mathrm{d}x +\lambda\int_\Omega\phi^2\,\mathrm{d}x \\
	&\quad -\rho(p-1)\int_\Omega|u|^{p-2}\phi^2\,\mathrm{d}x +2b\left(\int_\Omega\nabla u\cdot\nabla\phi\,\mathrm{d}x\right)^2,\quad \phi \in H_0^1(\Omega).
\end{align*}
For $\rho=1$, this reduces to the quadratic form $\mathscr Q_{b,p,\lambda,u}$ in \eqref{2.1}. The corresponding mountain-pass energy levels are defined by
\begin{align*}
	c_{p,\rho}:=\inf_{\gamma\in\Gamma}\max_{t\in[0,1]}J_{p,\rho}(\gamma(t)).
\end{align*}
The strict mountain-pass inequalities in \eqref{2.6} ensure that the variational geometry persists for $\rho<1$ sufficiently close to $1$. Indeed,
\begin{align*}
	J_{p,\rho}(u)\geq J_p(u) \quad\text{for all }u\in\mathcal{S}_c,
\end{align*}
so the lower bound on the barrier is preserved. Moreover, for the fixed endpoints $w_1$, $w_2$,
\begin{align*}
	J_{p,\rho}(w_i)\to J_p(w_i) \quad\text{as }\rho\to1^-.
\end{align*}
Therefore, the class $\Gamma$ remains admissible for the parameterized problem.

Applying the parameterized minimax method by Wang and Chang \cite{Wang-Chang-2024} along a sequence $\rho_k \to 1^-$, we obtain positive normalized solutions $u_{p,\rho_k} \in \mathcal{S}_c$ satisfying
\begin{align*}
	m(\mathscr Q^{(\rho_k)}_{b,p,\lambda_{p,\rho_k},u_{p,\rho_k}}) \le 2.
\end{align*}
Passing to the limit $\rho_k \to 1^-$ through the corresponding blow-up analysis, we arrive at a positive normalized solution $u_p \in \mathcal{S}_c$ of \eqref{2.2} such that
\begin{align}\label{2.51}
	J_p(u_p) = c_p \quad \text{and} \quad m\bigl(\mathscr Q_{b,p,\lambda_p,u_p}\bigr) \leq 2.
\end{align}
Choose a sequence $p_n\to6^-$, with $p_n\in[p_c,6)$, and let $(u_{p_n},\lambda_n)$ denote the associated solution pairs. They satisfy
\begin{align}\label{2.52}
	-\left(a + b \int_{\Omega} |\nabla u_{p_n}|^2 \,\mathrm{d}x\right) \Delta u_{p_n} + \lambda_{n} u_{p_n} = u_{p_n}^{p_n-1} \quad \text{in } \Omega,
\end{align}
together with
\begin{align*}
	J_{p_n}(u_{p_n})=c_{p_n},\quad m\bigl(\mathscr Q_{b,p_n,\lambda_n,u_{p_n}}\bigr)\le2.
\end{align*}
Set $e_n := \|\nabla u_{p_n}\|_2^2$. Testing \eqref{2.52} with $u_{p_n}$ gives
\begin{align*}
	ae_n+be_n^2+\lambda_nc = \int_\Omega u_{p_n}^{p_n}\,\mathrm dx.
\end{align*}
Combining this identity with $J_{p_n}(u_{p_n})=c_{p_n}$, we find
\begin{align}\label{2.53}
	\left( \frac{1}{2} - \frac{1}{p_n} \right) a e_n + \left( \frac{1}{4} - \frac{1}{p_n} \right) b e_n^2 = \frac{c \lambda_n}{p_n} + c_{p_n}.
\end{align}

The following elementary continuity property for variable $L^p$-integrals will be used repeatedly, both in the limit $p\to 6^-$ and in the two-parameter limit considered in Section \ref{sec5}.

\begin{lemma}\label{lemma2.4}
	Let $K\subset H_0^1(\Omega)$ be compact and  $r_0\in(2,6)$. Then the map
	\begin{align*}
		[r_0,6]\times K\to \mathbb{R}, \quad (r,u)\mapsto \frac1r\int_\Omega |u|^r\,\mathrm{d}x,
	\end{align*}
	is uniformly continuous. In particular,
	\begin{align}\label{2.54}
		\lim_{r\to 6^-}\sup_{u\in K} \left| \frac1r\int_\Omega|u|^r\,\mathrm{d}x -\frac16\int_\Omega|u|^6\,\mathrm{d}x \right|=0.
	\end{align}
\end{lemma}

\begin{proof}
	Let $r_n\to r\in[r_0,6]$ and $u_n\to u$ in $H_0^1(\Omega)$. By the Sobolev embedding, $u_n\to u$ in $L^6(\Omega)$. We decompose
	\begin{align*}
		\int_\Omega\bigl||u_n|^{r_n}-|u|^r\bigr|\,\mathrm{d}x \le \int_\Omega\bigl||u_n|^{r_n}-|u|^{r_n}\bigr|\,\mathrm{d}x +\int_\Omega\bigl||u|^{r_n}-|u|^r\bigr|\,\mathrm{d}x.
	\end{align*}
	The mean value theorem implies
	\begin{align*}
		\bigl||\xi|^{r_n}-|\eta|^{r_n}\bigr|
		\le C\bigl(|\xi|^{r_n-1}+|\eta|^{r_n-1}\bigr)|\xi-\eta|,
	\end{align*}
	uniformly for $r_n\in[r_0,6]$. Set
	\begin{align*}
		q_n:=\frac{6}{7-r_n}\in\left[\frac{6}{7-r_0},6\right].
	\end{align*}
	H\"{o}lder's inequality and the boundedness of $\Omega$ give
	\begin{align*}
		\int_\Omega\bigl||u_n|^{r_n}-|u|^{r_n}\bigr|\,\mathrm{d}x\le C \left(\|u_n\|_6^{r_n-1}+\|u\|_6^{r_n-1}\right) \|u_n-u\|_{q_n} \le C\|u_n-u\|_6\to0.
	\end{align*}
	For the second integral, we have $|u|^{r_n}\to|u|^r$ a.e.\,in $\Omega$ and $|u|^{r_n}\le 1+|u|^6\in L^1(\Omega)$. The dominated convergence theorem therefore implies
	\begin{align*}
		\int_\Omega\bigl||u|^{r_n}-|u|^r\bigr|\,\mathrm{d}x\to0.
	\end{align*}
	Consequently,
	\begin{align*}
		\frac1{r_n}\int_\Omega|u_n|^{r_n}\,\mathrm{d}x \to  \frac1r\int_\Omega|u|^r\,\mathrm{d}x,
	\end{align*}
	which proves continuity. Since $[r_0,6]\times K$ is compact, the map is uniformly continuous, and \eqref{2.54} follows.
\end{proof}

We now show that the subcritical mountain-pass levels converge to the critical level $c_6$.

\begin{lemma}\label{lemma2.5}
	We have
	\begin{align*}
		\lim_{n \to \infty} c_{p_n} = c_{6}.
	\end{align*}
\end{lemma}

\begin{proof}
	Fix $\varepsilon > 0$. By the definition of $c_6$, there exists a path $\gamma_\varepsilon \in \Gamma$ such that
	\begin{align*}
		\max_{t \in [0, 1]} J(\gamma_\varepsilon(t))\leq c_6 + \varepsilon.
	\end{align*}
	Set $K_\varepsilon:=\gamma_\varepsilon([0,1])$. Since $K_\varepsilon$ is compact in $H_0^1(\Omega)$, Lemma \ref{lemma2.4} implies
	\begin{align*}
		\sup_{t\in[0,1]} \left| \frac1{p_n}\int_\Omega|\gamma_\varepsilon(t)|^{p_n}\,\mathrm{d}x -\frac16\int_\Omega|\gamma_\varepsilon(t)|^6\,\mathrm{d}x \right|\to 0.
	\end{align*}
	Hence, for all sufficiently large $n$,
	\begin{align*}
		|J_{p_n}(\gamma_\varepsilon(t))-J(\gamma_\varepsilon(t))|<\varepsilon \quad \text{for all }t\in[0,1].
	\end{align*}
	It follows that
	\begin{align*}
		c_{p_n} \leq \max_{t \in [0, 1]} J_{p_n}(\gamma_\varepsilon(t)) \leq \max_{t \in [0, 1]} J(\gamma_\varepsilon(t)) + \varepsilon \leq c_6 + 2\varepsilon.
	\end{align*}
	As $\varepsilon > 0$ is arbitrary,
	\begin{align*}
		\limsup_{n \to +\infty} c_{p_n} \leq c_{6}.
	\end{align*}

	For the reverse inequality, let $p\in(2,6)$ and $u\in\mathcal{S}_c$. Young's inequality yields
	\begin{align*}
		J_p(u)-J(u)
		& =\frac16\int_\Omega|u|^6\,\mathrm{d}x -\frac1p\int_\Omega|u|^p\,\mathrm{d}x \\
		& \geq \left(\frac16-\frac{p-2}{4p}\right) \int_\Omega|u|^6\,\mathrm{d}x -\frac{6-p}{4p}\int_\Omega|u|^2\,\mathrm{d}x \\
		& =\frac{6-p}{12p}\int_\Omega|u|^6\,\mathrm{d}x -\frac{6-p}{4p}c \\
		& \geq-\frac{6-p}{4p}c.
	\end{align*}
	Therefore, for every $\gamma\in\Gamma$,
	\begin{align*}
		\max_{t\in[0,1]}J_p(\gamma(t)) \geq \max_{t\in[0,1]}J(\gamma(t))-\frac{6-p}{4p}c \geq c_6-\frac{6-p}{4p}c.
	\end{align*}
	Taking the infimum over $\Gamma$, we obtain
	\begin{align*}
		c_p\geq c_6-\frac{6-p}{4p}c.
	\end{align*}
	In particular,
	\begin{align*}
		\liminf_{n\to+\infty}c_{p_n}\geq c_6.
	\end{align*}
	Together with the upper estimate, this completes the proof.
\end{proof}

Combining \eqref{2.53} with Lemma \ref{lemma2.5}, we obtain an immediate consequence.

\begin{corollary}\label{corollary2.6}
	There exists a constant $C_{\rm{low}} > 0$, independent of $n$, such that
	\begin{align*}
		\lambda_n \geq -C_{\rm{low}}\quad \text{for all }n.
	\end{align*}
\end{corollary}

Indeed, $p_n>\frac{14}{3}>4$, so both coefficients on the left-hand side of \eqref{2.53} are positive. As $\{c_{p_n}\}$ is bounded by Lemma \ref{lemma2.5}, the asserted lower bound follows.

To prove Theorem \ref{theorem1.2}, we must distinguish the local minimizer of $J$ from the positive solution obtained through the subcritical approximation procedure. The next lemma provides the energy separation between the local minimum and the critical mountain-pass level $c_6$.

\begin{lemma}\label{lemma2.7}
	For every $c\in (0,c_0)$, the functional $J$ admits a local minimizer $u_1^*$ on $\mathcal{S}_c$ such that
	\begin{align}\label{2.55}
		J(u_1^*) < c_6.
	\end{align}
\end{lemma}

\begin{proof}
	Let $R$ and $w_1$ be as in Lemma \ref{lemma2.2}, and consider the closed subset
	\begin{align*}
		\mathcal{K}_R :=\left\{u\in\mathcal{S}_c\colon \int_\Omega|\nabla u|^2\,\mathrm{d}x\leq R\right\}.
	\end{align*}
	Define
	\begin{align}\label{2.56}
		m:=\inf_{u\in\mathcal{K}_R}J(u).
	\end{align}
	Since
	\begin{align*}
		\int_\Omega|\nabla w_1|^2\,\mathrm{d}x<\frac{R}{4},
	\end{align*}
	we have $w_1\in\mathcal{K}_R$, and therefore
	\begin{align}\label{2.57}
		m\leq J(w_1).
	\end{align}
	Moreover, Lemma \ref{lemma2.2} gives
	\begin{align}\label{2.58}
		J(w_1)<\inf_{u\in\mathcal{U}_R}J(u).
	\end{align}
	On the other hand, by \eqref{2.49},
	\begin{align*}
		\int_\Omega|\nabla w_2|^2\,\mathrm{d}x>2R.
	\end{align*}
	Thus, every path $\gamma \in \Gamma$ connecting $w_1$ to $w_2$ intersects $\mathcal{U}_R$. It follows that
	\begin{align}\label{2.59}
		c_6\geq\inf_{u\in\mathcal{U}_R}J(u)>J(w_1)\geq m.
	\end{align}

	It remains to show that the infimum in \eqref{2.56} is achieved at an interior point of $\mathcal{K}_R$. Let $\{v_n\}_{n\in\mathbb{N}}\subset\mathcal{K}_R$ be a minimizing sequence for $m$. Since
	\begin{align*}
		\int_\Omega|\nabla v_n|^2\,\mathrm{d}x\leq R,
	\end{align*}
	the sequence $\{v_n\}_{n\in\mathbb{N}}$ is bounded in $H_0^1(\Omega)$. After passing to a subsequence, we may assume that
	\begin{alignat*}{2}
		v_n&\rightharpoonup v\quad&&\text{in }H_0^1(\Omega),\\
		v_n&\to v\quad&&\text{in }L^2(\Omega),\\
		v_n(x)&\to v(x)\quad&&\text{for a.e.\,}x\in\Omega.
	\end{alignat*}
	Consequently,
	\begin{align*}
		\int_\Omega|v|^2\,\mathrm{d}x =\lim_{n\to\infty}\int_\Omega|v_n|^2\,\mathrm{d}x=c,
	\end{align*}
	which means that $v\in\mathcal{S}_c$. Furthermore, weak lower semicontinuity gives
	\begin{align*}
		q:=\int_\Omega|\nabla v|^2\,\mathrm{d}x\leq R,
	\end{align*}
	so $v\in\mathcal{K}_R$.

	Set $z_n:=v_n-v$, so that $z_n\rightharpoonup0$ in $H_0^1(\Omega)$. After extracting a subsequence, we may assume that
	\begin{align}\label{2.60}
		\int_\Omega|\nabla z_n|^2\,\mathrm{d}x\to\delta\ge0.
	\end{align}
	Hence,
	\begin{align*}
		\int_\Omega|\nabla v_n|^2\,\mathrm{d}x =q+\delta+o_n(1).
	\end{align*}
	As $v_n\in\mathcal{K}_R$, we have $q+\delta\leq R,$ and in particular $0\leq\delta\leq R$. The Brezis-Lieb lemma, the Sobolev inequality, and \eqref{2.60} imply
	\begin{align}\label{2.64}
		\liminf_{n\to\infty}\bigl(J(v_n)-J(v)\bigr) \geq \frac{a}{2}\delta +\frac{b}{2}q\delta +\frac{b}{4}\delta^2 -\frac{\delta^3}{6S^3}.
	\end{align}
	Suppose that $\delta>0$. Since $\delta\leq R$, inequalities \eqref{2.3} and \eqref{2.64} lead to
	\begin{align*}
		\liminf_{n\to\infty}\bigl(J(v_n)-J(v)\bigr)
		& \geq \delta\left(\frac{a}{2}-\frac{\delta^2}{6S^3}\right) +\frac{b}{2}q\delta+\frac{b}{4}\delta^2 \\
		& \geq\frac{3a}{8}\delta+\frac{b}{2}q\delta+\frac{b}{4}\delta^2>0.
	\end{align*}
	However, $v\in\mathcal{K}_R$ and therefore $J(v)\geq m$. We would obtain
	\begin{align*}
		m=\lim_{n\to\infty}J(v_n)>J(v)\geq m,
	\end{align*}
	a contradiction. Hence $\delta=0$, and \eqref{2.60} implies $v_n\to v$ in $H_0^1(\Omega)$. In particular, $J(v)=m.$

	We now verify that $v$ belongs to the interior of $ \mathcal{K}_R$, relative to $ \mathcal{S}_c$. Suppose, on the contrary, that
	\begin{align*}
		\int_\Omega|\nabla v|^2\,\mathrm{d}x=R.
	\end{align*}
	Then $v\in\mathcal{U}_R$, and \eqref{2.58} as well as \eqref{2.57} imply
	\begin{align*}
		m=J(v)\geq\inf_{u\in\mathcal{U}_R}J(u)>J(w_1)\geq m,
	\end{align*}
	which is impossible. Therefore,
	\begin{align*}
		\int_\Omega|\nabla v|^2\,\mathrm{d}x<R.
	\end{align*}
	Thus, $v$ is an interior point of $\mathcal{K}_R$ relative to $ \mathcal{S}_c$, and hence a local minimizer of $J$ on $ \mathcal{S}_c$.

	Replacing $v$ by $|v|$ if necessary, we may assume that $v\geq0$. The Lagrange multiplier principle then provides $\lambda\in\mathbb{R}$ such that
	\begin{align*}
		-\left(a+b\int_\Omega|\nabla v|^2\,\mathrm{d}x\right)\Delta v +\lambda v=v^5 \quad\text{in }\Omega.
	\end{align*}
	Standard elliptic regularity and the strong maximum principle imply that $v>0$ in $\Omega$. Setting $u_1^*:=v$, inequality \eqref{2.59} gives $J(u_1^*)=m<c_6,$ which proves \eqref{2.55}.
\end{proof}

\section{Uniform Bounds for the Lagrange Multipliers}\label{sec3}

The rescaling analysis developed in this section is inspired by the concentration-compactness and blow-up frameworks for critical elliptic equations. We refer to the works of Chang, Liu, and Yan \cite{Chang-Liu-Yan-2025}, Esposito and Petralla \cite{Esposito-Petralla-2011}, Gidas and Spruck \cite{Gidas-Spruck-1981}, Lions \cite{Lions-1985-a,Lions-1985-b}, Naimen \cite{Naimen-2014-a,Naimen-2014-b}, Struwe \cite{Struwe-1984}, and Wang and Chang \cite{Wang-Chang-2024}. The classical approach of deriving  uniform estimates through blow-up analysis and Liouville-type theorems dates back to Gidas and Spruck \cite{Gidas-Spruck-1981}, while semilinear problems on unbounded domains provide the analytical foundation for studying expanding domains, as illustrated by Esteban and Lions \cite{Esteban-Lions-1983}.

In our nonlocal Kirchhoff setting, the second variation of the energy functional is a positive semidefinite rank-one perturbation of an underlying semilinear quadratic form. This structure allows us to exploit the uniform Morse index bound from the parameterized minimax construction by localizing the problem and counting pairwise disjoint unstable regions. Related arguments involving finite Morse index and stability for semilinear elliptic equations can be found in Dupaigne \cite{Dupaigne-2011}, de Figueiredo and Yang \cite{deFigueiredo-Yang-2003}, Farina \cite{Farina-2007}, and Petralla \cite{Petralla-2013}.

\begin{theorem}\label{theorem3.1}
	The sequence of Lagrange multipliers $\{\lambda_n\}_{n\in\mathbb{N}}$ associated with the subcritical mountain-pass solutions constructed in Section \ref{sec2} is bounded from above.
\end{theorem}

We begin with an elementary observation concerning rank-one perturbations, which allows us to transfer the Morse index information from the Kirchhoff second variation to the corresponding semilinear problem.

\begin{lemma}\label{lemma3.2}
	Let $V$ be a real Hilbert space, let $Q_0$ be a quadratic form on $V$, let $L\colon V\to\mathbb{R}$ be linear, and assume that $A,b>0$. If
	\begin{align*}
		Q(\phi)=A Q_0(\phi)+2bL(\phi)^2,
	\end{align*}
	then
	\begin{align*}
		m(Q_0)\le m(Q)+1.
	\end{align*}
\end{lemma}

\begin{proof}
	The assertion is immediate if $m(Q)=+\infty$. Otherwise, suppose that
	\begin{align*}
		m(Q_0)\ge m(Q)+2.
	\end{align*}
	We may then choose a subspace $E\subset V$ of dimension $m(Q)+2$ on which $Q_0$ is negative definite. As the restriction $L|_E$ has rank at most one,
	\begin{align*}
		\dim(E\cap\ker L)\ge \dim E-1=m(Q)+1.
	\end{align*}
	On $E\cap\ker L$ the rank-one term vanishes, so $Q(\phi)=AQ_0(\phi)<0$ for every nonzero $\phi\in E\cap\ker L$. This contradicts the definition of $m(Q)$ and completes the proof.
\end{proof}

The next lemma provides the quantitative localization principle for expanding domains. Its proof is inspired by Figalli and Zhang \cite[Proposition 2.6]{Figalli-Zhang-2024}, where a covering is divided into finitely many families of disjoint sets, allowing the Morse index bound to control the number of unstable regions. We adapt this principle to expanding domains and a diverging nonlinear coefficient. The underlying idea that a solution with finite Morse index can possess only finitely many mutually disjoint unstable regions is well known. Related results can be found in the works of Dupaigne \cite{Dupaigne-2011}, de Figueiredo and Yang \cite{deFigueiredo-Yang-2003}, Farina \cite{Farina-2007}, and Petralla \cite{Petralla-2013}.

\begin{lemma}\label{lemma3.3}
	Let $G_n\subset\mathbb{R}^3$ be bounded open sets, let $p_n\in[p_*,6]$ for some fixed $p_*>2$, and let $\psi_n\ge0$ satisfy
	\begin{align}\label{3.1}
		-\Delta \psi_n+\psi_n=\rho_n \psi_n^{p_n-1}\quad\text{in }G_n, \quad \psi_n\in H_0^1(G_n),
	\end{align}
	with
	\begin{align}\label{3.2}
		\rho_n\to+\infty, \quad \int_{G_n}\psi_n^2\,\mathrm{d}x=1, \quad \sup_n\int_{G_n}|\nabla \psi_n|^2\,\mathrm{d}x<+\infty.
	\end{align}
	Define the quadratic forms
	\begin{align*}
		\mathfrak{r}_n(\phi) :=\int_{G_n}(|\nabla\phi|^2+\phi^2)\,\mathrm{d}x -(p_n-1)\rho_n\int_{G_n}\psi_n^{p_n-2}\phi^2\,\mathrm{d}x, \quad \phi\in H_0^1(G_n).
	\end{align*}
	Then the Morse indices $m(\mathfrak{r}_n)$ cannot remain uniformly bounded.
\end{lemma}

\begin{proof}
	Suppose, to the contrary, that there exists a constant $M \in \mathbb{N}$ such that $m(\mathfrak{r}_n) \leq M$ along a subsequence, which we continue to index by $n$. We extend each $\psi_n$ by zero outside $G_n$ and divide the proof into six steps.

	{\bf Step 1: Local $L^2$-vanishing on balls of fixed radius.}\\
	We claim that, for every fixed radius $R>0$,
	\begin{align}\label{3.3}
		\omega_n(R):=\sup_{y\in\mathbb{R}^3}\int_{B_R(y)}\psi_n^2\,\mathrm{d}x\to 0.
	\end{align}
	Suppose otherwise. Then there exist $R,\delta > 0$ and a sequence of centers $\{y_n\}_{n\in\mathbb{N}} \subset \mathbb{R}^3$ such that
	\begin{align*}
		\int_{B_R(y_n)}\psi_n^2\,\mathrm{d}x\ge\delta.
	\end{align*}
	Choose $\eta_n\in C_c^\infty(B_{2R}(y_n))$ such that
	\begin{align*}
		0\le\eta_n\le1,\quad \eta_n\equiv1\quad \text{on }B_R(y_n),\quad |\nabla\eta_n|\le C/R.
	\end{align*}
	Testing \eqref{3.1} with $\eta_n^2\psi_n$, we find
	\begin{align*}
		\rho_n\int_{G_n}\eta_n^2\psi_n^{p_n}\,\mathrm{d}x =\int_{G_n}\eta_n^2(|\nabla \psi_n|^2+\psi_n^2)\,\mathrm{d}x +2\int_{G_n}\eta_n \psi_n\nabla\eta_n\cdot\nabla \psi_n\,\mathrm{d}x\le C_R,
	\end{align*}
	where $C_R > 0$ is independent of $n$, by \eqref{3.2}. On the other hand, $\eta_n\equiv1$ on $B_R(y_n)$. H\"{o}lder's inequality therefore implies
	\begin{align*}
		\int_{G_n}\eta_n^2\psi_n^{p_n}\,\mathrm{d}x
		& \ge \int_{B_R(y_n)}\psi_n^{p_n}\,\mathrm{d}x \ge |B_R|^{1-p_n/2} \left(\int_{B_R(y_n)}\psi_n^2\,\mathrm{d}x\right)^{p_n/2}\\
		&\ge c_{R,\delta,p_*}>0,
	\end{align*}
	where
	\begin{align*}
		c_{R,\delta,p_*} :=\min_{p\in[p_*,6]}|B_R|^{1-p/2}\delta^{p/2}>0.
	\end{align*}
	Consequently, $\rho_n c_{R,\delta,p_*}\leq C_R$, contradicting $\rho_n\to+\infty$. This proves \eqref{3.3}.

	{\bf Step 2: A slowly diverging scale $L_n$ and the cube decomposition.}\\
	For each $k\in\mathbb{N}$, property \eqref{3.3} with $R=10k$ provides an integer $N_k$ such that
	\begin{align*}
		n\ge N_k\quad\text{implies}\quad
		\omega_n(10k)\le \frac1k.
	\end{align*}
	Without loss of generality, we may take $N_1<N_2<\cdots$. For every $n\ge N_1$, let $k_n$ be the unique integer satisfying
	\begin{align*}
		N_{k_n}\le n<N_{k_n+1},
	\end{align*}
	and set $L_n:=k_n$. Then $L_n\to+\infty$. Moreover,
	\begin{align}\label{3.4}
		\sup_{y\in\mathbb{R}^3}\int_{B_{10L_n}(y)}\psi_n^2\,\mathrm{d}x =\omega_n(10L_n)=\omega_n(10k_n) \le \frac1{k_n}=\frac1{L_n}\to 0.
	\end{align}
	For each lattice index $j=(j_1,j_2,j_3)\in\mathbb{Z}^3$, define
	\begin{align*}
		Q_{n,j}:=L_nj+\left(-\frac{L_n}{2},\frac{L_n}{2}\right)^3, \quad Q_{n,j}^*:=L_nj+\left(-\frac{3L_n}{2},\frac{3L_n}{2}\right)^3.
	\end{align*}
	Thus, $Q_{n,j}$ is the cube of side length $L_n$ centered at the lattice point $L_nj$, and the family $\{Q_{n,j}\}_{j\in\mathbb{Z}^3}$ covers $\mathbb{R}^3$ up to the boundaries of the cubes, with pairwise disjoint interiors. The enlarged cube $Q_{n,j}^*$ has the same center and side length $3L_n$. Choose $\eta_{n,j}\in C_c^\infty(Q_{n,j}^*)$ such that
	\begin{align*}
		0\leq \eta_{n,j} \leq 1, \quad \eta_{n,j}\equiv1\quad \text{on }Q_{n,j}, \quad|\nabla\eta_{n,j}|\le \frac{C}{L_n}.
	\end{align*}

	{\bf Step 3: The quadratic form identity and unstable cubes.}\\
	For any measurable set $E \subset \mathbb{R}^3$, define
	\begin{align*}
		m_n(E):=\int_{G_n\cap E}\psi_n^2\,\mathrm{d}x, \quad \nu_n(E):=\rho_n\int_{G_n\cap E}\psi_n^{p_n}\,\mathrm{d}x.
	\end{align*}
	Let $\eta$ be a compactly supported Lipschitz function. Testing \eqref{3.1} with $\eta^2\psi_n$ and using
	\begin{align*}
		|\nabla(\eta\psi_n)|^2 = \eta^2|\nabla\psi_n|^2 + \psi_n^2|\nabla\eta|^2 + 2\eta\psi_n\nabla\eta\cdot\nabla\psi_n,
	\end{align*}
	we obtain the exact identity
	\begin{align*}
		\mathfrak{r}_n(\eta \psi_n) =\int_{G_n} \psi_n^2|\nabla\eta|^2\,\mathrm{d}x -(p_n-2)\rho_n\int_{G_n}\eta^2\psi_n^{p_n}\,\mathrm{d}x.
	\end{align*}
	In particular,
	\begin{align}\label{3.5}
		\mathfrak{r}_n(\eta_{n,j}\psi_n) \le C L_n^{-2}m_n(Q_{n,j}^*)-(p_*-2)\nu_n(Q_{n,j}).
	\end{align}
	We now identify those cubes on which the nonlinear contribution dominates the localization error in \eqref{3.5}. Set
	\begin{align}\label{3.6}
		 \mathcal{I}_n^-:=\left\{j\in\mathbb{Z}^3\colon (p_*-2)\nu_n(Q_{n,j}) >2C L_n^{-2}m_n(Q_{n,j}^*)\right\}, \quad  \mathcal{I}_n^0:=\mathbb{Z}^3\setminus \mathcal{I}_n^-.
	\end{align}
	By construction, every index $j\in  \mathcal{I}_n^-$ determines a strictly negative direction. Indeed,  \eqref{3.5} and \eqref{3.6} imply
	\begin{align}\label{3.7}
		\mathfrak{r}_n(\eta_{n,j}\psi_n) <-\frac{p_*-2}{2}\nu_n(Q_{n,j})<0.
	\end{align}

	{\bf Step 4: Separation of supports and a bound for the number of unstable cubes.}\\
	To obtain test functions with pairwise disjoint supports, we partition the unstable indices according to their coordinate congruence classes modulo $4$. For each $\alpha=(\alpha_1,\alpha_2,\alpha_3)\in\{0,1,2,3\}^3$, define
	\begin{align*}
		 \mathcal{I}_{n,\alpha}^-:=\left\{j\in \mathcal{I}_n^-\colon
		j_\ell\equiv\alpha_\ell \pmod 4,\, \ell=1,2,3\right\}.
	\end{align*}
	These $4^3=64$ classes form a partition of $ \mathcal{I}_n^-$. If $j\ne k$ belong to the same class, their centers differ by at least $4L_n$ in some coordinate. As the enlarged cubes $Q_{n,j}^*$ and $Q_{n,k}^*$ have side length $3L_n$, they are disjoint, namely
	\begin{align*}
		Q_{n,j}^*\cap Q_{n,k}^*=\varnothing.
	\end{align*}
	Suppose that $\# \mathcal{I}_n^->64M$. By the pigeonhole principle,  there exists a congruence class $ \mathcal{I}_{n,\alpha}^-$ containing at least $M+1$ indices. For these indices, the functions $\eta_{n,j}\psi_n$ have pairwise disjoint supports and, by \eqref{3.7}, strictly negative quadratic form values. As $\mathfrak{r}_n$ is local, every nontrivial finite linear combination satisfies
	\begin{align*}
		\mathfrak{r}_n\!\left(\sum_j a_j\eta_{n,j}\psi_n\right) =\sum_j a_j^2\mathfrak{r}_n(\eta_{n,j}\psi_n)<0.
	\end{align*}
	Hence, these functions span a subspace of dimension at least $(M+1)$ on which $\mathfrak{r}_n$ is negative definite. This contradicts $m(\mathfrak{r}_n) \leq M$. We conclude that
	\begin{align}\label{3.8}
		\# \mathcal{I}_n^-\le64M.
	\end{align}

	{\bf Step 5: Vanishing of the nonlinear energy on the stable complement.}\\
	For $j\in \mathcal{I}_n^0$, the definition of $ \mathcal{I}_n^-$ gives
	\begin{align}\label{3.9}
		\nu_n(Q_{n,j}) \le \frac{2C}{p_*-2}L_n^{-2}m_n(Q_{n,j}^*).
	\end{align}
	We sum this inequality over the stable indices $j\in \mathcal{I}_n^0$. Since the cubes $Q_{n,j}$ have pairwise disjoint interiors and $\nu_n$ is absolutely continuous with respect to the Lebesgue measure,
	\begin{align*}
		\nu_n\left(\bigcup_{j\in \mathcal{I}_n^0}Q_{n,j}\right) \le \sum_{j\in \mathcal{I}_n^0}\nu_n(Q_{n,j}).
	\end{align*}
	Moreover, the enlarged cubes $Q_{n,j}^*$ have uniformly bounded overlap multiplicity. Indeed, if $x\in Q_{n,j}^*$, then
	\begin{align*}
		\left|\frac{x_\ell}{L_n}-j_\ell\right|<\frac32, \quad \ell=1,2,3.
	\end{align*}
	For each fixed $x$, there are at most three possible integers $j_\ell$ satisfying this inequality in each coordinate. Therefore,
	\begin{align*}
		\sum_{j\in\mathbb{Z}^3}\mathbf 1_{Q_{n,j}^*}(x)\le 27 \quad\text{for a.e.\,}x\in\mathbb{R}^3.
	\end{align*}
	The particular value of this constant is unimportant; what matters is that it is independent of $n$. Consequently,
	\begin{align*}
		\sum_{j\in \mathcal{I}_n^0}m_n(Q_{n,j}^*)
		& =\sum_{j\in \mathcal{I}_n^0} \int_{G_n}\psi_n^2\mathbf 1_{Q_{n,j}^*}\,\mathrm{d}x \\
		& =\int_{G_n}\psi_n^2 \left(\sum_{j\in \mathcal{I}_n^0}\mathbf 1_{Q_{n,j}^*}\right)\,\mathrm{d}x \\
		& \le 27\int_{G_n}\psi_n^2\,\mathrm{d}x=27.
	\end{align*}
	Combining this estimate with \eqref{3.9} and absorbing the fixed constants into $C$, we obtain
	\begin{align}\label{3.10}
		\nu_n\left(\bigcup_{j\in \mathcal{I}_n^0}Q_{n,j}\right) \le C L_n^{-2}\sum_{j\in \mathcal{I}_n^0}m_n(Q_{n,j}^*) \le C L_n^{-2}\to 0.
	\end{align}

	{\bf Step 6: Neighborhood cutoff estimates.}\\
	For $A\subset\mathbb{R}^3$ and $a>0$, let
	\begin{align*}
		A^{\langle a\rangle}:=\left\{x\in\mathbb{R}^3\colon \operatorname{dist}(x,A)<a\right\}
	\end{align*}
	denote the open $a$-neighborhood of $A$. For any family of sets $\{A_i\}_{i\in I}$, we have
	\begin{align}\label{3.11}
		\left(\bigcup_{i\in I}A_i\right)^{\langle a\rangle} =\bigcup_{i\in I}A_i^{\langle a\rangle}.
	\end{align}
	Set
	\begin{align*}
		 \mathcal{C}_n:=\bigcup_{j\in \mathcal{I}_n^-}Q_{n,j}.
	\end{align*}
	Each cube $Q_{n,j}$ is centered at $L_nj$ and has side length $L_n$. Hence, every point in $Q_{n,j}$ lies at a distance of at most $(\sqrt3/2)L_n$ from its center. It follows that
	\begin{align*}
		Q_{n,j}^{\langle L_n\rangle} \subset B_{(1+\sqrt3/2)L_n}(L_nj) \subset B_{10L_n}(L_nj).
	\end{align*}
	By \eqref{3.11},
	\begin{align*}
		 \mathcal{C}_n^{\langle L_n\rangle} =\bigcup_{j\in \mathcal{I}_n^-}Q_{n,j}^{\langle L_n\rangle} \subset\bigcup_{j\in \mathcal{I}_n^-}B_{10L_n}(L_nj).
	\end{align*}
	Combining \eqref{3.8} with \eqref{3.4}, we obtain
	\begin{align}\label{3.12}
		\int_{ \mathcal{C}_n^{\langle L_n\rangle}}\psi_n^2\,\mathrm{d}x \le \sum_{j\in \mathcal{I}_n^-} \int_{B_{10L_n}(L_nj)}\psi_n^2\,\mathrm{d}x \le64M\sup_{y\in\mathbb{R}^3} \int_{B_{10L_n}(y)}\psi_n^2\,\mathrm{d}x \to 0.
	\end{align}
	If $ \mathcal{I}_n^-=\varnothing$, set $\chi_n\equiv1$. Otherwise, define
	\begin{align*}
		\chi_n(x):=\min\left\{1,\frac{\operatorname{dist}(x, \mathcal{C}_n)}{L_n}\right\}.
	\end{align*}
	By construction, $\chi_n^2\psi_n\in H_0^1(G_n)$, and $0\le\chi_n\le1$,
	\begin{align*}
		\chi_n=0\quad \text{on } \mathcal{C}_n,\quad
		\chi_n=1\quad \text{on }\mathbb{R}^3\setminus \mathcal{C}_n^{\langle L_n\rangle},
		\quad |\nabla\chi_n|\le L_n^{-1}\quad\text{a.e.\,in }\mathbb{R}^3.
	\end{align*}
	Since the lattice cubes $\{Q_{n,j}\}_{j\in\mathbb{Z}^3}$ cover $\mathbb{R}^3$ up to their boundaries and have pairwise disjoint interiors,
	\begin{align*}
		\mathbb{R}^3\setminus \mathcal{C}_n =\bigcup_{j\in \mathcal{I}_n^0}Q_{n,j}
	\end{align*}
	up to a set of Lebesgue measure zero. Using $\chi_n=0$ on $ \mathcal{C}_n$, $0\le\chi_n\le1$, the definition of $\nu_n$, and \eqref{3.10}, we find
	\begin{equation}\label{3.13}
		\begin{aligned}
			\rho_n\int_{G_n}\chi_n^2\psi_n^{p_n}\,\mathrm{d}x
			& =\rho_n\int_{G_n\setminus \mathcal{C}_n}\chi_n^2\psi_n^{p_n}\,\mathrm{d}x \le \rho_n\int_{G_n\cap\left(\displaystyle\bigcup_{j\in \mathcal{I}_n^0}Q_{n,j}\right)} \psi_n^{p_n}\,\mathrm{d}x \\
			& =\nu_n\left(\bigcup_{j\in \mathcal{I}_n^0}Q_{n,j}\right) \le C L_n^{-2}\to 0.
		\end{aligned}
	\end{equation}
	Testing \eqref{3.1} with $\chi_n^2\psi_n$ and applying \eqref{3.13}, we obtain
	\begin{align}\label{3.14}
		\int_{G_n}\nabla\psi_n\cdot\nabla(\chi_n^2\psi_n)\,\mathrm{d}x +\int_{G_n}\chi_n^2\psi_n^2\,\mathrm{d}x =\rho_n\int_{G_n}\chi_n^2\psi_n^{p_n}\,\mathrm{d}x=o(1).
	\end{align}
	As
	\begin{align*}
		\nabla(\chi_n^2\psi_n) =\chi_n^2\nabla\psi_n+2\chi_n\psi_n\nabla\chi_n,
	\end{align*}
	identity \eqref{3.14} becomes
	\begin{align*}
		\int_{G_n}\chi_n^2|\nabla\psi_n|^2\,\mathrm{d}x +\int_{G_n}\chi_n^2\psi_n^2\,\mathrm{d}x +2\int_{G_n}\chi_n\psi_n\nabla\chi_n\cdot\nabla\psi_n\,\mathrm{d}x =o(1).
	\end{align*}
	Consequently,
	\begin{align*}
		\int_{G_n}\chi_n^2|\nabla\psi_n|^2\,\mathrm{d}x +\int_{G_n}\chi_n^2\psi_n^2\,\mathrm{d}x \le o(1) +2\left|\int_{G_n}\chi_n\psi_n\nabla\chi_n\cdot\nabla\psi_n\,\mathrm{d}x\right|.
	\end{align*}
	Young's inequality, applied pointwise, gives
	\begin{align*}
		2\bigl|\chi_n\psi_n\nabla\chi_n\cdot\nabla\psi_n\bigr| \le \frac12\chi_n^2|\nabla\psi_n|^2 +2\psi_n^2|\nabla\chi_n|^2.
	\end{align*}
	Integrating this inequality over $G_n$, we arrive at
	\begin{equation}\label{3.15}
		\begin{aligned}
			\frac12\int_{G_n}\chi_n^2|\nabla\psi_n|^2\,\mathrm{d}x +\int_{G_n}\chi_n^2\psi_n^2\,\mathrm{d}x
			& \le o(1)+2\int_{G_n}\psi_n^2|\nabla\chi_n|^2\,\mathrm{d}x \\
			& \le o(1)+\frac{2}{L_n^2}\int_{G_n}\psi_n^2\,\mathrm{d}x \\
			& =o(1)+\frac{2}{L_n^2}=o(1),
		\end{aligned}
	\end{equation}
	where we used $|\nabla\chi_n|\le L_n^{-1}$, $\int_{G_n}\psi_n^2\,\mathrm{d}x=1$, and $L_n\to+\infty$.

	Finally, $\chi_n\equiv1$ on $\mathbb{R}^3\setminus \mathcal{C}_n^{\langle L_n\rangle}$. Thus, \eqref{3.15} implies
	\begin{align*}
		\int_{G_n\setminus \mathcal{C}_n^{\langle L_n\rangle}}\psi_n^2\,\mathrm{d}x =\int_{G_n\setminus \mathcal{C}_n^{\langle L_n\rangle}}\chi_n^2\psi_n^2\,\mathrm{d}x \le\int_{G_n}\chi_n^2\psi_n^2\,\mathrm{d}x \to 0.
	\end{align*}
	On the other hand, \eqref{3.12} shows that
	\begin{align*}
		\int_{G_n\cap \mathcal{C}_n^{\langle L_n\rangle}}\psi_n^2\,\mathrm{d}x \le \int_{ \mathcal{C}_n^{\langle L_n\rangle}}\psi_n^2\,\mathrm{d}x \to 0,
	\end{align*}
	where $\psi_n$ is understood as its zero extension outside $G_n$. Combining these two estimates, we obtain
	\begin{align*}
		1=\int_{G_n}\psi_n^2\,\mathrm{d}x =\int_{G_n\cap \mathcal{C}_n^{\langle L_n\rangle}}\psi_n^2\,\mathrm{d}x +\int_{G_n\setminus \mathcal{C}_n^{\langle L_n\rangle}}\psi_n^2\,\mathrm{d}x \to 0,
	\end{align*}
	a contradiction. Hence, the Morse indices $m(\mathfrak{r}_n)$ cannot remain uniformly bounded, which completes the proof of Lemma \ref{lemma3.3}.
\end{proof}

\begin{proof}[Proof of Theorem \ref{theorem3.1}]
	For brevity, write $u_n:=u_{p_n}$ and set
	\begin{align*}
		e_n:=\int_\Omega|\nabla u_n|^2\,\mathrm{d}x.
	\end{align*}
	By Lemma \ref{lemma2.5}, the mountain-pass energy levels $c_{p_n}=J_{p_n}(u_n)$ form a bounded sequence. Recall the identity \eqref{2.53}:
	\begin{align}\label{3.16}
		\left(\frac12-\frac1{p_n}\right)ae_n +\left(\frac14-\frac1{p_n}\right)be_n^2 =\frac{c\lambda_n}{p_n}+c_{p_n}.
	\end{align}
	Suppose, to obtain a contradiction, that $\{\lambda_n\}_{n\in\mathbb{N}}$ is unbounded from above. Passing to a subsequence, we may assume that $\lambda_n\to+\infty$. Identity \eqref{3.16} then forces $e_n\to+\infty$. Dividing \eqref{3.16} by $e_n^2$ and recalling that $p_n\to 6^-$, we obtain
	\begin{align*}
		\frac{\lambda_n}{e_n^2}\to \frac{b}{2c}.
	\end{align*}
	Define
	\begin{align*}
		 \mathcal{A}_n:=a+be_n, \quad \tau_n:=\frac{\lambda_n}{ \mathcal{A}_n}.
	\end{align*}
	It follows that
	\begin{align}\label{3.17}
		\tau_n\sim\frac{e_n}{2c}\to+\infty, \quad \frac{ \mathcal{A}_n}{\tau_n}=\frac{ \mathcal{A}_n^2}{\lambda_n}\to 2bc.
	\end{align}

	We now introduce a mass-preserving rescaling. Define
	\begin{align}\label{3.18}
		\tilde{\Omega}_n:=\sqrt{\tau_n}\,\Omega, \quad \zeta_n(y):=\frac{1}{\sqrt c\,\tau_n^{3/4}} u_n\!\left(\frac{y}{\sqrt{\tau_n}}\right), \quad y\in\tilde{\Omega}_n.
	\end{align}
	The equation for $u_n$ can be written as
	\begin{align*}
		-\Delta u_n+\tau_nu_n= \mathcal{A}_n^{-1}u_n^{p_n-1}.
	\end{align*}
	A change of variables shows that $\zeta_n\in H_0^1(\tilde{\Omega}_n)$ satisfies
	\begin{align*}
		-\Delta\zeta_n+\zeta_n =\sigma_n\zeta_n^{p_n-1} \quad\text{in }\tilde{\Omega}_n,
	\end{align*}
	where
	\begin{align*}
		\sigma_n :=c^{\frac{p_n-2}{2}} \mathcal{A}_n^{-1} \tau_n^{\frac{3p_n-10}{4}} =c^{\frac{p_n-2}{2}} \left(\frac{ \mathcal{A}_n}{\tau_n}\right)^{-1} \tau_n^{\frac{3p_n-14}{4}}.
	\end{align*}
	By \eqref{3.17},
	\begin{align*}
		\frac{ \mathcal{A}_n}{\tau_n}\longrightarrow2bc>0.
	\end{align*}
	Moreover, $p_n \to 6^-$, so the exponent $\frac{3p_n-14}{4}$ is bounded away from zero for all sufficiently large $n$. Together with $\tau_n \to +\infty$, this implies
	\begin{align*}
		\lim_{n\to\infty}\sigma_n = +\infty.
	\end{align*}
	The normalization in \eqref{3.18} also yields
	\begin{align*}
		\int_{\tilde{\Omega}_n}\zeta_n^2\,\mathrm{d}y=1\quad\text{and}\quad \int_{\tilde{\Omega}_n}|\nabla\zeta_n|^2\,\mathrm{d}y =\frac{e_n}{c\tau_n}\to 2.
	\end{align*}

	Next, consider the semilinear quadratic form
	\begin{align*}
		\mathfrak{q}_n(\psi) :=\int_{\tilde{\Omega}_n}(|\nabla\psi|^2+\psi^2)\,\mathrm{d}y -(p_n-1)\sigma_n \int_{\tilde{\Omega}_n}\zeta_n^{p_n-2}\psi^2\,\mathrm{d}y,\quad \psi\in H_0^1(\tilde{\Omega}_n).
	\end{align*}
	For any $\psi \in H_0^1(\tilde{\Omega}_n)$, set $\phi(x) := \psi(\sqrt{\tau_n}x)$ for $x\in \Omega$. Then $\phi \in H_0^1(\Omega)$, and a direct change of variables gives
	\begin{align*}
		\mathscr Q_{b,p_n,\lambda_n,u_n}(\phi) = \mathcal{A}_n\tau_n^{-1/2}\mathfrak{q}_n(\psi) +2b\left(\int_\Omega\nabla u_n\cdot\nabla\phi\,\mathrm{d}x\right)^2.
	\end{align*}
	By \eqref{2.51}, we have $m(\mathscr Q_{b,p_n,\lambda_n,u_n})\le2$. The change of variables is a linear isomorphism between $H_0^1(\tilde{\Omega}_n)$ and $H_0^1(\Omega)$. Furthermore, the coefficient $ \mathcal{A}_n\tau_n^{-1/2}$ is positive. Lemma \ref{lemma3.2} therefore implies $m(\mathfrak{q}_n)\le3$.

	On the other hand, the triple $(\tilde{\Omega}_n, \zeta_n, \sigma_n)$ satisfies all the assumptions of Lemma \ref{lemma3.3}, which asserts that the Morse indices $m(\mathfrak{q}_n)$ cannot remain uniformly bounded. This contradicts $m(\mathfrak{q}_n)\le3$. Consequently, $\{\lambda_n\}_{n\in\mathbb{N}}$ must be bounded from above, completing the proof.
\end{proof}

As an immediate consequence of Theorem \ref{theorem3.1}, Lemma \ref{lemma2.5}, and identity \eqref{3.16}, the sequence of gradient energies $\{e_n\}_{n\in\mathbb{N}}$ is uniformly bounded in $\mathbb{R}$. Combining this with the uniform lower bound established for the Lagrange multipliers from Corollary \ref{corollary2.6}, we conclude that
\begin{align*}
	\sup_{n\in\mathbb{N}}\left(\|u_{p_n}\|_{H_0^1(\Omega)} + |\lambda_n|\right) < +\infty.
\end{align*}
These uniform bounds provide the compactness framework needed for the critical bubbling analysis in Section \ref{sec4}.

\section{Proof of Theorem \ref{theorem1.2}}\label{sec4}

The estimates from Section \ref{sec3} now allow us to complete the proof of Theorem \ref{theorem1.2}. We establish strong convergence in $H_0^1(\Omega)$ for the Sobolev-subcritical approximating sequence. From the perspective of concentration-compactness, developed by Lions \cite{Lions-1985-a,Lions-1985-b} and Struwe \cite{Struwe-1984}, the gradient defect introduced below measures the critical energy that may concentrate and is therefore not captured by the weak limit. We derive a sharp quantitative lower bound for any possible loss of compactness and show that such a loss is incompatible with the strict energy threshold from Section \ref{sec2}.

By \eqref{2.53}, Lemma \ref{lemma2.5}, Corollary \ref{corollary2.6}, and Theorem \ref{theorem3.1}, the sequences $\{u_{p_n}\}_{n\in\mathbb{N}}$, $\{e_n\}_{n\in\mathbb{N}}$ and $\{\lambda_n\}_{n\in\mathbb{N}}$ are bounded, where
\begin{align*}
	e_n:=\int_\Omega |\nabla u_{p_n}|^2\,\mathrm{d}x.
\end{align*}
After passing to a subsequence, we may assume that
\begin{align*}
	e_n\to e,\quad \lambda_n\to\hat\lambda,\quad u_{p_n}\rightharpoonup\hat u\quad\text{in }H_0^1(\Omega).
\end{align*}
The compact embeddings $H_0^1(\Omega)\hookrightarrow L^r(\Omega)$ for $1\le r<6$ imply, after extracting a further subsequence, that
\begin{align}\label{4.1}
	u_{p_n}\to\hat u\quad\text{in }L^r(\Omega) \text{ for } 1\le r<6, \quad u_{p_n}(x)\to\hat u(x)\quad\text{for a.e.\,}x\in\Omega.
\end{align}
As $u_{p_n}>0$, we also have $\hat u\ge0$ a.e.\,in $\Omega$. In particular,
\begin{align}\label{4.2}
	\|\hat u\|_2^2 = \lim_{n\to\infty}\|u_{p_n}\|_2^2 =c,
\end{align}
so $\hat u\not\equiv0$.

For all sufficiently large $n$, one has $5<p_n<6$, and hence
\begin{align*}
	\frac65(p_n-1)\le6.
\end{align*}
Thus $\{u_{p_n}^{p_n-1}\}_{n\in\mathbb{N}}$ is bounded in $L^{6/5}(\Omega)$. Moreover, by \eqref{4.1} and $p_n\to6$, we have
\begin{align*}
	u_{p_n}^{p_n-1}\to\hat u^5\quad\text{a.e.\,in }\Omega
\end{align*}
It follows that
\begin{align*}
	u_{p_n}^{p_n-1}\rightharpoonup\hat u^5 \quad\text{in }L^{6/5}(\Omega).
\end{align*}
Passing to the limit in the weak formulation of \eqref{2.52}, we obtain
\begin{align}\label{4.3}
	-(a+be)\Delta\hat u+\hat\lambda\hat u=\hat u^5 \quad\text{in }\Omega, \quad \hat u=0\quad\text{on }\partial\Omega.
\end{align}
Notice that the coefficient in \eqref{4.3} involves the total limiting gradient energy $e$. The remaining task is therefore to prove that
\begin{align*}
	e=\int_\Omega|\nabla\hat u|^2\,\mathrm{d}x.
\end{align*}

Set
\begin{align*}
	z_n:=u_{p_n}-\hat u,\quad q:=\int_\Omega|\nabla\hat u|^2\,\mathrm{d}x, \quad Q:=e-q\ge0.
\end{align*}
Since $z_n\rightharpoonup0$ in $H_0^1(\Omega)$,
\begin{align}\label{4.4}
	\int_\Omega|\nabla z_n|^2\,\mathrm{d}x =e_n-q+o(1)\to  Q.
\end{align}
Consequently, the strong convergence $u_{p_n}\to\hat u$ in $H_0^1(\Omega)$ is equivalent to $Q=0$.

We first derive a quantitative lower bound for a nonzero gradient defect.

\begin{lemma}\label{lemma4.1}
	If $Q>0$, then
	\begin{align}\label{4.5}
		Q^2\ge S^3(a+be) =S^3\bigl[a+b(q+Q)\bigr].
	\end{align}
	Therefore,
	\begin{align}\label{4.6}
		Q\ge A(q),
	\end{align}
	where $A(q)$ is defined in \eqref{2.9}.
\end{lemma}

\begin{proof}
	Testing \eqref{2.52} with $z_n$ gives
	\begin{align*}
		(a+be_n)\int_\Omega\nabla u_{p_n}\cdot\nabla z_n\,\mathrm{d}x +\lambda_n\int_\Omega u_{p_n}z_n\,\mathrm{d}x =\int_\Omega u_{p_n}^{p_n-1}z_n\,\mathrm{d}x.
	\end{align*}
	By \eqref{4.4}, weak convergence, and \eqref{4.1},
	\begin{align*}
		\int_\Omega\nabla u_{p_n}\cdot\nabla z_n\,\mathrm{d}x\to Q, \quad \lambda_n\int_\Omega u_{p_n}z_n\,\mathrm{d}x=o(1).
	\end{align*}
	Hence,
	\begin{align}\label{4.7}
		(a+be)Q =\lim_{n\to\infty}\int_\Omega u_{p_n}^{p_n-1}z_n\,\mathrm{d}x.
	\end{align}

	We claim that
	\begin{align}\label{4.8}
		\int_\Omega u_{p_n}^{p_n-1}z_n\,\mathrm{d}x =\int_\Omega|z_n|^{p_n}\,\mathrm{d}x+o(1).
	\end{align}
	For $5\le p\le6$ there exists a constant $C>0$, independent of $p$, such that
	\begin{align}\label{4.9}
		\left| |s+t|^{p-2}(s+t)t-|t|^p \right| \le C\bigl(|s|\,|t|^{p-1}+|s|^{p-1}|t|\bigr)
	\end{align}
	for all $s,t\in\mathbb{R}$. Applying \eqref{4.9} with $s=\hat u$, $t=z_n$, and $p=p_n$, it suffices to prove that
	\begin{align}\label{4.10}
		\int_\Omega|\hat u|\,|z_n|^{p_n-1}\,\mathrm{d}x=o(1), \quad \int_\Omega|\hat u|^{p_n-1}|z_n|\,\mathrm{d}x=o(1).
	\end{align}
	Fix $K>1$ and decompose $\Omega$ into
	\begin{align*}
		E_K:=\{x\in\Omega\colon |\hat u(x)|\le K\},\quad
		F_K:=\{x\in\Omega\colon |\hat u(x)|>K\}.
	\end{align*}
	On $E_K$, the inequalities $4<p_n-1\le5$, together with $z_n\to0$ in $L^5(\Omega)$ and $L^1(\Omega)$, imply
	\begin{align*}
		\int_{E_K}|\hat u|\,|z_n|^{p_n-1}\,\mathrm{d}x=o(1), \quad \int_{E_K}|\hat u|^{p_n-1}|z_n|\,\mathrm{d}x=o(1).
	\end{align*}
	On $F_K$, H\"{o}lder's inequality and the uniform boundedness of $\{z_n\}_{n\in\mathbb{N}}$ in $L^6(\Omega)$ give
	\begin{align*}
		\int_{F_K}|\hat u|\,|z_n|^{p_n-1}\,\mathrm{d}x & \le C\left(\int_{F_K}|\hat u|^6\,\mathrm{d}x\right)^{1/6}, \\
		\int_{F_K}|\hat u|^{p_n-1}|z_n|\,\mathrm{d}x & \le C\left(\int_{F_K}|\hat u|^6\,\mathrm{d}x\right)^{5/6}
	\end{align*}
	for all sufficiently large $K$, with constants independent of $n$. Letting first $n\to\infty$ and then $K\to\infty$ proves \eqref{4.10}, and hence \eqref{4.8}.

	Combining \eqref{4.7} and \eqref{4.8}, we find
	\begin{align*}
		(a+be)Q =\lim_{n\to\infty}\int_\Omega|z_n|^{p_n}\,\mathrm{d}x.
	\end{align*}
	On the other hand, H\"{o}lder's inequality and Sobolev's inequality imply
	\begin{align*}
		\int_\Omega|z_n|^{p_n}\,\mathrm{d}x
		& \le |\Omega|^{\frac{6-p_n}{6}} \left(\int_\Omega|z_n|^6 \,\mathrm{d}x\right)^{p_n/6} \\
		& \le |\Omega|^{\frac{6-p_n}{6}}S^{-p_n/2} \left(\int_\Omega|\nabla z_n|^2\,\mathrm{d}x\right)^{p_n/2}.
	\end{align*}
	Passing to the limit and using \eqref{4.4}, we obtain
	\begin{align*}
		(a+be)Q\le S^{-3}Q^3.
	\end{align*}
	If $Q>0$, division by $Q$ gives \eqref{4.5}. Since $e=q+Q$, \eqref{4.5} reads
	\begin{align*}
		Q^2\ge S^3\bigl[a+b(q+Q)\bigr].
	\end{align*}
	By the definition of $A(q)$ in \eqref{2.9}, this implies \eqref{4.6}.
\end{proof}

The next identity quantifies the contribution of a nonzero gradient defect to the limiting mountain-pass energy.

\begin{lemma}\label{lemma4.2}
	With the notation introduced above, we have
	\begin{align}\label{4.11}
		c_6 =J(\hat u)+\frac a3Q+\frac b3qQ+\frac b{12}Q^2.
	\end{align}
	In particular, if $Q>0$, then
	\begin{align}\label{4.12}
		c_6\ge J(\hat u)+B(q),
	\end{align}
	where $B(q)$ is defined in \eqref{2.10}.
\end{lemma}

\begin{proof}
	Passing to the limit in \eqref{2.53} and using Lemma \ref{lemma2.5}, we obtain
	\begin{align}\label{4.13}
		c_6=\frac a3e+\frac b{12}e^2-\frac{\hat\lambda c}{6}.
	\end{align}
	Testing \eqref{4.3} with $\hat u$ gives
	\begin{align}\label{4.14}
		(a+be)q+\hat\lambda c=\int_\Omega\hat u^6\,\mathrm{d}x.
	\end{align}
	Substituting $e = q + Q$ into \eqref{4.13} and eliminating $\hat\lambda c$ by means of \eqref{4.14}, a straightforward calculation leads to \eqref{4.11}.

	Moreover, the function
	\begin{align*}
		Q\mapsto \frac a3Q+\frac b3qQ+\frac b{12}Q^2
	\end{align*}
	is strictly increasing for $Q\geq 0$. Thus, Lemma \ref{lemma4.1} and \eqref{4.6} imply
	\begin{align*}
		\frac a3Q+\frac b3qQ+\frac b{12}Q^2 \ge \frac a3A(q)+\frac b3qA(q)+\frac b{12}A(q)^2 =B(q),
	\end{align*}
	which proves \eqref{4.12}.
\end{proof}

We now use these energy lower-bound estimates for loss of compactness to exclude $Q>0$. Suppose, to obtain a contradiction, that $Q>0$. We distinguish two cases according to the gradient energy $q$ of the weak limit.

First, assume that $q\le R$, where $R$ is defined in \eqref{2.3}. Since $\hat u\in \mathcal{S}_c$ by \eqref{4.2}, the definitions \eqref{2.13} and \eqref{2.14} imply
\begin{align*}
	G(\hat u)=J(\hat u)+B(q)\ge d_c.
\end{align*}
Combining this with \eqref{4.12}, we find $c_6\ge d_c$, contrary to the strict threshold inequality \eqref{2.8}. Therefore, if $Q>0$, we must have
\begin{align}\label{4.15}
	q>R.
\end{align}

It remains to exclude \eqref{4.15} for sufficiently small mass. We again argue by contradiction. Suppose that no uniform small-mass threshold rules out this case. Then there exists a sequence $c_m\to0$ such that, for each $m$, the corresponding subcritical approximation sequence has a nonzero defect in the limit $n\to\infty$. Denote the weak limit by $v_m$ and set
\begin{align*}
	q_m:=\int_\Omega|\nabla v_m|^2\,\mathrm{d}x>R, \quad E_m:=\lim_{n\to\infty}\int_\Omega|\nabla u_{m,n}|^2\,\mathrm{d}x, \quad \lambda_m:=\lim_{n\to\infty}\lambda_{m,n},
\end{align*}
with
\begin{align*}
	Q_m:=E_m-q_m>0.
\end{align*}
For each fixed $m$, the weak limit $v_m \in H_0^1(\Omega)$ satisfies
\begin{align}\label{4.16}
	-(a+bE_m)\Delta v_m+\lambda_mv_m=v_m^5 \quad \text{in } \Omega,
\end{align}
together with
\begin{align*}
	\int_\Omega v_m^2\,\mathrm{d}x=c_m.
\end{align*}
Moreover, $v_m\ge0$ and $c_m>0$, so $v_m\not\equiv0$. The strong maximum principle applied to \eqref{4.16} therefore implies that $v_m>0$ in $\Omega$. By Lemma \ref{lemma4.1}, we have $Q_m\ge A(q_m)>A(R)$, and consequently,
\begin{align}\label{4.19}
	E_m=q_m+Q_m>R+A(R).
\end{align}
We write $c_6(c_m)$ for the critical mountain-pass energy level on $ \mathcal{S}_{c_m}$. To compare the positive gap \eqref{4.19} with the small-mass upper bound for $c_6(c_m)$, we need a uniform estimate for $\lambda_m c_m$. For this purpose, consider the associated local semilinear quadratic form
\begin{align*}
	\tilde{Q}_m(\phi) :=(a+bE_m)\int_\Omega|\nabla\phi|^2\,\mathrm{d}x +\lambda_m\int_\Omega\phi^2\,\mathrm{d}x -5\int_\Omega v_m^4\phi^2\,\mathrm{d}x,
\end{align*}
for $\phi\in H^1_0(\Omega)$.

\begin{lemma}\label{lemma4.3}
	The quadratic form $\tilde{Q}_m$ satisfies $m(\tilde{Q}_m)\le3$.
\end{lemma}

\begin{proof}
	Suppose, to the contrary, that $m(\tilde{Q}_m) \geq 4$. Then there exists a four-dimensional subspace $V\subset H_0^1(\Omega)$ on which $\tilde{Q}_m$ is strictly negative definite. As $V$ is finite-dimensional, we may approximate a basis by functions in $C_0^\infty(\Omega)$ while preserving strict negativity. Thus, without loss of generality, we may assume that $V$ is spanned by smooth, compactly supported functions.

	For the subcritical approximation sequence corresponding to the fixed mass $c_m$, define
	\begin{align*}
		\tilde{Q}_{m,n}(\phi) :=(a+be_{m,n})\int_\Omega|\nabla\phi|^2\,\mathrm{d}x +\lambda_{m,n}\int_\Omega\phi^2\,\mathrm{d}x -(p_n-1)\int_\Omega u_{m,n}^{p_n-2}\phi^2\,\mathrm{d}x.
	\end{align*}
	By \eqref{4.1}, applied to this fixed mass sequence, we have $u_{m,n}\to v_m$ in $L^5(\Omega)$ and a.e.\,in $\Omega$, while $p_n\to6$. We claim that
	\begin{align}\label{4.20}
		u_{m,n}^{p_n-2}\to v_m^4\quad\text{in }L^1(\Omega).
	\end{align}
	Indeed, the integrands converge almost everywhere, and for all sufficiently large $n$,
	\begin{align*}
		\int_\Omega\left(u_{m,n}^{p_n-2}\right)^{5/(p_n-2)}\,\mathrm{d}x
		=\int_\Omega u_{m,n}^5\,\mathrm{d}x\le C.
	\end{align*}
	The exponents $5/(p_n-2)$ are uniformly bounded away from $1$. Hence the sequence $\{u_{m,n}^{p_n-2}\}_{n\in\mathbb{N}}$ is uniformly integrable, and Vitali's convergence theorem proves \eqref{4.20}.

	Because $V$ is finite-dimensional and spanned by bounded functions, \eqref{4.20} implies that $\tilde{Q}_{m,n}\to\tilde{Q}_m$ uniformly on the unit sphere of $V$. Consequently, $\tilde{Q}_{m,n}$ remains negative definite on $V$ for all sufficiently large $n$.

	Recall from \eqref{2.1} that the Kirchhoff quadratic form of $(u_{m,n}, \lambda_{m,n})$ can be expressed as
	\begin{align*}
		\mathscr Q_{b,p_n,\lambda_{m,n},u_{m,n}}(\phi) =\tilde{Q}_{m,n}(\phi) +2b\left(\int_\Omega\nabla u_{m,n}\cdot\nabla\phi\,\mathrm{d}x\right)^2.
	\end{align*}
	Introduce the linear functional
	\begin{align*}
		T_{m,n}(\phi):=\int_\Omega\nabla u_{m,n}\cdot\nabla\phi\,\mathrm{d}x, \quad \phi\in V.
	\end{align*}
	Since $T_{m,n}\colon V\to\mathbb{R}$, we have
	\begin{align*}
		\dim(V\cap\ker T_{m,n})\ge3.
	\end{align*}
	On the intersection $V\cap\ker T_{m,n}$, the rank-one Kirchhoff term vanishes. Hence the full quadratic form is negative definite on a subspace of dimension at least three. This contradicts the Morse index bound
	\begin{align*}
		m\bigl(\mathscr Q_{b,p_n,\lambda_{m,n},u_{m,n}}\bigr)\le2,
	\end{align*}
	which follows from the fixed path class minimax construction in Section \ref{sec2}. Therefore, $m(\tilde{Q}_m)\le3$. This completes the proof.
\end{proof}

The same type of frozen critical equation will arise again in the remainder of the proof and in Section \ref{sec5}. To avoid repeating the rescaling and localization argument, we formulate the required uniform estimate in a separate lemma. Its main conclusion provides bounds for both the energy parameter and the associated Lagrange multiplier. The proof combines the finite Morse index localization result of Lemma \ref{lemma3.3} with the energy divergence theorem of Castorina and Mancini \cite{Castorina-Mancini-2003}. The estimate can therefore be used in the applications below without repeating these arguments.

\begin{lemma}\label{lemma4.4}
	Fix $\bar b>0$, $H>0$, and $K\in\mathbb{N}$. Let $b_j\in[0,\bar b]$, $E_j\ge0$, $c_j>0$, $\lambda_j\in\mathbb{R}$, and suppose that the positive functions $v_j$ satisfy
	\begin{align}\label{4.21}
		-(a+b_jE_j)\Delta v_j+\lambda_jv_j=v_j^5 \quad\text{in }\Omega, \quad v_j=0\quad\text{on }\partial\Omega,
	\end{align}
	with
	\begin{align}\label{4.22}
		\int_\Omega v_j^2\,\mathrm{d}x=c_j, \quad \int_\Omega|\nabla v_j|^2\,\mathrm{d}x\le E_j.
	\end{align}
	Define the quadratic form
	\begin{align}\label{4.23}
		\tilde{Q}_j(\phi) :=(a+b_jE_j)\int_\Omega|\nabla\phi|^2\,\mathrm{d}x +\lambda_j\int_\Omega\phi^2\,\mathrm{d}x -5\int_\Omega v_j^4\phi^2\,\mathrm{d}x,
	\end{align}
	for $\phi\in H^1_0(\Omega)$, and assume
	\begin{align}\label{4.24}
		m(\tilde{Q}_j)\le K.
	\end{align}
	Furthermore, let
	\begin{align}\label{4.25}
		F_b(s):=\frac a3s+\frac b{12}s^2, \quad s\ge0,
	\end{align}
	and suppose that there exist numbers $h_j\leq H$ such that
	\begin{align}\label{4.26}
		F_{b_j}(E_j)=h_j+\frac{\lambda_jc_j}{6}.
	\end{align}
	Then there exists $C>0$, depending only on $a$, $\bar b$, $H$, $K$, and $\Omega$, such that
	\begin{align}\label{4.27}
		E_j\le C, \quad -\lambda_1(\Omega)<\frac{\lambda_j}{a+b_jE_j}\le C, \quad |\lambda_j|\le C.
	\end{align}
\end{lemma}

\begin{proof}
	Set
	\begin{align}\label{4.28}
		M_j:=a+b_jE_j, \quad \mu_j:=\frac{\lambda_j}{M_j}.
	\end{align}
	Dividing \eqref{4.21} by $M_j$ and using \eqref{4.28}, we obtain
	\begin{align}\label{4.29}
		-\Delta v_j+\mu_jv_j=M_j^{-1}v_j^5 \quad\text{in }\Omega.
	\end{align}
	Testing \eqref{4.29} with the positive first Dirichlet eigenfunction $\varphi_1$ gives
	\begin{align*}
		\bigl(\lambda_1(\Omega)+\mu_j\bigr) \int_\Omega v_j\varphi_1\,\mathrm{d}x =M_j^{-1}\int_\Omega v_j^5\varphi_1\,\mathrm{d}x>0.
	\end{align*}
	Consequently,
	\begin{align}\label{4.30}
		\mu_j>-\lambda_1(\Omega).
	\end{align}

	We divide the proof into three steps.

	{\bf Step 1: Uniform bound on the scaled mass ratio.}\\
	We claim that there exists $C>0$ such that
	\begin{align}\label{4.31}
		\frac{\mu_jc_j}{\sqrt{M_j}}\le C.
	\end{align}
	Suppose otherwise. Passing to a subsequence, we may assume that
	\begin{align}\label{4.32}
		\frac{\mu_jc_j}{\sqrt{M_j}}\to +\infty.
	\end{align}
	As $c_j>0$ and $M_j\ge a$, we have, by \eqref{4.32}, that $\mu_j>0$ for all sufficiently large $j$. Define the rescaled domains and functions by
	\begin{align}\label{4.33}
		G_j:=\sqrt{\mu_j}\,\Omega, \quad \psi_j(y):=\frac{1}{\sqrt{c_j}\,\mu_j^{3/4}} v_j\left(\frac{y}{\sqrt{\mu_j}}\right), \quad y\in G_j.
	\end{align}
	Using \eqref{4.29} and \eqref{4.33}, a direct change of variables gives
	\begin{align}\label{4.34}
		\begin{cases}
			-\Delta\psi_j+\psi_j =\left(\dfrac{\mu_jc_j}{\sqrt{M_j}}\right)^2\psi_j^5 & \text{in }G_j, \\
			\psi_j>0 & \text{in }G_j, \\[1ex]
			\psi_j=0 & \text{on }\partial G_j.
		\end{cases}
	\end{align}
	Moreover, \eqref{4.22} implies
	\begin{align}\label{4.35}
		\int_{G_j}\psi_j^2\,\mathrm{d}y=1, \quad \int_{G_j}|\nabla\psi_j|^2\,\mathrm{d}y =\frac{\int_\Omega|\nabla v_j|^2\,\mathrm{d}x}{\mu_jc_j} \le\frac{E_j}{\mu_jc_j}.
	\end{align}
	Consider the associated semilinear quadratic form
	\begin{align*}
		\mathfrak{r}_j(\eta) :=\int_{G_j}(|\nabla\eta|^2+\eta^2)\,\mathrm{d}y -5\left(\frac{\mu_jc_j}{\sqrt{M_j}}\right)^2 \int_{G_j}\psi_j^4\eta^2\,\mathrm{d}y.
	\end{align*}
	For $\eta\in H_0^1(G_j)$ set $\phi(x):=\eta(\sqrt{\mu_j}x)$. By \eqref{4.23}, \eqref{4.28}, and \eqref{4.33},
	\begin{align}\label{4.36}
		\tilde{Q}_j(\phi) =M_j\mu_j^{-1/2}\,\mathfrak{r}_j(\eta).
	\end{align}
	The change of variables is a linear isomorphism between the corresponding Sobolev spaces, and the factor in \eqref{4.36} is positive. Therefore, \eqref{4.24} implies
	\begin{align}\label{4.37}
		m(\mathfrak{r}_j)\le K.
	\end{align}

	It remains to establish the uniform $H^1$ bound required to apply Lemma \ref{lemma3.3}. From \eqref{4.26} and \eqref{4.28},
	\begin{align}\label{4.38}
		\frac{E_j}{\mu_jc_j}
		=\frac{E_jM_j}{6\bigl(F_{b_j}(E_j)-h_j\bigr)}.
	\end{align}
	Furthermore, \eqref{4.32} gives
	\begin{align*}
		\lambda_jc_j =M_j^{3/2}\frac{\mu_jc_j}{\sqrt{M_j}} \to +\infty,
	\end{align*}
	where we used $M_j\geq a>0$. By \eqref{4.26}, this is equivalent to
	\begin{align}\label{4.40}
		F_{b_j}(E_j)-h_j=\frac{\lambda_jc_j}{6}\to +\infty.
	\end{align}
	On the other hand, \eqref{4.25} and \eqref{4.28} give the elementary estimate
	\begin{align}\label{4.41}
		\frac{E_jM_j}{F_{b_j}(E_j)} =12\frac{a+b_jE_j}{4a+b_jE_j}\le12.
	\end{align}
	Combining \eqref{4.38} and \eqref{4.41}, and then using $h_j\le H$ together with \eqref{4.40}, we obtain
	\begin{align*}
		\frac{E_j}{\mu_jc_j} \le 2\frac{F_{b_j}(E_j)}{F_{b_j}(E_j)-h_j} =2+\frac{2h_j}{F_{b_j}(E_j)-h_j}\le2+\frac{2H}{F_{b_j}(E_j)-h_j} =2+o(1).
	\end{align*}
	It follows from \eqref{4.35} that
	\begin{align}\label{4.42}
		\sup_j\int_{G_j}|\nabla\psi_j|^2\,\mathrm{d}y<+\infty.
	\end{align}
	Now \eqref{4.32}, \eqref{4.34}, \eqref{4.35}, and \eqref{4.42} show that the sequence $\{(G_j,\psi_j)\}_{j\in\mathbb{N}}$ satisfies all assumptions of Lemma \ref{lemma3.3}, with the exponent identically equal to $6$ and the nonlinear coefficient tending to $+\infty$. This contradicts the uniform Morse index bound \eqref{4.37}, and therefore proves \eqref{4.31}.

	{\bf Step 2: Uniform bound on the gradient energy $E_j$.}\\
	From \eqref{4.26}, \eqref{4.28}, and \eqref{4.31},
	\begin{align}\label{4.43}
		F_{b_j}(E_j) =h_j+\frac{M_j^{3/2}}6\frac{\mu_jc_j}{\sqrt{M_j}} \le H+C M_j^{3/2}.
	\end{align}
	We now estimate the last term in \eqref{4.43}. Since the map $t\mapsto t^{3/2}$ is convex on $[0,+\infty)$, there exists a constant $C>0$ such that
	\begin{align*}
		(a+b_jE_j)^{3/2}\le C\bigl(a^{3/2}+(b_jE_j)^{3/2}\bigr).
	\end{align*}
	Write
	\begin{align*}
		(b_jE_j)^{3/2} =b_j^{3/2}E_j^{3/2} =(b_jE_j^2)^{3/4}b_j^{3/4}.
	\end{align*}
	Applying Young's inequality in the form $XY\le \varepsilon X^{4/3}+C_\varepsilon Y^4,$ with $X=(b_jE_j^2)^{3/4}$, and $Y=b_j^{3/4},$ we conclude
	\begin{align*}
		(b_jE_j)^{3/2} \le \varepsilon b_jE_j^2+C_\varepsilon b_j^3.
	\end{align*}
	Since $0\le b_j\le\bar b$, the term $b_j^3$ is uniformly bounded. Absorbing this term and the fixed quantity $a^{3/2}$ into the constant, we conclude that, for every $\varepsilon>0$,
	\begin{align}\label{4.44}
		M_j^{3/2}=(a+b_jE_j)^{3/2}\le \varepsilon b_jE_j^2+C_\varepsilon.
	\end{align}
	Here the parameter $\varepsilon$ is understood to have been adjusted to absorb the fixed multiplicative constant in the preceding inequality. Substituting \eqref{4.44} into \eqref{4.43} and recalling \eqref{4.25}, we find
	\begin{align*}
		\frac a3E_j+\frac{b_j}{12}E_j^2 \le C+C\varepsilon b_jE_j^2.
	\end{align*}
	Choose $\varepsilon>0$ sufficiently small that $C\varepsilon\le1/24$. Then
	\begin{align*}
		\frac a3E_j+\frac{b_j}{24}E_j^2\le C.
	\end{align*}
	As $a>0$, we conclude that $E_j\le C.$ Consequently, by \eqref{4.28} and $b_j\le\bar b$,
	\begin{align}\label{4.46}
		a\le M_j\le C.
	\end{align}

	{\bf Step 3: Uniform upper bound on $\mu_j$.}\\
	Suppose, to obtain a contradiction, that after passing to a subsequence, $\mu_j\to +\infty$. Set
	\begin{align}\label{4.48}
		w_j:=M_j^{-1/4}v_j.
	\end{align}
	By \eqref{4.29} and \eqref{4.48},
	\begin{align}\label{4.49}
		\begin{cases}
			-\Delta w_j+\mu_jw_j=w_j^5 & \text{in }\Omega, \\
			w_j>0 & \text{in }\Omega, \\
			w_j=0 & \text{on }\partial\Omega.
		\end{cases}
	\end{align}
	Testing \eqref{4.49} with $w_j$, and then using \eqref{4.22}, \eqref{4.31}, and $E_j\le C$, we obtain
	\begin{equation}\label{4.50}
		\begin{aligned}
			\int_\Omega w_j^6\,\mathrm{d}x
			& =\int_\Omega|\nabla w_j|^2\,\mathrm{d}x +\mu_j\int_\Omega w_j^2\,\mathrm{d}x \\
			& =\frac{\int_\Omega|\nabla v_j|^2\,\mathrm{d}x}{\sqrt{M_j}} +\frac{\mu_jc_j}{\sqrt{M_j}} \le\frac{E_j}{\sqrt a}+C\le C.
		\end{aligned}
	\end{equation}
	By the Brezis-Kato bootstrap and elliptic regularity, each $w_j$ is a classical positive solution of \eqref{4.49}. However, Theorem 1 of Castorina and Mancini \cite{Castorina-Mancini-2003} implies that positive solutions of the critical Dirichlet problem \eqref{4.49} must satisfy
	\begin{align*}
		\int_\Omega w_j^6\,\mathrm{d}x\to +\infty,
	\end{align*}
	whenever $\mu_j\to+\infty$. This contradicts \eqref{4.50}. Consequently,
	\begin{align}\label{4.51}
		\mu_j\le C.
	\end{align}
	Combining \eqref{4.30}, \eqref{4.51}, and \eqref{4.46}, we conclude that
	\begin{align*}
		|\lambda_j|=M_j|\mu_j|\le C.
	\end{align*}
	This proves \eqref{4.27} and completes the proof.
\end{proof}

We are now ready to complete the proof of Theorem \ref{theorem1.2}.

\begin{proof}[Proof of Theorem \ref{theorem1.2}]
	Apply Lemma \ref{lemma4.4} to the sequence $\{v_m\}_{m\in\mathbb{N}}$ associated with $c_m \to 0^+$. Define
	\begin{align}\label{4.52}
		F(s):=\frac a3s+\frac b{12}s^2, \quad s\ge0.
	\end{align}
	By \eqref{4.13}, applied to each fixed mass $c_m$,
	\begin{align}\label{4.53}
		F(E_m)=c_6(c_m)+\frac{\lambda_mc_m}{6}.
	\end{align}
	From \eqref{2.8} and \eqref{2.16}, we have
	\begin{align}\label{4.54}
		c_6(c_m)\le\beta+O(c_m).
	\end{align}
	On the other hand, recalling that $w_1=\sqrt{c_m}\,\varphi_1$, inequality \eqref{2.59} gives $c_6(c_m)>J(\sqrt{c_m}\,\varphi_1)$. By the definition of $J$,
	\begin{align}\label{4.55}
		J(\sqrt{c_m}\,\varphi_1) =\frac{a\lambda_1(\Omega)}2c_m +\frac{b\lambda_1(\Omega)^2}{4}c_m^2 -\frac{c_m^3}{6}\int_\Omega\varphi_1^6\,\mathrm{d}x =O(c_m).
	\end{align}
	Combining \eqref{4.54} and \eqref{4.55}, we arrive at
	\begin{align*}
		|c_6(c_m)|\le C.
	\end{align*}
	We may therefore apply Lemma \ref{lemma4.4} with $b_j\equiv b$, $h_j=c_6(c_m)$, and $K=3$. By Lemma \ref{lemma4.3}, the required Morse index bound is satisfied. Consequently,
	\begin{align*}
		E_m\le C, \quad |\lambda_m|\le C.
	\end{align*}
	Together with $c_m\to0^+$, this implies
	\begin{align}\label{4.58}
		\lambda_mc_m\to 0.
	\end{align}

	Next, the definitions \eqref{2.10} and \eqref{4.52}, together with \eqref{2.9}, show that
	\begin{align}\label{4.59}
		\beta=B(0)=F(A(0)).
	\end{align}
	Moreover, $A$ is increasing, and $R>0$. Therefore, $R+A(R)>A(0)$. As $F$ is strictly increasing on $[0,\infty)$, we may define
	\begin{align}\label{4.60}
		\delta_0:=F(R+A(R))-F(A(0))>0.
	\end{align}
	By \eqref{4.19}, the monotonicity of $F$, and \eqref{4.59} as well as \eqref{4.60}, we have
	\begin{align}\label{4.61}
		F(E_m)>F(R+A(R))=\beta+\delta_0.
	\end{align}
	Rearranging \eqref{4.53} and using \eqref{4.61} together with \eqref{4.58}, we obtain
	\begin{align*}
		c_6(c_m)=F(E_m)-\frac{\lambda_mc_m}{6} \ge\beta+\delta_0+o(1).
	\end{align*}
	This contradicts the upper bound \eqref{4.54},
	\begin{align*}
		c_6(c_m)\le\beta+O(c_m),
	\end{align*}
	because $c_m\to0^+$ and $\delta_0>0$ is independent of $m$. Hence, there exists $c_1>0$ such that, for each $c\in (0,c_1)$, the alternative $Q>0$ and $q>R$ is impossible.

	Combining this conclusion with the previously excluded case $q\leq R$, we find that, for all sufficiently small masses,
	\begin{align}\label{4.63}
		Q=0.
	\end{align}
	Set $c_*:=\min\{c_0,c_1\}>0$, where $c_0$ is the uniform small-mass threshold from Section \ref{sec2} and $c_1$ is the threshold obtained above. Then, for every $c\in(0,c_*)$, equations \eqref{4.4} and \eqref{4.63} imply
	\begin{align*}
		u_{p_n}\to\hat u\quad\text{in }H_0^1(\Omega).
	\end{align*}
	In particular,
	\begin{align*}
		e=q=\int_\Omega|\nabla\hat u|^2\,\mathrm{d}x,
	\end{align*}
	and the limiting equation \eqref{4.3} takes the form
	\begin{align}\label{4.64}
		-\left(a+b\int_\Omega|\nabla\hat u|^2\,\mathrm{d}x\right)\Delta\hat u +\hat\lambda\hat u=\hat u^5 \quad\text{in }\Omega.
	\end{align}
	By \eqref{4.2}, we have $\hat u\in \mathcal{S}_c$. Furthermore, $\hat u\geq0$ and $\hat u\not\equiv0$. The strong maximum principle applied to \eqref{4.64} therefore implies $\hat u>0$ in $\Omega$. Since $Q=0$, identity  \eqref{4.11} gives
	\begin{align*}
		J(\hat u)=c_6.
	\end{align*}
	On the other hand, Lemma \ref{lemma2.7} provides a local minimizer $u_1^*$ satisfying
	\begin{align*}
		J(u_1^*)<c_6=J(\hat u).
	\end{align*}
	Thus, $\hat u\ne u_1^*$. We conclude that $\hat u$ is a second positive normalized solution of mountain-pass type, with energy $c_6$. This completes the proof.
\end{proof}

\section{Asymptotic Behavior of Solutions as \texorpdfstring{$b\to0^+$}{b->0+}}\label{sec5}

In this section, we analyze the asymptotic behavior of the normalized mountain-pass solutions as the nonlocal parameter $b$ tends to zero. The main idea is to construct the mountain-pass endpoints independently of $b$ for each fixed small mass. This provides a common mountain-pass class, allows a direct comparison of the corresponding minimax energy levels as $b$ varies, and separates the variational comparison from the compactness analysis of the associated critical points.

For $b\ge0$ and $p\in(2,6]$, define
\begin{align*}
	J_{b,p}(u) :=\frac a2\int_\Omega|\nabla u|^2\,\mathrm{d}x +\frac b4\left(\int_\Omega|\nabla u|^2\,\mathrm{d}x\right)^2 -\frac1p\int_\Omega|u|^p\,\mathrm{d}x, \quad u\in \mathcal{S}_c,
\end{align*}
and write $J_b:=J_{b,6}$. For $b=0$, we recover the normalized critical Schr\"{o}dinger problem
\begin{align}\label{5.1}
	\begin{cases}
		-a\Delta u+\lambda u=u^5 & \text{in }\Omega, \\
		u=0 & \text{on }\partial\Omega, \\[1ex]
		\displaystyle\int_\Omega u^2\,\mathrm{d}x=c.
	\end{cases}
\end{align}
We retain the radius
\begin{align*}
	R=\frac12\sqrt{3aS^3}
\end{align*}
introduced in \eqref{2.3}, which is independent of $b$.

Our aim is to prove Theorem \ref{theorem1.3}. We emphasize that the small-mass threshold $c^{**}$ is independent of $b$. The order of the quantifiers is important: we first fix $c\in(0,c^{**})$ and then choose $b_c$. Accordingly, all estimates described as uniform below are uniform for $b\in(0,b_c]$, with $c$ fixed.

We begin by constructing common endpoints $w_1,w_2$ and the path class $\Gamma_c$ from \eqref{1.3}. We then compare the mountain-pass energy levels, derive bounds uniform in $b$, and finally exclude any loss of Sobolev energy using the quantitative estimates developed in Section \ref{sec4}.

\subsection{A common mountain-pass class independent of \texorpdfstring{$b$}{b}}

The first endpoint is the same as in Section \ref{sec2}:
\begin{align*}
	w_1:=\sqrt c\,\varphi_1,
\end{align*}
where $\varphi_1>0$ is the first Dirichlet eigenfunction, normalized by $\|\varphi_1\|_2=1$. Thus,
\begin{align*}
	\int_\Omega|\nabla w_1|^2\,\mathrm{d}x=c\lambda_1(\Omega),
\end{align*}
and $w_1$ is independent of $b$.

We construct the second endpoint at $b=0$ and then keep it fixed for all sufficiently small positive values of $b$. Set
\begin{align}\label{5.2}
	A_0:=\sqrt{aS^3}, \quad \beta_0:=\frac a3A_0=\frac{a^{3/2}S^{3/2}}3.
\end{align}
These quantities are precisely the limits, as $b\to0$, of the functions $A(q)$ and $B(q)$ defined in \eqref{2.9} and \eqref{2.10}, respectively. In accordance with \eqref{2.13}, introduce
\begin{align}\label{5.3}
	G_0(u):=J_0(u)+\beta_0,\quad u\in \mathcal{S}_c,
\end{align}
and define the reduced threshold at $b=0$ by
\begin{align}\label{5.4}
	d_{c,0}:=\inf\left\{G_0(u)\colon u\in \mathcal{S}_c, \int_\Omega|\nabla u|^2\,\mathrm{d}x\le R\right\}.
\end{align}
The proof of Lemma \ref{lemma2.3} also applies when $b=0$, with a minor simplification: the corresponding function $B_0(q)\equiv\beta_0$ is constant. We record the result for later use.

\begin{lemma}\label{lemma5.1}
	For all sufficiently small $c>0$, the infimum $d_{c,0}$ is attained at some nonnegative $u_{c,0}\in \mathcal{S}_c$ satisfying
	\begin{align}\label{5.5}
		q_{c,0}:=\int_\Omega|\nabla u_{c,0}|^2\,\mathrm{d}x\to 0 \quad\text{as }c\to0^+.
	\end{align}
	Moreover, there exist a path $\hat{\gamma}_c\in C([0,1], \mathcal{S}_c)$ and a constant $\delta_c>0$ such that
	\begin{align*}
		\hat{\gamma}_c(0)=w_1, \quad w_2:=\hat{\gamma}_c(1),
	\end{align*}
	with
	\begin{align*}
		\int_\Omega|\nabla w_2|^2\,\mathrm{d}x>2R, \quad J_0(w_2)<0, \quad \max_{t\in[0,1]}J_0(\hat{\gamma}_c(t))\le d_{c,0}-\delta_c.
	\end{align*}
	In particular, $w_2$ depends on $c$ but not on $b$.
\end{lemma}

\begin{proof}
	Let $\{v_n\}_{n\in\mathbb{N}}\subset \mathcal{S}_c$ be a minimizing sequence for \eqref{5.4}. As in the proof of Lemma \ref{lemma2.3}, after passing to a subsequence, we may assume that
	\begin{align*}
		v_n\rightharpoonup v\quad\text{in }H_0^1(\Omega), \quad v_n\to v\quad\text{in }L^2(\Omega),
	\end{align*}
	with $v\in \mathcal{S}_c$. Set $z_n=v_n-v$ and suppose, after extracting a further subsequence, that
	\begin{align*}
		\int_\Omega|\nabla z_n|^2\,\mathrm{d}x\to\delta\ge0.
	\end{align*}
	The weak convergence and the gradient constraint imply $\delta\leq R$. By the Brezis-Lieb lemma and the Sobolev inequality,
	\begin{align*}
		\liminf_{n\to\infty}\bigl(J_0(v_n)-J_0(v)\bigr)\ge \frac a2\delta-\frac{\delta^3}{6S^3}=\delta\left(\frac a2-\frac{\delta^2}{6S^3}\right) \ge\frac{3a}{8}\delta.
	\end{align*}
	If $\delta>0$, the additional term $\beta_0$ in \eqref{5.3} being constant, we would obtain
	\begin{align*}
		d_{c,0}=\lim_nG_0(v_n)>G_0(v)\ge d_{c,0},
	\end{align*}
	a contradiction. Hence $\delta=0$, and the infimum $d_{c,0}$ is attained.

	Moreover, whenever $\|\nabla u\|_2^2\le R$, we have $J_0(u)\ge\frac{3a}{8}\|\nabla u\|_2^2$. On the other hand, testing \eqref{5.4} with $\sqrt c\,\varphi_1$ gives
	\begin{align*}
		d_{c,0}\le\beta_0+O(c).
	\end{align*}
	For the minimizer $u_{c,0}$, we therefore have
	\begin{align*}
		\beta_0+\frac{3a}{8}q_{c,0}\le d_{c,0}\le\beta_0+O(c),
	\end{align*}
	which proves \eqref{5.5}.

	For sufficiently small $c>0$, we have $q_{c,0}<R/4$. Thus, $u_{c,0}$ belongs to the interior, relative to $\mathcal{S}_c$, of the set $\{u\in \mathcal{S}_c\colon \|\nabla u\|_2^2\le R\}$. Consequently, it is a constrained critical point of $J_0$ on $ \mathcal{S}_c$ and satisfies
	\begin{align*}
		-a\Delta u_{c,0}+\lambda_{c,0}u_{c,0}=u_{c,0}^5\quad\text{in }\Omega
	\end{align*}
	for some $\lambda_{c,0}\in\mathbb{R}$. Replacing the minimizer by its absolute value if necessary, we may assume that $u_{c,0}\geq 0$. The strong maximum principle then implies $u_{c,0}>0$ in $\Omega$, while standard elliptic regularity gives $u_{c,0}\in C^2(\overline\Omega)$. Recall also that $\|\nabla w_1\|_2^2<R/4$. As in Step 2 of Lemma \ref{lemma2.3}, the normalized segment joining $w_1$ to $u_{c,0}$ remains in the region $\|\nabla u\|_2^2<R/2$. Along this segment,
	\begin{align*}
		J_0(u)\le \frac a2\|\nabla u\|_2^2\le\frac{aR}{4}<\beta_0\le d_{c,0},
	\end{align*}
	where $aR/4<\beta_0$ follows from $R=(\sqrt3/2)A_0$. Starting from $u_{c,0}$, consider the projected Talenti bubble $z_\varepsilon$ introduced in \eqref{2.27} and the normalized path
	\begin{align*}
		\gamma_{0,\varepsilon}(t) :=\frac{\sqrt c}{\|u_{c,0}+tz_\varepsilon\|_2} (u_{c,0}+tz_\varepsilon),\quad t\ge0.
	\end{align*}
	For $b=0$, the leading bubble energy takes the form
	\begin{align*}
		\Phi_0(t)=\frac a2S^{3/2}t^2-\frac16S^{3/2}t^6.
	\end{align*}
	Its unique positive maximizer is $t_0=a^{1/4}$ and $\Phi_0(t_0)=\beta_0$. The expansion derived in \eqref{2.44}--\eqref{2.48}, specialized to $b=0$, retains the strictly negative leading interaction term
	\begin{align*}
		-t_0^5\int_\Omega u_{c,0}z_\varepsilon^5\,\mathrm{d}x<0.
	\end{align*}
	More precisely, by \eqref{2.35},
	\begin{align*}
		J_0(\gamma_{0,\varepsilon}(t_0)) ={}d_{c,0} -C_0t_0^5u_{c,0}(x_0)\sqrt\varepsilon+o(\sqrt\varepsilon) <d_{c,0}
	\end{align*}
	for sufficiently small $\varepsilon>0$. Choose $T>t_0$ sufficiently large and then $\varepsilon>0$ sufficiently small. The uniform path estimates from Step 5 of Lemma \ref{lemma2.3} imply that
	\begin{align*}
		\max_{t\in[0,T]}J_0(\gamma_{0,\varepsilon}(t))<d_{c,0}, \quad J_0(\gamma_{0,\varepsilon}(T))<0, \quad \|\nabla\gamma_{0,\varepsilon}(T)\|_2^2>2R.
	\end{align*}
	Concatenating the normalized segment with this bubble path and reparameterizing on $[0,1]$, we obtain $\hat{\gamma}_c$. Since its maximum energy is strictly below $d_{c,0}$, a positive gap $\delta_c$ exists. This completes the proof.
\end{proof}

We now fix $w_1,w_2$ and the path $\hat{\gamma}_c$ provided by Lemma \ref{lemma5.1}. Set
\begin{align*}
	M_c:=\max_{t\in[0,1]}\int_\Omega|\nabla\hat{\gamma}_c(t)|^2\,\mathrm{d}x<+\infty.
\end{align*}
Since
\begin{align*}
	J_b(u)=J_0(u)+\frac b4\left(\int_\Omega|\nabla u|^2\,\mathrm{d}x\right)^2,
\end{align*}
we have, uniformly along this fixed path,
\begin{align}\label{5.6}
	\max_{t\in[0,1]}J_b(\hat{\gamma}_c(t)) \le d_{c,0}-\delta_c+\frac b4M_c^2.
\end{align}
Choose $b_c>0$ sufficiently small that
\begin{align}\label{5.7}
	\frac{b_c}{4}M_c^2<\frac{\delta_c}{2} \quad\text{and}\quad J_b(w_2)<0\quad \text{ for }0\le b\le b_c.
\end{align}
The second condition is possible because $J_0(w_2)<0$.

For comparison with the threshold from Section \ref{sec2}, let $A_b(q)$ and $B_b(q)$ denote the functions in \eqref{2.9} and \eqref{2.10}, respectively, with their dependence on $b$ made explicit, and define
\begin{align*}
	G_b(u):=J_b(u)+B_b\left(\int_\Omega|\nabla u|^2\,\mathrm{d}x\right),
	\quad u\in \mathcal{S}_c.
\end{align*}
Thus, $G_b$ is the $b$-dependent version of the auxiliary functional $G$ from \eqref{2.13}, and $G_0$ agrees with \eqref{5.3}. Set
\begin{align*}
	d_{c,b}:=\inf\left\{G_b(u)\colon u\in \mathcal{S}_c, \int_\Omega|\nabla u|^2\,\mathrm{d}x\le R\right\}.
\end{align*}
For every $q\geq 0$ and $b\geq 0$,
\begin{align*}
	A_b(q)\ge A_0, \quad B_b(q)\ge\frac a3A_0=\beta_0, \quad J_b(u)\ge J_0(u).
\end{align*}
Consequently,
\begin{align}\label{5.8}
	d_{c,b}\ge d_{c,0}, \quad 0\le b\le b_c.
\end{align}

Conversely, using the minimizer $u_{c,0}$ from Lemma \ref{lemma5.1} as a test function, we obtain
\begin{align*}
	d_{c,b}\le G_b(u_{c,0})=J_b(u_{c,0})+B_b(q_{c,0}).
\end{align*}
Since $J_b(u_{c,0})\to J_0(u_{c,0})$ and $B_b(q_{c,0})\to\beta_0$ as $b\to0^+$, we find
\begin{align*}
	\limsup_{b\to0^+}d_{c,b} \le G_0(u_{c,0})=d_{c,0}.
\end{align*}
Together with \eqref{5.8}, this proves
\begin{align*}
	d_{c,b}\to d_{c,0}\quad\text{as }b\to0^+.
\end{align*}
Combining \eqref{5.6}, \eqref{5.7}, and \eqref{5.8}, we conclude that
\begin{align}\label{5.9}
	\max_tJ_b(\hat{\gamma}_c(t))<d_{c,b}, \quad 0\le b\le b_c.
\end{align}
Thus, the fixed endpoint $w_2$ preserves the strict energy threshold needed in Section \ref{sec4}. From now on, we work with the common path class $\Gamma_c$ and the mountain-pass energy levels $m_b$ defined in \eqref{1.3} and \eqref{1.4}.

We next specify the small-mass threshold to be used throughout the rest of this section. Choose a preliminary constant $\hat{c}>0$ sufficiently small that Lemma \ref{lemma5.1} and the common mountain-pass construction above apply to every $c\in(0,\hat{c})$. Define
\begin{align*}
	C_{\mathrm{up}}:=\frac{a\lambda_1(\Omega)}2.
\end{align*}
Apply Lemma \ref{lemma4.4} with $\bar b=1$ and
\begin{align*}
	H=\beta_0+C_{\mathrm{up}}\hat{c}.
\end{align*}
Let $C_2$ be a bound for the Lagrange multipliers provided by Lemma \ref{lemma4.4} when $K=3$, and let $C_\lambda$ be the corresponding bound when $K=2$. We then fix
\begin{align*}
	0<c^{**}\le\hat{c}
\end{align*}
sufficiently small such that
\begin{align}\label{5.10}
	\left(C_{\mathrm{up}}+\frac{C_2}{6}\right)c^{**}<\frac{aR}{3}, \quad \left(C_{\mathrm{up}}+\frac{C_{\lambda}}{6}\right)c^{**}<\frac{aR}{3}.
\end{align}
This threshold is independent of the constant $c_*$ used in Theorem \ref{theorem1.2}. No comparison between them is needed. Henceforth, we first fix $c\in(0,c^{**})$ and only then choose $b_c$. The latter may be decreased finitely many times in what follows. We neither claim nor require a choice of $b_c$ that is uniform with respect to $c$.

\subsection{Continuity of the mountain-pass energy levels}

For the fixed mass $c$, the subcritical approximation from Section \ref{sec2} is compatible with the common path class, uniformly in $b$. Indeed, the endpoints satisfy
\begin{align*}
	\|\nabla w_1\|_2^2<\frac R4, \quad \|\nabla w_2\|_2^2>2R,
\end{align*}
independently of both $b$ and $p$. Moreover, by \eqref{5.7},
\begin{align*}
	J_{b,6}(w_2)<0\quad\text{for all }b\in[0,b_c].
\end{align*}
Since $w_2$ is fixed, continuity of the map
\begin{align*}
	p\mapsto \frac{1}{p}\int_\Omega|w_2|^p\,\mathrm dx
\end{align*}
ensures that the endpoint energy remains strictly negative for $p<6$ sufficiently close to $6$, uniformly in $b\in[0,b_c]$.

For the mountain-pass barrier, $b\geq 0$, and the estimate used in Lemma \ref{lemma2.5} gives
\begin{align*}
	J_{b,p}(u)\ge J_{b,6}(u)-\frac{6-p}{4p}c, \quad u \in \mathcal{S}_c,
\end{align*}
uniformly for $b\in[0,b_c]$ and $p<6$.

Furthermore, the separation between the endpoint energies and the barrier on $ \mathcal{U}_R$ is uniform in $b$ at $p=6$. Indeed, the barrier at $b=0$ is strictly above $J_0(w_1)$, and adding the Kirchhoff term increases the barrier more than the energy at $w_1$, because $R>\|\nabla w_1\|_2^2$. The strict separation therefore persists for all $p$ sufficiently close to $6$, uniformly in $b\in[0,b_c]$. Consequently, there exists $p_c^*\in(5,6)$, after possibly decreasing $b_c$, such that the common class $\Gamma_c$ has the required mountain-pass geometry for all
\begin{align}\label{5.11}
	(b,p)\in[0,b_c]\times[p_c^*,6].
\end{align}
For these parameters, define
\begin{align}\label{5.12}
	m_{b,p}:=\inf_{\gamma\in\Gamma_c}\max_{t\in[0,1]}J_{b,p}(\gamma(t)).
\end{align}
The common path class allows us to compare both parameters simultaneously. We record this property explicitly, as it will also identify the limiting mountain-pass energy when $b\to0^+$.

\begin{lemma}\label{lemma5.2}
	For every fixed $c\in(0,c^{**})$, the mountain-pass energy levels defined in \eqref{5.12} satisfy
	\begin{align}\label{5.13}
		\lim_{\substack{(b,p)\to(0,6)\\ (b,p)\in[0,b_c]\times[p_c^*,6]}}m_{b,p}=m_{0,6}.
	\end{align}
	In other words, the map $(b,p)\mapsto m_{b,p}$ is jointly continuous at the corner $(0,6)$ of the closed parameter rectangle \eqref{5.11}. In particular, the limit includes the path $p\equiv6$.
\end{lemma}

\begin{proof}
	We first establish the lower bound. Since
	\begin{align*}
		J_{b,p}(u)\ge J_{0,p}(u) \quad \text{for every }u\in \mathcal{S}_c,
	\end{align*}
	we have $m_{b,p}\ge m_{0,p}$. On the other hand, for every $u\in \mathcal{S}_c$ and $p\in(2,6)$, Young's inequality gives
	\begin{align*}
		J_{0,p}(u)-J_{0,6}(u)
		& =\frac16\int_\Omega|u|^6\,\mathrm{d}x -\frac1p\int_\Omega|u|^p\,\mathrm{d}x \\
		& \ge -\frac{6-p}{4p}\int_\Omega|u|^2\,\mathrm{d}x =-\frac{6-p}{4p}c.
	\end{align*}
	For $p=6$, the difference vanishes, so the same lower bound holds throughout $p\in[p_c^*,6]$. Taking the maximum along an arbitrary path in $\Gamma_c$ and then the infimum over $\Gamma_c$, we obtain
	\begin{align*}
		m_{b,p}\ge m_{0,p} \ge m_{0,6}-\frac{6-p}{4p}c.
	\end{align*}
	Hence,
	\begin{align}\label{5.14}
		\liminf_{\substack{(b,p)\to(0,6)\\(b,p)\in[0,b_c]\times[p_c^*,6]}}m_{b,p}\ge m_{0,6}.
	\end{align}

	For the reverse inequality, fix $\varepsilon>0$. By the definition of $m_{0,6}$, there exists a path $\gamma_\varepsilon\in\Gamma_c$ such that
	\begin{align}\label{5.15}
		\max_{t\in[0,1]}J_{0,6}(\gamma_\varepsilon(t)) \le m_{0,6}+\varepsilon.
	\end{align}
	Set $K_\varepsilon:=\gamma_\varepsilon([0,1])$. As $\gamma_\varepsilon$ is continuous and $[0,1]$ is compact, $K_\varepsilon$ is compact in $H_0^1(\Omega)$. In particular,
	\begin{align*}
		M_\varepsilon:=\sup_{u\in K_\varepsilon}\int_\Omega|\nabla u|^2\,\mathrm{d}x<+\infty.
	\end{align*}
	Therefore,
	\begin{align}\label{5.16}
		0\le \frac b4\left(\int_\Omega|\nabla u|^2\,\mathrm{d}x\right)^2 \le \frac b4M_\varepsilon^2, \quad u\in K_\varepsilon.
	\end{align}
	It remains to control the variation of the exponent uniformly on this compact set. Applying Lemma \ref{lemma2.4} with $r_0=p_c^*$ and $K=K_\varepsilon$, we find
	\begin{align}\label{5.17}
		\omega_\varepsilon(p) :=\sup_{u\in K_\varepsilon} \left|\frac1p\int_\Omega|u|^p\,\mathrm{d}x -\frac16\int_\Omega|u|^6\,\mathrm{d}x\right| \to 0 \quad\text{as }p\to 6^-,
	\end{align}
	Combining \eqref{5.15}, \eqref{5.16}, and \eqref{5.17}, we obtain
	\begin{align*}
		m_{b,p}
		& \le \max_{t\in[0,1]}J_{b,p}(\gamma_\varepsilon(t)) \\
		& \le \max_{t\in[0,1]}J_{0,6}(\gamma_\varepsilon(t)) +\frac b4M_\varepsilon^2+\omega_\varepsilon(p) \\
		& \le m_{0,6}+\varepsilon+\frac b4M_\varepsilon^2+\omega_\varepsilon(p).
	\end{align*}
	Consequently,
	\begin{align*}
		\limsup_{\substack{(b,p)\to(0,6)\\(b,p)\in[0,b_c]\times[p_c^*,6]}}m_{b,p}\le m_{0,6}+\varepsilon.
	\end{align*}
	Since $\varepsilon>0$ is arbitrary,
	\begin{align*}
		\limsup_{\substack{(b,p)\to(0,6)\\(b,p)\in[0,b_c]\times[p_c^*,6]}}m_{b,p}\le m_{0,6}.
	\end{align*}
	Together with \eqref{5.14}, this proves \eqref{5.13}.
\end{proof}

The convergence with respect to the Kirchhoff parameter now follows directly. The common path class also provides monotonicity.

\begin{corollary}\label{corollary5.3}
	For fixed $c\in(0,c^{**})$, the map $b\mapsto m_b=m_{b,6}$ is nondecreasing on $[0,b_c]$ and
	\begin{align}\label{5.18}
		m_b\downarrow m_0\quad\text{as } b\downarrow0.
	\end{align}
\end{corollary}

\begin{proof}
	Let $0\le b_1<b_2\le b_c$. For every $u\in \mathcal{S}_c$,
	\begin{align*}
		J_{b_2}(u)-J_{b_1}(u) =\frac{b_2-b_1}{4}\left(\int_\Omega|\nabla u|^2\,\mathrm{d}x\right)^2\ge0.
	\end{align*}
	Hence, for every $\gamma\in\Gamma_c$,
	\begin{align*}
		\max_tJ_{b_1}(\gamma(t))\le\max_tJ_{b_2}(\gamma(t)).
	\end{align*}
	Taking the infimum over $\Gamma_c$, we conclude that $m_{b_1}\le m_{b_2}$. Thus, $b\mapsto m_b$ is nondecreasing. Finally, Lemma \ref{lemma5.2} with $p=6$ implies $m_b\to m_0$ as $b\to0^+$, which proves \eqref{5.18}.
\end{proof}

\begin{proof}[Proof of Theorem \ref{theorem1.3}(i)]
	For every fixed $c\in(0,c^{**})$, Lemma \ref{lemma5.1} and \eqref{5.7}--\eqref{5.11} provide the common mountain-pass class $\Gamma_c$ for all $b\in[0,b_c]$. Moreover, Corollary \ref{corollary5.3} shows that $m_b\to m_0$ as $b\to0^+$.
\end{proof}

Before deriving estimates uniform in $b$, we verify that the critical solutions required below exist for every sufficiently small positive $b$. In particular, this argument does not depend on comparing the fixed mass $c$ with the $b$-dependent small-mass threshold from Theorem \ref{theorem1.2}.

\begin{proposition}\label{proposition5.4}
	Let $c\in(0,c^{**})$ be fixed, and let $b_c>0$ and the common class $\Gamma_c$ be chosen as above. After decreasing $b_c$ if necessary, for every $b\in(0,b_c]$, the critical Kirchhoff problem associated with $J_b$ admits a positive normalized mountain-pass solution $u_b\in \mathcal{S}_c$, with Lagrange multiplier $\lambda_b$, such that
	\begin{align*}
		J_b(u_b)=m_b,\quad m\bigl(\mathscr Q_{b,6,\lambda_b,u_b}\bigr)\le2.
	\end{align*}
\end{proposition}

\begin{proof}
	Fix $b\in(0,b_c]$. By \eqref{5.11}, the common class $\Gamma_c$ has the strict mountain-pass geometry for $J_{b,p}$ whenever $p\in[p_c^*,6)$. Applying the parameterized minimax construction from Section \ref{sec2} to this fixed class, we obtain positive constrained critical points $u_{b,p}\in \mathcal{S}_c$, with Lagrange multipliers $\lambda_{b,p}$, satisfying
	\begin{align*}
		J_{b,p}(u_{b,p})=m_{b,p}\quad \text{and} \quad m\bigl(\mathscr Q_{b,p,\lambda_{b,p},u_{b,p}}\bigr)\le2.
	\end{align*}
	Choose $p_n\to6^-$ and set $u_n:=u_{b,p_n}$ as well as $\lambda_n:=\lambda_{b,p_n}$. The proof of Lemma \ref{lemma2.5}, with $\Gamma$ replaced by $\Gamma_c$, shows that $m_{b,p_n}\to m_b$. As $b>0$ is fixed, the energy identity from Section \ref{sec2} and the bounds derived in Section \ref{sec3} apply as in the beginning of Section \ref{sec4}. Thus, $\{u_n\}_{n\in\mathbb{N}}$ and $\{\lambda_n\}_{n\in\mathbb{N}}$ are bounded. After passing to a subsequence, we may assume that
	\begin{align*}
		e_n:=\int_\Omega|\nabla u_n|^2\,\mathrm{d}x\to E, \quad u_n\rightharpoonup u_b\quad \text{in }H_0^1(\Omega), \quad \lambda_n\to\lambda_b.
	\end{align*}
	For brevity, write
	\begin{align*}
		u:=u_b, \quad \lambda:=\lambda_b, \quad q:=\int_\Omega|\nabla u|^2\,\mathrm{d}x, \quad Q:=E-q\ge0.
	\end{align*}
	By the compact embedding $H_0^1(\Omega)\hookrightarrow L^2(\Omega)$, we have $u_n\to u$ in $L^2(\Omega)$. Therefore,
	\begin{align}\label{5.19}
		\int_\Omega u^2\,\mathrm{d}x=c.
	\end{align}
	As in Section \ref{sec4}, after extracting a further subsequence, we have $u_n\to u$ a.e.\,in $\Omega$ and $u_n^{p_n-1}\rightharpoonup u^5$ in $L^{6/5}(\Omega)$. Passing to the limit in the weak formulation of the equation for $u_n$, which is \eqref{2.52} with the fixed parameter $b$, we obtain
	\begin{align*}
		-(a+bE)\Delta u+\lambda u=u^5 \quad\text{in }\Omega, \quad \int_\Omega u^2\,\mathrm{d}x=c, \quad \int_\Omega|\nabla u|^2\,\mathrm{d}x=q\le E.
	\end{align*}
	Since $u\ge0$ and \eqref{5.19} implies $u\not\equiv0$, the strong maximum principle gives $u>0$ in $\Omega.$

	We now apply the quantitative energy estimates from Section 4, replacing $c_6$ and $d_c$ by $m_b$ and $d_{c,b}$, respectively. Suppose that $Q>0$. If $q\leq R$, Lemmas \ref{lemma4.1} and \ref{lemma4.2}, together with \eqref{5.9}, lead to
	\begin{align*}
		m_b\geq J_b(u)+B_b(q) =G_b(u)\geq d_{c,b},
	\end{align*}
	whereas
	\begin{align*}
		m_b\leq \max_{t\in[0,1]}J_b(\hat{\gamma}_c(t)) <d_{c,b}.
	\end{align*}
	This is impossible.

	It remains to consider the case $Q>0$ and $q>R$. By Lemma \ref{lemma4.1},
	\begin{align*}
		Q\geq A_b(q)>A_b(R)\geq A_0.
	\end{align*}
	Consequently,
	\begin{align}\label{5.22}
		E=q+Q>R+A_b(R)\ge R+A_0.
	\end{align}
	Introduce the local semilinear quadratic form
	\begin{align*}
		\tilde{Q}_{b,E,u}(\phi) :=(a+bE)\int_\Omega|\nabla\phi|^2\,\mathrm{d}x +\lambda\int_\Omega\phi^2\,\mathrm{d}x -5\int_\Omega u^4\phi^2\,\mathrm{d}x, \quad \phi \in H^1_0(\Omega).
	\end{align*}
	The finite-dimensional convergence argument used in Lemma \ref{lemma4.3} applies here as well and implies
	\begin{align*}
		m\bigl(\tilde{Q}_{b,E,u}\bigr)\le3.
	\end{align*}
	The limiting critical energy identity reads
	\begin{align*}
		F_b(E)=m_b+\frac{\lambda c}{6},
	\end{align*}
	where $F_b$ is defined in \eqref{4.25}. On the other hand, Lemma \ref{lemma5.1}, the fixed path $\hat{\gamma}_c$, and the test function $w_1=\sqrt c\,\varphi_1$ imply
	\begin{align}\label{5.25}
		m_b\le\max_{t\in[0,1]}J_b(\hat{\gamma}_c(t)) <d_{c,0} \le\beta_0+C_{\mathrm{up}}c.
	\end{align}
	After decreasing $b_c$ so that $b_c\le1$, we can apply Lemma \ref{lemma4.4} with $\bar b=1$, $K=3$, and $H=\beta_0+C_{\mathrm{up}}\hat{c}$. We conclude that $|\lambda|\le C_2$, where $C_2$ is the multiplier bound used in \eqref{5.10}. Using \eqref{5.22} and the definition \eqref{4.25}, we therefore obtain
	\begin{align}\label{5.27}
		m_b =F_b(E)-\frac{\lambda c}{6} >\beta_0+\frac{aR}{3}-\frac{C_2}{6}c.
	\end{align}
	The first inequality in \eqref{5.10} makes \eqref{5.27} incompatible with the upper bound \eqref{5.25}, because $c<c^{**}$. Thus $Q=0$ in both cases, and $u_{b,p_n}\to u_b$ in $H_0^1(\Omega)$. Passing to the limit in the energy identity, we find $J_b(u_b)=m_b$. The strong maximum principle has already shown that $u_b>0$ in $\Omega$. Finally, the strong convergence $u_{b,p_n}\to u_b$, together with $p_n\to6$ and $\lambda_n\to\lambda_b$, implies convergence of the Kirchhoff quadratic forms \eqref{2.1} on every fixed finite-dimensional subspace of $H_0^1(\Omega)$. Thus,
	\begin{align*}
		m\bigl(\mathscr Q_{b,6,\lambda_b,u_b}\bigr)\le2.
	\end{align*}
	This completes the proof.
\end{proof}

\subsection{Uniform bounds for a fixed mass}

\begin{proof}[Proof of Theorem \ref{theorem1.3}(ii)]
	From now on, fix a mass $0<c<c^{**}$ and let $b_c>0$ be chosen as above. For $0<b\le b_c$, let $(u_b,\lambda_b)$ denote the family of positive critical solutions supplied by Proposition \ref{proposition5.4}. All constants in this subsection may depend on the fixed mass $c$, but not on $b\in(0,b_c]$. This is precisely the uniformity needed to pass to the limit $b\to0^+$.

	We now derive bounds for these critical solutions that are independent of $b$. By Proposition \ref{proposition5.4},
	\begin{align}\label{5.29}
		m\bigl(\mathscr Q_{b,6,\lambda_b,u_b}\bigr)\le2.
	\end{align}
	Set
	\begin{align*}
		e_b:=\int_\Omega|\nabla u_b|^2\,\mathrm{d}x.
	\end{align*}
	The equation satisfied by $u_b$ is
	\begin{align}\label{5.30}
		-(a+be_b)\Delta u_b+\lambda_bu_b=u_b^5 \quad\text{in }\Omega.
	\end{align}
	Define the associated semilinear quadratic form by
	\begin{align*}
		\tilde{Q}_b(\phi) :=(a+be_b)\int_\Omega|\nabla\phi|^2\,\mathrm{d}x +\lambda_b\int_\Omega\phi^2\,\mathrm{d}x -5\int_\Omega u_b^4\phi^2\,\mathrm{d}x.
	\end{align*}
	By \eqref{2.1},
	\begin{align}\label{5.31}
		\mathscr Q_{b,6,\lambda_b,u_b}(\phi) =\tilde{Q}_b(\phi) +2b\left(\int_\Omega\nabla u_b\cdot\nabla\phi\,\mathrm{d}x\right)^2.
	\end{align}
	Lemma \ref{lemma3.2}, together with \eqref{5.29} and \eqref{5.31}, therefore implies
	\begin{align*}
		m(\tilde{Q}_b)\le3.
	\end{align*}
	Since $u_b\in \mathcal{S}_c$ is a critical point at the mountain-pass energy level $m_b$, testing \eqref{5.30} with $u_b$ and eliminating the $L^6$-term gives
	\begin{align}\label{5.33}
		F_b(e_b)=m_b+\frac{\lambda_bc}{6},
	\end{align}
	where $F_b$ is defined in \eqref{4.25}. Moreover, Corollary \ref{corollary5.3} yields
	\begin{align*}
		\sup_{0<b\le b_c}m_b<+\infty.
	\end{align*}
	Thus, the family $(u_b, \lambda_b)$ satisfies all hypotheses of Lemma \ref{lemma4.4} with $E_j=e_b$, $c_j=c$, and $K=3$. It follows that there exists $C > 0$, independent of $b \in (0, b_c]$, such that
	\begin{align}\label{5.35}
		e_b\le C \quad \text{and}\quad |\lambda_b|\le C, \quad \text{for all }0<b\le b_c.
	\end{align}
	This proves the uniform estimate asserted in Theorem \ref{theorem1.3}(ii).
\end{proof}

\subsection{Strong convergence as \texorpdfstring{$b\to0^+$}{b->0+}}

Let $b_n\to0^+$ and write
\begin{align*}
	u_n:=u_{b_n},\quad \lambda_n:=\lambda_{b_n},\quad e_n:=e_{b_n}.
\end{align*}
By \eqref{5.35}, after passing to a subsequence, we may assume that
\begin{align}\label{5.37}
	e_n\to e,\quad \lambda_n\to\lambda_0, \quad \text{and}\quad u_n\rightharpoonup u_0\quad\text{in }H_0^1(\Omega).
\end{align}
The compact embeddings $H_0^1(\Omega)\hookrightarrow L^r(\Omega)$ for every $1\le r<6$ imply, after extracting a further subsequence, that
\begin{align}\label{5.38}
	u_n\to u_0\quad\text{in }L^r(\Omega) \text{ for all }r\in[1,6), \quad u_n\to u_0\quad\text{a.e.\,in }\Omega.
\end{align}
In particular,
\begin{align}\label{5.39}
	u_n\to u_0\quad\text{in }L^2(\Omega), \quad \|u_0\|_2^2=c.
\end{align}
Thus, $u_0\not\equiv0$. Moreover, the boundedness of $\{u_n\}_{n\in\mathbb{N}}$ in $L^6(\Omega)$, together with \eqref{5.38}, implies
\begin{align}\label{5.40}
	u_n^5\rightharpoonup u_0^5 \quad\text{in }L^{6/5}(\Omega).
\end{align}
Since $b_ne_n\to0$, from \eqref{5.37} and \eqref{5.40}, passing to the limit in the weak formulation of \eqref{5.30} gives
\begin{align}\label{5.41}
	-a\Delta u_0+\lambda_0u_0=u_0^5 \quad\text{in }\Omega.
\end{align}
As $u_0\geq 0$ and $u_0\not\equiv0$, the strong maximum principle implies that $u_0>0$ in $\Omega$. Set
\begin{align*}
	z_n:=u_n-u_0, \quad q:=\int_\Omega|\nabla u_0|^2\,\mathrm{d}x, \quad Q:=e-q\ge0.
\end{align*}
Then, by weak convergence,
\begin{align*}
	\int_\Omega|\nabla z_n|^2\,\mathrm{d}x\to Q.
\end{align*}

The following defect identity is the counterpart of Lemma \ref{lemma4.1} for the limit $b\to 0^+$.

\begin{lemma}
	With the notation introduced above,
	\begin{align}\label{5.42}
		aQ=\lim_{n\to\infty}\int_\Omega|z_n|^6\,\mathrm{d}x.
	\end{align}
	Consequently,
	\begin{align}\label{5.43}
		Q=0 \quad\text{or}\quad Q\ge A_0=\sqrt{aS^3}.
	\end{align}
	Moreover,
	\begin{align}\label{5.44}
		m_0=J_0(u_0)+\frac a3Q.
	\end{align}
\end{lemma}

\begin{proof}
	Testing \eqref{5.30}, with $b=b_n$, against $z_n$, we obtain
	\begin{align*}
		(a+b_ne_n)\int_\Omega\nabla u_n\cdot\nabla z_n\,\mathrm{d}x +\lambda_n\int_\Omega u_nz_n\,\mathrm{d}x =\int_\Omega u_n^5z_n\,\mathrm{d}x.
	\end{align*}
	The first term on the left-hand side tends to $aQ$, while the second tends to zero by \eqref{5.39}. Furthermore, the argument used to prove \eqref{4.8}, now with $p=6$, gives
	\begin{align*}
		\int_\Omega u_n^5z_n\,\mathrm{d}x =\int_\Omega|z_n|^6\,\mathrm{d}x+o(1).
	\end{align*}
	This proves \eqref{5.42}. On the other hand, the Sobolev inequality implies
	\begin{align*}
		\int_\Omega|z_n|^6\,\mathrm{d}x \le S^{-3}\left(\int_\Omega|\nabla z_n|^2\,\mathrm{d}x\right)^3.
	\end{align*}
	Passing to the limit, we obtain $aQ\le S^{-3}Q^3$. If $Q>0$, division by $Q$ gives $Q^2\ge aS^3$, proving \eqref{5.43}.

	Finally, by Corollary \ref{corollary5.3} and \eqref{5.33},
	\begin{align}\label{5.45}
		m_0=\lim_{n\to\infty}m_{b_n} =\frac a3e-\frac{\lambda_0c}{6}.
	\end{align}
	Testing \eqref{5.41} with $u_0$, we find
	\begin{align*}
		aq+\lambda_0c=\int_\Omega u_0^6\,\mathrm{d}x,
	\end{align*}
	and so
	\begin{align*}
		J_0(u_0)=\frac a3q-\frac{\lambda_0c}{6}.
	\end{align*}
	Since $e=q+Q$, identity \eqref{5.45} leads to \eqref{5.44}.
\end{proof}

\begin{proof}[Proof of Theorem \ref{theorem1.3}(iii)]
	We now prove that $Q=0$. Suppose, to obtain a contradiction, that $Q>0$. If $q\le R$, then \eqref{5.43}, \eqref{5.44}, and the definitions \eqref{5.3} as well as \eqref{5.4} imply
	\begin{align*}
		m_0\ge G_0(u_0)=J_0(u_0)+\beta_0\ge d_{c,0}.
	\end{align*}
	However, Lemma \ref{lemma5.1} and the definition of $m_0$ give
	\begin{align*}
		m_0\le\max_tJ_0(\hat{\gamma}_c(t))<d_{c,0},
	\end{align*}
	a contradiction.

	It remains to exclude $q>R$. In this case, \eqref{5.43} implies
	\begin{align}\label{5.46}
		e=q+Q>R+A_0.
	\end{align}
	Before estimating the Lagrange multiplier, we recall a mass-uniform upper bound for $m_0$. By Lemma \ref{lemma5.1}, $m_0<d_{c,0}$. Testing \eqref{5.4} with $w_1=\sqrt c\,\varphi_1$, we obtain
	\begin{align}\label{5.47}
		m_0<d_{c,0} \le\beta_0+\frac{a\lambda_1(\Omega)}2c -\frac{c^3}{6}\int_\Omega\varphi_1^6\,\mathrm{d}x \le\beta_0+C_{\mathrm{up}}c.
	\end{align}
	Define the limiting semilinear quadratic form
	\begin{align*}
		\tilde{Q}_0(\phi) :=a\int_\Omega|\nabla\phi|^2\,\mathrm{d}x +\lambda_0\int_\Omega\phi^2\,\mathrm{d}x -5\int_\Omega u_0^4\phi^2\,\mathrm{d}x, \quad \phi\in H^1_0(\Omega).
	\end{align*}
	By \eqref{5.38}, we have $u_n\to u_0$ in $L^4(\Omega)$. Moreover, $\{u_n\}_{n\in\mathbb{N}}$ is bounded in $L^6(\Omega)$, and hence
	\begin{align*}
		u_n^4\rightharpoonup u_0^4 \quad\text{in }L^{3/2}(\Omega).
	\end{align*}
	Together with $b_ne_n\to 0$ and $\lambda_n\to\lambda_0$, this implies that the Kirchhoff quadratic forms $\mathscr Q_{b_n,6,\lambda_n,u_n}$ converge to $\tilde{Q}_0$ on every fixed finite-dimensional subspace of $H_0^1(\Omega)$, uniformly on its unit sphere. In view of  \eqref{5.29}, we conclude that $m(\tilde{Q}_0)\le 2$. Furthermore, \eqref{5.45} can be written as
	\begin{align*}
		F_0(e)=m_0+\frac{\lambda_0c}{6}, \quad F_0(s)=\frac a3s.
	\end{align*}
	We can therefore apply Lemma \ref{lemma4.4} with $b=0$, $K=2$, and $H=\beta_0+C_{\mathrm{up}}\hat{c}$. It follows that
	\begin{align}\label{5.50}
		|\lambda_0|\le C_{\lambda},
	\end{align}
	where $C_\lambda$ is the constant specified in \eqref{5.10}.

	Now, using \eqref{5.46} and \eqref{5.2}, we obtain
	\begin{align}\label{5.51}
		\frac a3e >\frac a3(R+A_0) =\frac{aR}{3}+\frac{aA_0}{3} =\frac{aR}{3}+\beta_0.
	\end{align}
	Moreover, \eqref{5.50} implies
	\begin{align}\label{5.52}
		-\frac{\lambda_0c}{6} \ge-\frac{|\lambda_0|c}{6} \ge-\frac{C_{\lambda}}{6}c.
	\end{align}
	Combining \eqref{5.51} and \eqref{5.52} with \eqref{5.45}, we conclude that
	\begin{align}\label{5.53}
		m_0 =\frac a3e-\frac{\lambda_0c}{6} >\beta_0+\frac{aR}{3}-\frac{C_{\lambda}}{6}c.
	\end{align}
	For every fixed $c\in(0,c^{**})$, the second inequality in \eqref{5.10} makes \eqref{5.53} incompatible with the upper bound \eqref{5.47}. Hence $Q=0$. Consequently,
	\begin{align*}
		\|\nabla(u_n-u_0)\|_2\to0.
	\end{align*}
	Together with \eqref{5.37}, this proves the convergence asserted in Theorem \ref{theorem1.3}(iii), including the convergence of the corresponding Lagrange multipliers along the chosen subsequence. Moreover, \eqref{5.44} gives $J_0(u_0)=m_0$.
\end{proof}

\begin{remark}
	Theorem \ref{theorem1.3} is stated in terms of subsequences because uniqueness of the positive normalized mountain-pass solution of \eqref{5.1} is not known in general. Defining the set of positive normalized mountain-pass solutions by
	\begin{align*}
		 \mathcal{K}_0:=\{u\in \mathcal{S}_c\colon u>0, J_0'(u)|_{T_u \mathcal{S}_c}=0, J_0(u)=m_0\},
	\end{align*}
	the compactness argument above immediately guarantees that
	\begin{align*}
		\operatorname{dist}_{H_0^1(\Omega)}(u_b, \mathcal{K}_0)\to0
		\quad\text{as }b\to0^+.
	\end{align*}
	In particular, if \eqref{5.1} has a unique positive normalized mountain-pass solution, then the entire family $\{u_b\}_{0<b\leq b_c}$ converges strongly in $H_0^1(\Omega)$ to that solution as $b \to 0^+$.
\end{remark}

\section*{Acknowledgments}

J. Sun is supported by the National Natural Science Foundation of China (No. 12361024). Further support is provided by the Jiangxi Provincial Natural Science Foundation (No. 20232ACB211004).

%
%
%


\end{document}